\documentclass[12pt,a4paper,twoside]{amsart}
\usepackage{amsmath,amsfonts,amssymb,amsthm,mathtools}
\usepackage{mathrsfs}
\usepackage[mathscr]{eucal}
\usepackage[a4paper,left=3cm,top=3cm,right=3cm,bottom=3cm]{geometry}
\usepackage{fancyhdr}
\usepackage{microtype}
\usepackage{needspace}
\usepackage{tikz}
\usepackage{amscd}
\usepackage{enumitem}

\usepackage[hypertexnames=false,hidelinks]{hyperref}

\makeatletter
\newcommand{\subheadingatlevel}[1]{%
  \@startsection{subsection}{#1}{\z@}%
    {.75\linespacing\@plus.25\linespacing}{.2\linespacing}%
    {\normalfont\bfseries\raggedright\let\@secnumfont\bfseries}}
\renewcommand{\subsection}{\subheadingatlevel{2}}
\newcommand{\introheading}{\subheadingatlevel{\@M}}
\renewcommand{\l@section}{\@tocline{1}{1pc}{1pc}{}{}}
\renewcommand{\l@subsection}{\@tocline{2}{1.6pt}{3pc}{}{}}
\makeatother
\newcommand{\PP}{\mathbb P}
\newcommand{\OO}{\mathcal O}
\newcommand{\BB}{\mathrm{BB}}
\newcommand{\an}{\mathrm{an}}
\newcommand{\SO}{\mathrm{SO}}
\hypersetup{pdftitle={Projective completions of period maps by nilpotent orbits},pdfauthor={Kefeng Liu and Yang Shen}}
\newtheorem{theorem}{Theorem}[section]
\newtheorem{proposition}[theorem]{Proposition}
\newtheorem{lemma}[theorem]{Lemma}
\newtheorem{corollary}[theorem]{Corollary}
\theoremstyle{definition}
\newtheorem{definition}[theorem]{Definition}

\setlist[enumerate,1]{label=\textup{(\roman*)},leftmargin=2.5em,
  labelsep=.55em,topsep=3pt,itemsep=3pt,parsep=0pt,partopsep=0pt}
\newcommand{\proofstep}[2]{\par\smallskip\noindent
  \emph{Step~#1. #2.}\enspace\ignorespaces}
\newcommand{\R}{\mathbb R}
\newcommand{\C}{\mathbb C}
\newcommand{\Q}{\mathbb Q}
\newcommand{\Z}{\mathbb Z}
\DeclareMathOperator{\Gr}{Gr}
\DeclareMathOperator{\tr}{tr}
\DeclareMathOperator{\spanR}{span_{\mathbb R}}
\DeclareMathOperator{\rk}{rk}
\DeclareMathOperator{\ad}{ad}
\DeclareMathOperator{\Ad}{Ad}
\DeclareMathOperator{\Proj}{Proj}
\DeclareMathOperator{\Spec}{Spec}
\DeclareMathOperator{\Hom}{Hom}
\DeclareMathOperator{\End}{End}
\DeclareMathOperator{\ord}{ord}
\DeclareMathOperator{\Pic}{Pic}
\DeclareMathOperator{\Supp}{Supp}
\DeclareMathOperator{\Sym}{Sym}
\DeclareMathOperator{\id}{id}
\DeclareMathOperator{\im}{im}

\newcommand{\fg}{\mathfrak g}
\newcommand{\HH}{\mathbb H}
\newcommand{\VV}{\mathbb V}
\newcommand{\GG}{\operatorname{Griff}}
\numberwithin{equation}{section}
\title[Projective completions of period maps]
  {Projective completions of period maps\\by nilpotent orbits}
\author{Kefeng Liu}
\author{Yang Shen}
\date{}
\begin{document}

\begin{abstract}
We prove the conjecture of Deng and Tsimerman that period maps
arising from polarized integral variations of pure Hodge structure
on smooth quasi-projective varieties admit projective completions
by nilpotent orbits. Every Deng--Tsimerman completion maps
birationally to the Baily--Borel compactification of the open
Stein factor. For suitable subdivisions of the monodromy cones,
the comparison map is a blowup along a boundary ideal. We
construct a relatively ample boundary divisor by expressing
logarithmic derivatives of Lefschetz determinants as trace
pairings. The same pairings determine the slopes of a rational
piecewise linear function and give positive curvature where
extensions between adjacent weights vary. For a fixed nilpotent
orbit, the reduced limits of two nested nonzero faces lie in
the same real orbit precisely when the corresponding Lefschetz
determinants have equal degree. In a family of Calabi--Yau threefolds, changing
one diagonal of a subdivision destroys projectivity while
leaving the reduced limit flag over the cusp unchanged.
\end{abstract}
\maketitle
\tableofcontents
\vspace{-32pt} 
\parskip=5pt
\baselineskip=15pt

\setcounter{section}{-1}
\section{Introduction}\label{sec:introduction}

Fix a smooth projective curve \(C\) and identify two distinct
points \(p,q\) to form a curve with one node. As the pair varies,
the Jacobian of a smoothing has the same Satake limit \(J(C)\).
The nilpotent orbit also records the generalized Jacobian, an
extension of \(J(C)\) by \(\mathbb G_m\). With the abelian part
identified with \(J(C)\) and the node oriented from \(q\) to \(p\),
the extension class is \([p-q]\). For a nonhyperelliptic curve of
genus at least three, the class up to sign determines the unordered
pair \(\{p,q\}\), even to first order
(Propositions~\ref{prop:torelli-one-node} and~\ref{prop:torelli-difference}).

Passing from the generalized Jacobian to its abelian part is
an instance of the contraction from a toroidal compactification
to the Baily--Borel compactification.
For arithmetic quotients of Hermitian symmetric domains, Ash,
Mumford, Rapoport and Tai \cite{AMRT} constructed projective
toroidal compactifications over the compactification of Baily
and Borel \cite{BB}. Can one retain the extension data at the
boundary of a general period image and still obtain a projective
compactification?

Bakker, Filipazzi, Mauri and Tsimerman \cite[Theorem~5.2]{BFMT}
constructed the Baily--Borel compactification of period images
using sections of powers of the Griffiths line bundle with
moderate growth in the Hodge metric. In joint work with Hu
\cite[Theorem~1.2]{HLS}, we constructed a normal projective
compactification of any normal quasi-projective variety carrying
a locally liftable quasi-finite period map for polarized integral
pure Hodge structures. At neat level, semiampleness of the Schmid
extension of the Griffiths line gives a contraction of a smooth
projective log model. A sufficiently divisible power descends
to an ample line bundle at the original level. Under these
hypotheses the two compactifications coincide, since in
sufficiently divisible degrees the descended line bundle has
precisely the sections of moderate growth
\cite[Theorem~4.15]{HLS}. For earlier work on compactifying
period images, see \mbox{\cite[\S1.1.2]{BFMT}} and the references therein.

To prove the algebraicity of Hodge loci, Cattani, Deligne and
Kaplan \cite[Theorems~1.1 and~1.5]{CDK} used nilpotent orbits to
control integral Hodge classes of bounded norm near the boundary.
In the partial compactifications of Kato and Usui
\cite[Chapter~1]{KU}, a boundary point is represented by a
nilpotent cone and an orbit of filtrations. For a fixed monodromy
logarithm \(N\), Green, Griffiths and Kerr
\cite[Appendix to Lecture~10, pp.~257--261]{GGK} compare two
invariants of \(\exp(\C N)F\), the Hodge structures on the
weight-graded pieces and the reduced limit flag
\(\lim_{y\to\infty}\exp(iyN)F\) in the compact dual.

Deng and Tsimerman \cite[Theorem~2.8]{DT} used the cone and
the full nilpotent orbit to construct an analogue of toroidal
compactifications for period maps. Their completions retain
extension classes such as \([p-q]\) and depend on subdivisions
of the local monodromy cones.
We prove their conjecture \cite[Conjecture~2.12]{DT} that
the subdivisions can always be chosen to give a projective
completion.

Let \(B\) be a smooth connected complex quasi-projective variety
and \(\VV\) a polarized integral variation of pure Hodge structure
of weight \(w\) on \(B\). Fix a smooth projective compactification
\(\widehat B\) with simple normal crossings boundary. Write \(H_\Z\)
for a reference fiber, \(Q\) for the polarization and
\(H_{\mathbb F}=H_\Z\otimes_\Z\mathbb F\) for \(\mathbb F=\Q,\R,\C\).
The period map and its monodromy group are denoted by
\begin{equation}\label{eq:period-data}
 \Phi:\,B\longrightarrow\Gamma\backslash D,\qquad
 \Gamma=\operatorname{im}\bigl(\pi_1(B)\to\operatorname{Aut}(H_\Z,Q)\bigr).
\end{equation}
Here \(D\) is the period domain of polarized Hodge filtrations on
\(H_\C\) (see \cite[\S\S4.4--4.5]{CMSP} and \cite[\S10.1]{VoisinI}).
We impose no arithmeticity assumption on \(\Gamma\).

The common open part of the two completions is a Stein factor.
Let \(B^{\mathrm{Gr}}\subset\widehat B\) be the locus of finite
local monodromy. The proper Griffiths extension of \(\Phi\) to
\(B^{\mathrm{Gr}}\) \cite{Griffiths} has Stein factorization
\begin{equation}\label{eq:open}
 B\lhook\joinrel\longrightarrow B^{\mathrm{Gr}}
 \xrightarrow{\ f\ }Y'\xrightarrow{\ \nu\ }Y
 \lhook\joinrel\longrightarrow\Gamma\backslash D .
\end{equation}
Here \(Y\) is the reduced analytic closure of \(\Phi(B)\) with its
quasi-projective structure, \(f\) has connected fibers, and \(\nu\)
is finite. We call the normal variety \(Y'\) the \emph{open Stein
factor}. When \(\Phi\) is proper onto its closed image,
\(B^{\mathrm{Gr}}=B\). All algebraic spaces are separated and of
finite type over \(\C\), and maps to period domains and their
quotients are understood analytically.

Let \(S=(Y')^{\BB}\) be the Baily--Borel compactification
defined by sections of moderate growth. We take sufficiently
divisible powers of the Griffiths line to ensure descent in
the presence of stabilizers. By \cite[Theorem~5.2(4)]{BFMT},
\(f|_B\) extends to a morphism \(g:\,X\to S\) on every smooth
projective toroidal modification \(X\to\widehat B\).

To describe the other completion, consider at each stratum the
cone generated by the logarithms of the unipotent parts of the
local monodromies. A \emph{combinatorial monodromy complex}
specifies finite rational fan subdivisions of these cones
compatible with the incidences of strata. On a compatible model
\(X\), each stratum has an assigned cone \(\tau\). The boundary
map records \(\tau\) and the orbit
\(\exp(\operatorname{span}_\C\tau)F\) of the limiting flag \(F\),
up to changes of marking. Collapsing each connected component of
a fiber gives the Deng--Tsimerman quotient \(\pi\)
(Definitions~\ref{def:monodromy-complex} and~\ref{def:limiting-fiber}).
The two maps from \(X\) fit into the diagram
\begin{equation}\label{eq:completion-maps}
 T\xleftarrow{\ \pi\ }X\xrightarrow{\ g\ }S=(Y')^{\BB}.
\end{equation}
The completion \(T\) is a proper normal algebraic space containing
\(Y'\) as a dense open subset.

\Needspace{7\baselineskip}
\begin{theorem}[Projectivity]\label{cor:dt}
Let \(\VV\) be a polarized integral variation of pure Hodge structure
on a smooth connected complex quasi-projective variety \(B\).
Fix a smooth projective compactification \(\widehat B\) with simple
normal crossings boundary. Then one can choose a finite combinatorial
monodromy complex and a compatible smooth projective toroidal
modification \(X\to\widehat B\) (Definition~\ref{def:monodromy-complex})
with the following properties.
\begin{enumerate}
\item The completion \(T\) of the open Stein factor \(Y'\) in
\eqref{eq:open} is projective.
\item For the maps in \eqref{eq:completion-maps}, \(T\) carries a
rational Cartier divisor supported on \(T\setminus Y'\) and ample
relative to the morphism \(\beta:\,T\to S\) of
Theorem~\ref{thm:comparison}.
\end{enumerate}
\end{theorem}

The divisor in Theorem~\ref{cor:dt} depends on the subdivisions.
The comparison with the Baily--Borel compactification, suggested
by Deng and Tsimerman in \cite[\S2.3.2]{DT}, holds for every
compatible model.

\Needspace{6\baselineskip}
\begin{theorem}[Comparison]\label{thm:comparison}
Let \(X\to\widehat B\) be any smooth projective toroidal modification
compatible with a combinatorial monodromy complex for
\eqref{eq:period-data}. Let \(\pi\) and \(g\) be the maps in
\eqref{eq:completion-maps}. Then the identity on \(Y'\) extends to
a unique proper birational morphism
\begin{equation}\label{eq:comparison-intro}
 \beta:\,T\longrightarrow S,\qquad g=\beta\circ\pi .
\end{equation}
\end{theorem}

Birationality here depends on the choice of \(Y'\). The map
to \(Y^{\BB}\) factors through \(\beta\) in
\eqref{eq:comparison-intro} followed by a finite morphism
\(S\to Y^{\BB}\) extending \(\nu\)
(Corollary~\ref{cor:closed-image}). If \(\nu\) is the normalization
and the nonnormal locus of \(Y\) is proper, we can compactify
\(Y\) projectively with the same boundary as the projective
completion of \(Y'\) (Corollary~\ref{cor:nonnormal}).

For a principally polarized abelian scheme, \(\beta\) has a
classical interpretation. One can choose \(X\) and a projective
toroidal compactification of Siegel moduli so that the extended
classifying map has Stein factor \(T\). Composing with the Satake
projection gives Stein factor \(S\), and the induced morphism
between the two factors is \(\beta\)
(Theorem~\ref{thm:siegel-family}).

Projectivity can depend on the subdivision even when the rays
are fixed.
For the tensor product of the three elliptic variations on
\(Y(3)^3\), changing a single diagonal at a triple cusp turns a
projective completion into a nonprojective one
(Figure~\ref{fig:cusp-diagonal-flip}). In a common marking,
every point over the cusp in either completion gives the same
reduced limit flag. The full nilpotent orbits still separate
the points of each residual torus (Proposition~\ref{prop:flip}).
The same change occurs in the full rational third cohomology of
a family of Calabi--Yau threefolds
(Corollary~\ref{cor:kummer-cusp}) and in a variation of weight
five for which no open germ of the lifted period image lies in
an equivariantly and horizontally embedded Hermitian symmetric
domain (Theorem~\ref{thm:nonclassical}).

\introheading{The boundary divisor}
The proof of Theorem~\ref{thm:comparison} identifies the
directions in which we need additional positivity. On \(X\)
the Schmid extension of a sufficiently divisible power of the
Griffiths line is the pullback by \(g\) of an ample line bundle
on \(S\). Along a curve in a connected limiting fiber, we can
compute the degree after passage to a finite cover by summing
the degrees on the weight-graded pieces. The nilpotent orbit
fixes the graded flags, so each degree vanishes and \(g\)
descends to \(T\).

The resulting line bundle on \(T\) has degree zero on every
curve contracted by \(\beta\), even when extension classes vary
along the curve. We seek a divisor positive on the fibers of
\(\beta\). Write \(D_j\) for the components of
\(X\setminus B\) and \(N_j\) for the logarithms of the unipotent
parts of their local monodromies. A nonnegative homogeneous
function \(h\), linear with rational coefficients on each cone
and compatible with the face identifications and changes of
marking, determines a rational Cartier divisor \(H\) on \(T\)
by
\begin{equation}\label{intro-pullback}
                    \pi^*H=-\sum_j h(N_j)D_j .
\end{equation}
For descent one needs a single equation near an entire connected
limiting fiber. On a finite neat cover such an equation comes
from a character in the nilpotent-orbit charts of Kato, Nakayama
and Usui \cite{KNU}. Taking norms gives \(H\) at the original
level (Proposition~\ref{prop:cartier}).

For our choice of \(h\), the divisor \(H\) is \(\beta\)-ample.
In particular, \(\beta\) is the blowup of an integrally closed
ideal on \(S\). For sufficiently divisible \(d>0\), the ideal
consists locally of functions whose pullbacks to \(X\) vanish
to order at least \(d h(N_j)\) along each \(D_j\). In the section
ring of a sufficiently high power of the Schmid extension,
retain in degree \(m\) the sections vanishing to order at least
\(m d h(N_j)\) along each \(D_j\). The resulting subring has
\(\Proj\) equal to \(T\)
(Corollary~\ref{cor:boundary-proj}).

Deng and Robles asked for a section ring description of
completions of two-parameter period maps \cite[Remark~1.4]{DR}.
Mounda and Zheng treated one-dimensional pure period images under
their hypotheses on the compatible weak fan and the normal
projective target \cite[\S4 and Theorem~6.1]{MZ}. For the
subdivisions of Theorem~\ref{cor:dt}, the description above
applies in arbitrary dimension.

\introheading{Lefschetz determinants and positivity}
A single choice of the coefficients \(h(N_j)\) in
\eqref{intro-pullback} must account for two kinds of variation
over a fixed graded period. Within a stratum the extension
classes may vary. On passing to a deeper stratum the assigned
cone may grow, even though the weight filtration stays the same.
We obtain both contributions to the degree of \(H\) from a
trace pairing.

Let \(A\) lie in the relative interior of a nonzero monodromy
cone \(\sigma\), and let \(W=W(A)\) be the monodromy weight
filtration centered at \(w\). On \(\Gr^W H_\R\), let \(e_A\)
be the raising operator for the lowering operator induced by
\(A\). In integral bases the Lefschetz determinants give
\begin{equation}\label{intro-trace}
 \begin{aligned}
 p_\sigma(A)&=\prod_{j>0}
   \bigl|\det(A^j:\,\Gr_{w+j}^W H_\R\longrightarrow
                         \Gr_{w-j}^W H_\R)\bigr|^j,\\
 (d\log p_\sigma)_A(x)&=\tr(e_A x),
                       \qquad x\in\spanR\sigma .
 \end{aligned}
\end{equation}
The second identity extends a functional on \(\spanR\sigma\)
to the whole space \(\Gr^W_{-2}\fg_\R\), where \(\fg\) is the
Lie algebra of the isometry group of \(Q\). The larger domain
is essential. For a horizontal derivative \(v\) of the extensions
between adjacent weights, the bracket \(i[v,\bar v]\) can lie
outside \(\spanR\sigma\).

For each nonzero cone \(\kappa\) of the subdivision,
Theorem~\ref{thm:height} gives a positive linear combination
\(m_\kappa\) of the trace functionals in \eqref{intro-trace}.
On every cone containing \(\kappa\) as a face and having the
same weight filtration, \(m_\kappa\ge h\) with equality precisely
on \(\kappa\). Evaluated on brackets, the same \(m_\kappa\)
satisfies \(m_\kappa(i[v,\bar v])>0\) by the primitive
Hodge--Riemann relations whenever \(v\ne0\) is an adjacent
derivative along a graded period fiber on a stratum assigned
to \(\kappa\).

The restriction to cones with the same weight filtration leads
to a question of Green, Griffiths and Kerr \cite[p.~264]{GGK}.
How do the faces of a nilpotent cone correspond to real orbits
on the boundary of the period domain? Kerr and Pearlstein
\cite[\S5.1]{KP} recover the monodromy weight filtration on the
Lie algebra from the reduced limit flag. For a fixed nilpotent
orbit, Kerr, Pearlstein and Robles \cite[Corollary~1.11]{KPR}
show that the real orbit attached to a cone lies in the closure
of the orbit attached to each face. For a nonzero face, the
two orbits coincide precisely when the Lefschetz determinants
of the face and the cone have the same degree
(Corollary~\ref{cor:face-orbits}).

Given \(0\ne\tau\preceq\sigma\), let \(Q_\sigma(\tau)\) be the
largest face containing \(\tau\) with weight filtration \(W_\tau\).
Equivalently, \(Q_\sigma(\tau)\) is the largest face containing
\(\tau\) with the same real orbit as \(\tau\).
As \(A\) approaches a point of \(\tau^\circ\) from \(\sigma^\circ\),
the logarithmic differential in \eqref{intro-trace} has a finite
limit on \(\spanR Q_\sigma(\tau)\) and tends to \(+\infty\) in
every direction of \(\sigma\setminus Q_\sigma(\tau)\)
(Proposition~\ref{h-boundary}). A factorization of the leading
term along a flag of faces accounts for the different rates at
which the ray coefficients can vanish.

We use these limits to prescribe rational heights on finitely
many rays subject to the strict inequalities of
Lemma~\ref{h-selection}. Let \(\ell\) be the slope of the concave
envelope on a full-dimensional region of linearity in a face
\(F\). To recover \(\ell\) from \eqref{intro-trace}, we maximize
\(p_F\) on the slice \(F\cap\{\ell=1\}\). The strict inequalities
force the maximizer into \(F^\circ\), where the normalized
logarithmic differential equals \(\ell\). Applied a second
time, the inequalities keep the contact set unchanged on every
larger cone with the same weight filtration.

Green, Griffiths and Robles
\cite[(4.19), (4.25) and Theorem~5.1]{GGR} related the variation
of adjacent extensions to the normal bundles of boundary
components. Our intersection formula includes a second term
accounting for changes of cone. After passage to a finite neat
cover, let \(V\) be a positive-dimensional integral subvariety
of a fiber of the comparison map. On a smooth projective
multisection \(P\) over \(V\), the pullback \(L\) of the boundary
divisor satisfies
\begin{equation}\label{intro-class}
 c_1(L)=[\Omega]+\operatorname{cl}(R)\quad\text{in }H^2(P,\R).
\end{equation}
The semipositive form \(\Omega\) measures the variation of the
extensions on \(W_k/W_{k-2}\). For the general cone \(\kappa\)
on \(P\), the coefficients of the effective divisor \(R\) are sums
of \(m_\kappa([N_j])-h(N_j)\), counted with contact multiplicities,
where \([N_j]\) denotes the weight \(-2\) symbol of \(N_j\).

On curves, \eqref{intro-class} gives nefness along the fibers.
For \(s=\dim V>0\), suppose first that \(R\ne0\). The local
boundary equations show that some component of \(R\) maps onto
a divisor in \(V\). Induction on \(s\) gives
\(L^s\ge L^{s-1}\cdot R>0\).

If \(R=0\), the cone stays fixed. On a complete curve meeting
the general stratum, an induction on the distance between weights
shows that constancy of the adjacent extensions forces constancy
of the full orbit. Integrating the adjacent derivatives gives a
map from \(P\) to a compact complex torus. A positive-dimensional
general fiber would contain a curve through a point where
\(P\to V\) is quasi-finite, yet constancy of the orbit would
contract the curve in \(V\). Thus \(\Omega\) has full rank at a
general point and \(L^s=\int_P\Omega^s>0\). The Nakai--Moishezon
criterion now gives relative ampleness
(Proposition~\ref{prop:vertical}).

The paper is organized as follows.
In Section~\ref{sec:completion} we prove the comparison theorem
and formulate a criterion for relative ampleness in terms of
heights on the monodromy cones. In Section~\ref{h-section} we
study Lefschetz determinants at the faces of a cone and construct
the required height and its supporting forms. We prove the
criterion in Section~\ref{sec:divisor} and deduce
Theorem~\ref{cor:dt}. In Section~\ref{sec:moduli} we interpret
\(\beta\) in Siegel moduli and return to the nodal curve with
which we began. The examples at a triple cusp then show how
changing a single diagonal can destroy projectivity.

\section{Comparison with the Baily--Borel compactification}\label{sec:completion}

To descend \(g\) in \eqref{eq:completion-maps} we must show
that \(g\) contracts every fiber of \(\pi\). The degree
calculation on curves in these fibers requires unipotent
monodromy, so we first describe how the fibers change under
passage to a finite cover.

\subsection{The open Stein factor and the limiting fibers}
We use inverse parallel transport for the action on flags in a
flat marking \cite[(1.8)]{CK}. If a path \(a\) is followed by
\(b\), we write \(ab\) for their composite, so \(T_{ab}=T_aT_b\).
For a positive meridian of a boundary component \(D_i\), write
\(T_i\) for its matrix and set
\begin{equation}\label{eq:log-meridian}
 N_i=\frac{1}{e}\log(T_i^e),\qquad e>0,\quad T_i^e\text{ unipotent}.
\end{equation}
The logarithm \(N_i\) of the unipotent part of \(T_i\) vanishes
precisely when \(T_i\) has finite order. Hence on \(\widehat B\)
\begin{equation}\label{eq:griffiths-open}
 B^{\mathrm{Gr}}=\widehat B\setminus\bigcup_{N_i\ne 0}D_i .
\end{equation}
Near a point of \(B^{\mathrm{Gr}}\), a root cover kills all
local monodromies. The lifted flag extends with values in \(D\)
and descends by equivariance to a map into \(\Gamma\backslash D\).
Along any omitted branch the period leaves every compact subset
of the quotient
\cite[Theorem~9.5, Propositions~9.10--9.11 and \S11(a)]{Griffiths}.
The extension is therefore proper, with image
\(Y^{\an}=\overline{\Phi(B)}_{\mathrm{red}}\).

For pure period maps to arithmetic quotients, Bakker, Brunebarbe
and Tsimerman \cite[Theorem~1.1]{BBT} proved that the closed
image is quasi-projective and the Griffiths line is ample on
the image (see also \cite[Theorem~1.1]{LSGradings}).

For the actual monodromy group \(\Gamma\) in \eqref{eq:period-data},
quasi-projectivity of \(Y\) and algebraicity of \(B\to Y\) follow
from \cite[Theorem~1.1, the paragraph following the theorem and
Corollary~2.11]{BBTMixed}. The one-variable nilpotent orbit
theorem gives admissibility in the pure case.

To prove algebraicity of the extension, choose a projective
closure \(\overline Y\) of \(Y\) and take the reduced closure
of the graph over \(B\) in \(B^{\mathrm{Gr}}\times\overline Y\).
The original graph is analytically dense in the closure
\cite[Exp.~XII, Proposition~2.2]{SGA}. Since the holomorphic
extension has closed graph, the projection to \(B^{\mathrm{Gr}}\)
is proper with singleton fibers. The finite birational projection
is an isomorphism by normality. Analytic comparison
\cite[Exp.~XII, Proposition~3.2(v)]{SGA} gives properness of
the resulting morphism to \(Y\). Its Stein factor \(Y'\) is
normal and finite over \(Y\) (see \cite[Chapter~III, \S11]{Hartshorne}).

The boundary of a completion depends on the incidence relations
among the strata. A stratum is a connected component of an
intersection of boundary divisors with all other divisors removed.
For a stratum indexed by \(I\), a marking realizes the combinatorial
monodromy cone of \cite[Definitions~4.1 and~4.3]{DT} as
\begin{equation}\label{eq:cmc}
 \lambda_I:\,\R^I\longrightarrow\fg_\R,\qquad
 (a_i)\longmapsto\sum_{i\in I}a_iN_i,\qquad
 \sigma_I=\lambda_I(\R_{\ge0}^I).
\end{equation}
Here \(\fg\) is the Lie algebra of the isometry group of \(Q\).
The image of the orthant in \(\R^I/\ker\lambda_I\) is independent
of the marking. At an incidence of strata, the inclusion of
coordinate spaces induces an injection of cones whose image may
meet the interior of the larger cone. Subdivisions allow us to
treat such an image as a union of faces. We transport logarithms
in \(\End(H_\Q)\) along incidences and under changes of marking.

\Needspace{15\baselineskip}
\begin{definition}[Monodromy complexes and compatible models]\label{def:monodromy-complex}
A \emph{combinatorial monodromy complex} is a family of finite
rational fan subdivisions of the cones \(\sigma_I\) in \eqref{eq:cmc}.
Each incidence must identify the smaller fan with a subcomplex of
the larger one \cite[Definition~4.4]{DT}.

A smooth projective toroidal modification \(X\to\widehat B\) is
\emph{compatible} if the following condition holds at every
\(x\in X\). Let \(I\) index the stratum below \(x\), and let
\(\sigma_x\subseteq\sigma_I\) be the cone generated by the branch
logarithms at \(x\). Some cell \(\tau\) of the fan on \(\sigma_I\)
must satisfy
\begin{equation}\label{eq:assigned}
 \sigma_x^\circ\subset\tau^\circ,\qquad
                  (\tau,F_x)\ \text{is a nilpotent orbit}.
\end{equation}
Here the superscript \(\circ\) denotes relative interior and \(F_x\)
is a limiting flag in local coordinates after unipotent base change.
We call the unique such \(\tau\) the \emph{assigned cone} at \(x\).
\end{definition}

Even when \(\dim\sigma_x<\dim\tau\), the flag \(F_x\) must give
a nilpotent orbit for all of \(\tau\) (see \cite[Chapter~1]{KU}).
The existence of a complex and a compatible model follows from
\cite[Theorems~2.7, 2.8 and~4.12]{DT}. The use of the assigned
cone in \eqref{eq:assigned} allows us to compare orbits on
different strata.

\Needspace{9\baselineskip}
\begin{definition}[Connected limiting fibers]\label{def:limiting-fiber}
On a compatible model, consider the equivalence relation on
strata generated by identifying incident strata with the same
assigned cone. The union of the strata in one equivalence class
is a \emph{nilpotent cone closure} \cite[Lemma~5.2 and Definition~5.4]{DT}.
Let \(\tau\) be the common cone and \(\Delta\) the monodromy group
of a punctured tubular neighborhood. The orbit map on the union is
\begin{equation}\label{eq:point-orbit}
          x\longmapsto \Delta\cdot
   (\tau,\exp(\tau_\C)F_x),\qquad \tau_\C=\operatorname{span}_\C\tau .
\end{equation}
A \emph{connected limiting fiber} is a connected component of a
fiber of \eqref{eq:point-orbit}.
\end{definition}

After unipotent base change, rescaling the normal coordinates in
a fixed marking changes \(F_x\) by an element of
\(\exp(\operatorname{span}_\C\sigma_x)\). In \eqref{eq:point-orbit}
we take the orbit under \(\exp(\tau_\C)\), which can be larger.
The group \(\Delta\) accounts for changes of marking. Compare
the description of Kato--Usui boundary components in
\cite[pp.~272--273]{GGK}.

By \cite[Theorem~2.8, \S5, Definition~5.8 and Theorem~5.10]{DT},
the quotient of \(X\) by the connected limiting fibers is a
proper normal algebraic space \(T\) with quotient morphism
\begin{equation}\label{eq:stein}
                \pi:\,X\longrightarrow T,\qquad
                \pi_*\OO_X=\OO_T.
\end{equation}
The analytic description of the structure sheaf gives the algebraic
equality by proper comparison on \'etale charts.

To identify the open part of \(T\), recall that under a toroidal
modification each vanishing coordinate pulls back, up to a unit,
to a monomial with at least one positive exponent.
The sum of the new logarithms at a point is a positive combination
of all the original logarithms at its image. Since the monodromy
cone is sharp, the zero-cone locus \(X^0\) is the inverse image
of \(B^{\mathrm{Gr}}\).

The proper birational map \(X^0\to B^{\mathrm{Gr}}\) has connected
fibers and direct image of the structure sheaf equal to
\(\OO_{B^{\mathrm{Gr}}}\). Taking \(B\subset X^0\) as the punctured
tube, we see that the fibers of \(X^0\to B^{\mathrm{Gr}}\to Y'\)
are exactly the connected limiting fibers for the zero cone.
Thus \(X^0=\pi^{-1}(T^0)\) for the open subspace
\(T^0=T\setminus\pi(X\setminus X^0)\).

Descent on affine opens of \(Y'\), as in \eqref{eq:compare-open},
gives a separated morphism \(T^0\to Y'\). Properness of
\(X^0\to Y'\) and surjectivity of \(X^0\to T^0\) make the
morphism universally closed. Its fibers are single points, so
the morphism is finite. Pushing \(\OO_{X^0}\) forward to \(Y'\)
directly and via \(T^0\) identifies the finite algebra with
\(\OO_{Y'}\). Hence \(T^0\simeq Y'\).

\subsection{The Griffiths line on \texorpdfstring{\(Y\) and \(Y'\)}{Y and Y'}}
In the classical comparison for arithmetic quotients of
Hermitian symmetric domains \cite[Chapter~III, Proposition~5.3]{AMRT},
the target is projective by \cite[Theorem~10.11]{BB}. For
period images the polarization comes from the Griffiths line.
We verify the hypotheses of the extension theorem of \cite{BFMT}
for \(Y\) and \(Y'\) simultaneously.

Both \(Y^{\an}\) and \((Y')^{\an}\) map quasi-finitely to
\(\Gamma\backslash D\). On a resolution of either space,
Griffiths transversality holds on a dense open set by generic
smoothness of the dominant map from \(B\) to the smooth locus
and the existence of local sections there. In a quotient chart
\(D_0\to D_0/K\) with finite stabilizer \(K\), we pull the chart back
to a small connected open set of the resolution. The translates of
one dominant component cover the reduced pullback, since \(K\) acts
transitively on each fiber. On a resolution of each component,
the maps \(F^p\to(\mathcal V/F^{p-1})\otimes\Omega^1\) induced
by the flat connection on the marked bundle \(\mathcal V\)
vanish by holomorphic continuation. Thus both spaces satisfy the
horizontality condition of \cite[\S5.1, footnote~10]{BFMT}.
The variation on \(B\) supplies the local lifts required on the
source in the extension theorem.

Let \(a,b\) be the lowest and highest Hodge indices of \(\VV\)
and write \(F^p\) also for the holomorphic Hodge subbundles.
We realize the Griffiths line \(L(\VV)\) as the highest Hodge
line of a tensor variation \(\GG(\VV)\) by setting
\begin{equation}\label{eq:line}
 \GG(\VV)=\bigotimes_{p=a+1}^{b}\bigwedge^{\rk F^p}\VV,\qquad
 L(\VV)=\bigotimes_{p=a+1}^{b}\det F^p,\qquad
 \overline L=\bigotimes_{p=a+1}^{b}\det\overline{F^p}.
\end{equation}
We use the last expression for unipotent monodromy, with
\(\overline{F^p}\) the Hodge bundles in the canonical Deligne
extension. Each exterior power in \eqref{eq:line} has highest
line \(\det F^p\), since a wedge of maximal Hodge index uses
all the vectors of an adapted basis lying in \(F^p\).

For a sufficiently divisible \(n>0\),
\cite[Theorem~5.2(3)--(4)]{BFMT} gives
\begin{equation}\label{eq:bfmt-map}
 g:\,X\longrightarrow S=(Y')^{\BB},\qquad
 A=\OO_S(n),\qquad g^*A\simeq\mathcal L_{X,n}.
\end{equation}
Here \(A\) is ample and \(\mathcal L_{X,n}\) is the Schmid
extension of the \(n\)-th power of the Griffiths line. For
unipotent local monodromy,
\(\mathcal L_{X,n}\simeq\overline L^{\otimes n}\)
by \cite[Lemma~2.16]{BFMT}. In the quasi-unipotent case, taking
a power and extending across the boundary need not commute
\cite[Example~4.9 and Remark~4.10]{BFMT}.

\subsection{Connected limiting fibers after a finite cover}
To use the formula for unipotent monodromy, we pass to
\(\Gamma_1=\ker(\Gamma\to\mathrm{GL}(H_{\Z}/3H_{\Z}))\)
and put \(G=\Gamma/\Gamma_1\). The full principal congruence group
of level three is neat. Indeed the eigenvalues of a matrix congruent
to the identity modulo three, and their inverses, belong to
\(1+3\OO_K\) in a number field \(K\) containing them.
For a root of unity \(\zeta\ne 1\) in that subgroup, the norm of
\(\zeta-1\) would have absolute value at least \(3^{[K:\Q]}\)
and at most \(2^{[K:\Q]}\).

The corresponding cover \(B_1\to B\) is connected, finite
\'etale and Galois with group \(G\). We write \(\rho:\,\widetilde X\to X\)
for the normalization in \(\C(B_1)\) and choose a projective log
resolution \(r:\,X_1\to\widetilde X\) which is an isomorphism over
\(B_1\). We use the Stein factorization
\begin{equation}\label{eq:finite}
 \begin{gathered}
 p=\rho\circ r:\,X_1\longrightarrow X,\qquad
 \pi\circ p=b\circ\pi_1,\\
 X_1\xrightarrow{\pi_1}T_1\xrightarrow{b}T,\qquad
 T_1=\Spec_T(\pi\rho)_*\OO_{\widetilde X}.
 \end{gathered}
\end{equation}
The expression for \(T_1\) follows from normality of
\(\widetilde X\), which gives \(r_*\OO_{X_1}=\OO_{\widetilde X}\).
The space \(T_1\) is proper and normal, \(b\) is finite, and
\((\pi_1)_*\OO_{X_1}=\OO_{T_1}\). For \(t\in T\), the fibers of
\(\pi_1\) over \(b^{-1}(t)\) form a finite disjoint closed cover
of \(p^{-1}(\pi^{-1}(t))\) by connected sets. They are therefore
its connected components.

The description of \(T_1\) in terms of \(\widetilde X\) also
gives an action of \(G\) on \(T_1\) without choosing a lift to
\(X_1\). On affine \'etale charts,
\begin{equation}\label{eq:quotient}
 (b_*\OO_{T_1})^G=\pi_*((\rho_*\OO_{\widetilde X})^G)
             =\pi_*\OO_X=\OO_T,\qquad T_1/G\simeq T .
\end{equation}
The middle equality uses normality of \(X\).

To identify the same components by their nilpotent orbits, fix
a tubular neighborhood \(O\) of a nilpotent cone closure with
assigned cone \(\tau\), as in \cite[Definitions~5.4 and~5.8]{DT}.
In a fixed marking put
\begin{equation}\label{eq:tube-groups}
 \Delta=\operatorname{im}\bigl(\pi_1(O\cap B)\to\Gamma\bigr),
 \qquad \Delta_1=\Delta\cap\Gamma_1 .
\end{equation}
The group \(\Delta\) stabilizes \(\tau\) by \cite[Lemma~5.6]{DT}.
Its action on the span of \(\tau\) has finite image since the
primitive rays are permuted. For \(\gamma\in\Delta_1\), all
eigenvalues of the action on that span are roots of unity and
ratios of eigenvalues on \(H_\C\). Neatness forces all these
ratios to be one. Thus \(\Delta_1\) centralizes \(\tau\).

The orbit charts require strong compatibility with the fan
\(\mathcal F(\tau)\) of faces of \(\tau\). In other words, each
face must be generated by logarithms of elements of the group
\cite[\S2.2.6]{KNU}. Since the local cone at a point \(x\) of the
chosen closure can have smaller dimension than \(\tau\), we use
the meridians of the original stratum below \(x\).

Let \(I\) index that stratum. Over a small coordinate polydisk
the toroidal modification is the restriction of a toric
modification of the coordinate orthant, times a transverse
polydisk. The rotation torus \(K=(S^1)^I\) acts on the inverse
image. The connected orbit \(Kx\) lies in the stratum of \(x\),
hence in \(O\). By compactness, \(KW\subset O\) for some
neighborhood \(W\) of \(x\).

For \(y\in W\cap B\) all the original coordinate circles through
\(y\) lie in \(O\cap B\). In a common marking they give commuting
meridians with rational logarithms \(M_i\). A rational generator
\(R\) of an extremal ray of \(\tau\subset\sigma_I\) is a
nonnegative rational combination of the \(M_i\). Taking unipotent
powers of the meridians in \(\Gamma_1\) and clearing denominators,
we obtain
\begin{equation}\label{eq:chart-completion}
         \exp(aR)\in\Delta_1\quad\text{for some }a\in\Z_{>0}.
\end{equation}
Thus \(\Delta_1\) and \(\Delta\) are both strongly compatible
with \(\mathcal F(\tau)\). For the zero cone the condition is
automatic. The argument with \(Kx\) remains valid on shrinking
\(O\) to a union of coordinate neighborhoods centered on the
chosen strata. Only incident strata occur in each neighborhood,
so all assigned cones belong to \(\mathcal F(\tau)\).

Write \(D_{\mathcal F(\tau)}\) for the space of nilpotent
orbits for \(\tau\) and its faces. We can now describe the
Stein fibers in \eqref{eq:finite} on each tube.

\Needspace{14\baselineskip}
\begin{lemma}[Limiting fibers at neat level]\label{lem:covered-fibers}
Let \(p:\,X_1\to X\) and \(\pi_1\) be as in \eqref{eq:finite}.
Fix a tube \(O\) of a nilpotent cone closure
(Definition~\ref{def:limiting-fiber}) with assigned cone \(\tau\)
and monodromy groups as in \eqref{eq:tube-groups}.
Let \(O_1\) be a connected component of \(p^{-1}(O)\).
Then the following hold.
\begin{enumerate}
\item The period map on \(O_1\cap B_1\) admits a logarithmic extension
\(\Phi_{O_1}:\,O_1\to\Delta_1\backslash D_{\mathcal F(\tau)}\).
\item For \(x\in O_1\) over the chosen nilpotent cone closure,
\(\pi_1^{-1}(\pi_1(x))\) is the connected component of
\(\Phi_{O_1}^{-1}(\Phi_{O_1}(x))\) containing \(x\).
\end{enumerate}
\end{lemma}

\begin{proof}
Forgetting the level has discrete fibers. We use discreteness
to compare connected components before and after the cover.

\proofstep{1}{The orbit map on the original tube}
Forgetting the level gives the map
\begin{equation}\label{eq:forget}
 d:\,\Delta_1\backslash D_{\mathcal F(\tau)}
   \longrightarrow\Delta\backslash D_{\mathcal F(\tau)} .
\end{equation}
On the charts for a face, the inclusion of monodromy lattices induces
a monomial map of the toric factors and the identity on the flag
factor. The description of the quotient topology in
\cite[\S\S2.3--2.4]{KNU} gives continuity of \(d\).
Both spaces are Hausdorff by \cite[Theorem~2.5.5]{KNU}.
Each fiber is a finite orbit of \(\Delta/\Delta_1\), hence discrete.

Near a point of \(O\) with boundary coordinates \(q_i\), we take
\(q_i=t_i^{e_i}\) with \(T_i^{e_i}\in\Gamma_1\) unipotent.
In a marking on the punctured polydisk we use the convention
\(\widetilde F(z+\mathbf e_i)=T_i\widetilde F(z)\), where
\(\mathbf e_i\) is the \(i\)-th coordinate vector.
With \(z_i=\log(q_i)/(2\pi i)\) on the universal cover,
\(\Psi(t)=\exp(-\sum_i z_iN_i)\widetilde F(z)\) extends
holomorphically to the root polydisk by \cite[(4.12)]{Schmid}.
Continuation around the \(i\)-th branch gives
\begin{equation}\label{eq:root}
 \Psi(\ldots,e^{2\pi i/e_i}t_i,\ldots)
     =T_i\exp(-N_i)\Psi(t).
\end{equation}
At a point with vanishing coordinates indexed by \(I\), the
representative of the assigned orbit is
\(\exp(\sum_{j\notin I}z_jN_j)\Psi(t)\).
For \(i\in I\), the exponential \(\exp(-N_i)\) acts trivially
modulo the assigned orbit. For \(i\notin I\), the increment of
\(z_i\) cancels that exponential. In either case the representative
changes by \(T_i\) modulo the orbit. Compatibility
\eqref{eq:assigned} gives a logarithmic period map on the root
polydisk with group \(\Delta_1\) by
\cite[Definition~3.9 and Corollary~3.11]{DT}. By \eqref{eq:root}
the composite with \(d\) is invariant under the root
transformations and descends to the polydisk in the \(q_i\).
The local maps agree on overlaps by density of the interior
and the Hausdorff property of the target. They define a
continuous map \(\Phi_O\) whose restriction to the chosen cone
closure is \eqref{eq:point-orbit}.

\proofstep{2}{Compatibility on the cover}
The complement of the boundary in \(O_1\) is connected, since
the boundary has complex codimension one. Hence \(O_1\cap B_1\)
is a component of the cover of \(O\cap B\) corresponding to
the inverse image of \(\Gamma_1\) under monodromy. In the chosen
marking its monodromy group is exactly \(\Delta_1\).
Local boundary equations on \(X\) pull back to \(X_1\) as
\begin{equation}\label{eq:covered-units}
 p^*q_i=u_i\prod_j s_j^{a_{ij}},\qquad
 N'_j=\sum_i a_{ij}N_i,\qquad u_i\in\OO_{X_1}^\times .
\end{equation}
Each vanishing \(q_i\) has a positive exponent in some column,
so \(\sum_j N'_j\) lies in the relative interior of the old local
monodromy cone. Thus the assigned face stays the same. On a
further root cover of the \(s_j\) we can take roots of the units as
well. In the untwisted period map the monomial factors
cancel and the units change the limiting flag by the exponential
of a complex linear combination of the vanishing logarithms. Hence
the same assigned face gives a nilpotent orbit for the new flag.
By \cite[Definition~4.10 and Corollary~3.11]{DT}, the period map
on \(O_1\cap B_1\) admits the logarithmic extension
\(\Phi_{O_1}\) of (i). Agreement on the dense interior gives
\begin{equation}\label{eq:orbit-map-compatibility}
 d\circ\Phi_{O_1}=\Phi_O\circ p|_{O_1}.
\end{equation}

\proofstep{3}{Connected components of the orbit fibers}
Fix \(x\) as in (ii), set \(t=\pi(p(x))\), and let
\(A_t=\pi^{-1}(t)\). By the Stein factorization \eqref{eq:finite},
the component \(C\) of \(p^{-1}(A_t)\) through \(x\) is the
\(\pi_1\)-fiber through \(x\). Write \(C'\) for the component of the
\(\Phi_{O_1}\)-fiber through \(x\). By \eqref{eq:orbit-map-compatibility},
\(\Phi_{O_1}(C)\) lies in the discrete fiber of \(d\) above
\(\Phi_O(p(x))\). Connectedness gives \(C\subseteq C'\).

For the reverse inclusion, \(p(C')\) has constant \(\Phi_O\)-value
by the same identity. In particular its cone label remains \(\tau\).
Near any point labeled by \(\tau\), all strata meeting a small
coordinate polydisk are incident with the central stratum. Those
labeled by \(\tau\) belong to the same nilpotent cone closure by
\cite[Lemma~5.2 and Definition~5.4]{DT}. Thus each such union
is relatively open and closed in the locus with label \(\tau\).
The connected set \(p(C')\) therefore stays in the chosen closure.
There \(A_t\) is the connected component of the orbit fiber through
\(p(x)\), so \(p(C')\subseteq A_t\). Since \(C'\) is connected and
contains \(x\), we obtain \(C'\subseteq C\) and hence \(C'=C\).
\end{proof}

\subsection{Construction of the comparison morphism}

On a projective source, constancy on the connected fibers of
a proper morphism can be tested on curves. We formulate the
argument for proper algebraic spaces so that the same lemma
will apply to the nonprojective models of Section~\ref{sec:moduli}.

\Needspace{6\baselineskip}
\begin{lemma}[Contractions of the same curves]\label{lem:same-curves}
Let \(P\) be a projective variety over \(\C\). For \(i=1,2\), let
\(q_i:\,P\to Z_i\) be a surjective morphism to a proper algebraic
space with \((q_i)_*\OO_P=\OO_{Z_i}\). Suppose that \(q_1\) and
\(q_2\) contract the same integral curves in \(P\). Then there is a
unique isomorphism \(\mu:\,Z_1\to Z_2\) such that \(q_2=\mu\circ q_1\).
\end{lemma}

\begin{proof}
Let \(D\) be an irreducible component of a closed fiber of \(q_1\).
If \(q_2(D)\) had positive dimension, general hyperplane sections
of \(D\) would cut the generic fiber of \(D\to q_2(D)\) in a
nonempty finite scheme. A dominating component of the intersection
would then contain an integral curve through a closed point of
its quasi-finite locus. Such a curve lies in \(D\) and has
nonconstant \(q_2\)-image, contrary to the hypothesis. Hence
\(q_2\) is constant on every component and therefore on the
whole fiber by connectedness in the Stein factorization.
Interchanging \(q_1\) and \(q_2\) gives equality of the closed
fibers as sets.

To construct the isomorphism of algebraic spaces, let \(R\) be the reduced image
of \(q=(q_1,q_2)\) in \(Z_1\times Z_2\). Each projection
\(r_i:\,R\to Z_i\) is proper with singleton closed fibers, hence
finite. Since \(\OO_R\hookrightarrow q_*\OO_P\), the composite
\begin{equation}\label{eq:graph-descent}
 \OO_{Z_i}\longrightarrow(r_i)_*\OO_R
       \lhook\joinrel\longrightarrow(q_i)_*\OO_P=\OO_{Z_i}
\end{equation}
is the identity. Since the second arrow is injective, both
arrows are isomorphisms. Finiteness now gives \(R\simeq Z_i\)
via \(r_i\). Surjectivity of \(q_1\) and reducedness of \(Z_1\)
give uniqueness of \(\mu=r_2\circ r_1^{-1}\).
\end{proof}

Theorem~\ref{thm:comparison} requires just one direction of
the curve argument. By ampleness of \(A\) in
\eqref{eq:bfmt-map}, we need only show that \(g^*A\) has
degree zero on each curve contracted by \(\pi\).

\Needspace{17\baselineskip}
\begin{proposition}[The Griffiths line on the completion]\label{prop:comparison}
Let \(X\) be a compatible model in Definition~\ref{def:monodromy-complex}
and \(\pi\) the quotient in \eqref{eq:stein}. Fix a sufficiently
divisible \(n>0\) and take \(g,A,\mathcal L_{X,n}\) as in
\eqref{eq:bfmt-map}. Then the following hold.
\begin{enumerate}
\item The morphism \(g\) factors uniquely through \(\pi\) as
\begin{equation}\label{eq:comparison}
          X\xrightarrow{\ \pi\ }T\xrightarrow{\ \beta\ } S.
\end{equation}
\item The line bundle \(\beta^*A\) satisfies
\(\pi^*\beta^*A\simeq\mathcal L_{X,n}\).
\item An integral complete curve \(C\subset T\) is contracted by
\(\beta\) if and only if \(\deg_C\beta^*A=0\).
\end{enumerate}
\end{proposition}

\begin{proof}[Proof of Theorem~\ref{thm:comparison} and Proposition~\ref{prop:comparison}]
\proofstep{1}{Constancy of the graded periods}
We apply \cite[Theorem~5.2(4)]{BFMT} to \(B_1\to Y'\)
on the log smooth pair \((X_1,X_1\setminus B_1)\). The composite
period map is locally liftable on \(B_1\), and the extension equals
\(gp\) by separatedness. Unipotence of the local monodromies
on \(X_1\) gives
\begin{equation}\label{eq:covered-line}
       (gp)^*A\simeq\overline L_1^{\otimes n}.
\end{equation}
Here \(\overline L_1\) is the extended Griffiths line of \(p^*\VV\),
and \(A\) is the same power on \(S\) as in \eqref{eq:bfmt-map}.

Let \(C\) be a complete integral curve in a fiber of \(\pi_1\).
Work on the open subset of its normalization lying over the
general stratum. By \eqref{eq:assigned}, the relative interior
of the actual cone lies in \(\tau^\circ\) for the assigned cone
\(\tau\), and the limiting flag gives a nilpotent orbit for all
of \(\tau\). The two cones have the same weight filtration \(W\).
Every element of \(\tau\) lowers \(W\) by two, so changing the
flag within the orbit fixes every graded flag.
By Lemma~\ref{lem:covered-fibers}, the possible graded flags
on a marked disk in the curve therefore lie in a single orbit
of the countable group \(\Delta_1\). A continuous map from a
connected disk to a countable subset of a flag variety is constant.
For the zero cone the same argument applies to the pure flag.

\proofstep{2}{Degree on the complete curve}
To compute the degree we must also control the points of the
normalization above deeper strata.
A rational interior element of \(\tau\) gives primitive
polarizations preserved by the tubular monodromy because
\(\Delta_1\) centralizes \(\tau\). The stabilizer of the
constant flag in the corresponding real isometry group is compact.
Its intersection with the integral group is finite, and the
Lefschetz decomposition gives finite monodromy on the graded
pieces. For \(\tau=0\) the original polarization gives the same
conclusion. The highest Hodge line of
\(\operatorname{Griff}(p^*\VV)\) on the general stratum
comes from a single pure piece of the nearby cycles. Indeed,
the weight filtration on the highest Hodge line has just one
nonzero graded piece, of rank one, and strictness identifies
that piece with the highest Hodge line of the corresponding
graded variation. Its pullback to the normalization, including the points
above deeper strata, is the Schmid extension of that line
\cite[\S2.5.3, Lemma~2.16(3) and the proof of Lemma~2.21]{BFMT}.
On a finite cover killing the graded monodromy the line becomes
constant on the open curve and extends trivially to its smooth
compactification. Functoriality under unipotent pullback
\cite[Lemma~5.6]{BFMT} now gives
\begin{equation}\label{eq:degree}
 \deg_C\overline L_1=0,\qquad \deg_C (gp)^*A=0.
\end{equation}
Since \(A\) is ample, \(gp\) contracts \(C\).

\proofstep{3}{Descent to the completion}
The curve argument in Lemma~\ref{lem:same-curves} shows that \(gp\)
is constant on every fiber of \(\pi_1\). For \(t\in T\),
\(p^{-1}(\pi^{-1}(t))=\pi_1^{-1}(b^{-1}(t))\) is a finite union of
such fibers. Since \(p\) is surjective, \(g(\pi^{-1}(t))\) is
finite. Connectedness of \(\pi^{-1}(t)\) makes the image a point.

We now descend \(g\) as a morphism. For each affine open
\(U\subset S\), set
\begin{equation}\label{eq:compare-open}
 W=T\setminus\pi(X\setminus g^{-1}U),\qquad
 \OO_S(U)\longrightarrow\OO_X(\pi^{-1}W)=\OO_T(W).
\end{equation}
Properness of \(\pi\) makes \(W\) open. The sets \(W\)
cover \(T\) by constancy on the fibers. The corresponding maps
\(W\to U\) agree on overlaps after pullback along \(\pi\),
hence agree since \(T\) is reduced and \(S\) separated.
They glue to \(\beta:\,T\to S\) with \(g=\beta\pi\).
On \(B\), both \(\pi\) and \(g\) induce \(f|_B\), whose image
is dense in \(Y'\). Hence \(\beta|_{Y'}=\id\), which gives
birationality and uniqueness. Properness follows from properness
of \(T\) and separatedness of \(S\).

The factorization gives
\(\pi^*\beta^*A=g^*A\simeq\mathcal L_{X,n}\) by
\eqref{eq:bfmt-map}. By the projection formula and ampleness of
\(A\), a complete integral curve on \(T\) has degree zero against
\(\beta^*A\) precisely when \(\beta\) contracts the curve.
\end{proof}

\subsection{Passage to the closed period image}

The finite morphism \(\nu:\,Y'\to Y\) may have degree greater
than one. The Griffiths line allows us to extend \(\nu\) across
the boundary without introducing positive-dimensional fibers.

\Needspace{7\baselineskip}
\begin{corollary}[Comparison with the closed image]\label{cor:closed-image}
Let \(\nu:\,Y'\to Y\) be the finite map in \eqref{eq:open} and
\(\beta:\,T\to S\) the morphism in \eqref{eq:comparison}.
Let \(g_Y:\,X\to Y^{\BB}\) be the extension of \(B\to Y\) given by
\cite[Theorem~5.2(4)]{BFMT}. Then the following hold.
\begin{enumerate}
\item \(S\) is normal and \(g_*\OO_X=\beta_*\OO_T=\OO_S\).
\item The map \(\nu\) extends uniquely to a finite morphism
\(c:\,S\to Y^{\BB}\) with \(c^{-1}(Y)=Y'\) and \(g_Y=c\circ g\).
\item If \(\dim Y=1\), then \(\beta\) is an isomorphism and
\(\deg(c\circ\beta)=[\C(Y'):\C(Y)]\).
\end{enumerate}
\end{corollary}

\begin{proof}
The two Griffiths polarizations have the same pullback to \(X\).
Descent of their sections along \(g\) depends on the normality
of \(S\).

\proofstep{1}{Normality and the direct image}
Let \(L\) be a descended power of the Griffiths line on \(Y'\).
Its full section ring, identified with the regular functions on
the normal total space of \(L^\vee\), is integrally closed.
Consider the subring of sections of moderate growth in
\cite[Definition~5.1]{BFMT}. An element of its fraction field
integral over the subring belongs to the full section ring.
Applying scalar dilations and inverting a Vandermonde matrix
shows that each homogeneous component is again integral over
the subring. For a component \(u\) of degree \(j\), the term
of degree \(rj\) in a monic relation of degree \(r\) gives
\begin{equation}\label{eq:normal-mg}
 u^r+\sum_{i=1}^r a_i u^{r-i}=0,\qquad
 \deg a_i=ij,\qquad
 \lVert u\rVert\le 2\max_{1\le i\le r}\lVert a_i\rVert^{1/i}.
\end{equation}
The inequality is the elementary root bound in a unit frame.
Thus moderate growth of the coefficients implies moderate growth
of \(u\). The subring is integrally closed, so its \(\Proj\) is
normal. Since \(\beta\) is proper and birational,
\(\beta_*\OO_T=\OO_S\). Now \(g_*\OO_X=\OO_S\) follows from
\(g=\beta\pi\) and \eqref{eq:stein}.

\proofstep{2}{Construction of the finite morphism}
Choose \(n>0\) sufficiently divisible for both images and large
enough that \(A_Y=\OO_{Y^{\BB}}(n)\) is very ample.
By \cite[Theorem~5.2(4)]{BFMT} and Step~1,
\begin{equation}\label{eq:to-image-line}
 g_Y^*A_Y\simeq\mathcal L_{X,n}\simeq g^*A,\qquad
 g_*\OO_X=\beta_*\OO_T=\OO_S .
\end{equation}
The projection formula identifies \(H^0(S,A)\) with
\(H^0(X,g^*A)\). Pull a basis of \(H^0(Y^{\BB},A_Y)\) back
along \(g_Y\) and descend the resulting sections along \(g\).
By surjectivity of \(g\), these sections of \(A\) have no
common zero and satisfy the equations of the embedded image
of \(Y^{\BB}\). They define a morphism
\begin{equation}\label{eq:finite-image}
  c:\,S\longrightarrow Y^{\BB},\qquad g_Y=cg,\qquad c^*A_Y\simeq A .
\end{equation}
The restriction of \(c\) to \(Y'\) agrees with \(\nu\) on the
dense image of \(B\). Separatedness of \(Y^{\BB}\) gives equality
on \(Y'\) and uniqueness of the extension. Since \(A\) is ample,
no fiber of \(c\) contains a curve. Hence \(c\) is proper and
quasi-finite, and therefore finite. The dense open immersion
\(Y'\hookrightarrow c^{-1}(Y)\) is proper over \(Y\) since \(\nu\)
is finite and \(c^{-1}(Y)\) is separated over \(Y\). Consequently
\(c^{-1}(Y)=Y'\).

\proofstep{3}{The curve case}
If \(\dim Y=1\), then \(\beta\) is a proper birational morphism
between normal curves, hence an isomorphism. Since \(c\) restricts
to \(\nu\), the degree of \(c\beta\) is \([\C(Y'):\C(Y)]\).
\end{proof}

\subsection{A criterion for relative ampleness}
Since \(c\) is finite, \(c\beta\) and \(\beta\) contract the
same curves. The search for a relatively ample divisor on \(T\)
therefore reduces to positivity along the fibers of \(\beta\).
We give a criterion in terms of local monodromy and derivatives
of extension classes. For background on extensions and limits
of Hodge structures, see \cite[\S\S3.5 and 11.2]{PS}.

For a cone \(\tau\), let \(W_\tau\) be the monodromy weight
filtration of any element of \(\tau^\circ\), centered at \(w\)
on \(H\) and at zero on \(\fg\). Write \(\kappa\preceq\tau\) for
a face inclusion in a marked chart. When \(W_\kappa=W_\tau=W\),
write \([x]\) for the symbol of \(x\in\tau\) in
\(\Gr^W_{-2}\fg_\R\), even if \(x\) belongs to a face with a
different weight filtration.

\Needspace{12\baselineskip}
\begin{definition}[Graded periods and adjacent derivatives]\label{def:adjacent}
On a stratum with assigned cone \(\kappa\), the \emph{graded period
map} records the Hodge filtrations on the \(\Gr_k^{W_\kappa}H\)
in a flat marking. Put \(W=W_\kappa\). For a tangent vector \(\xi\)
in the kernel of the differential of the graded period map, the
\emph{adjacent derivative} \(v(\xi)\) is the simultaneous derivative
of the induced filtrations on the two-step quotients \(W_k/W_{k-2}\).
In the graded Lie algebra, horizontality gives
\begin{equation}\label{eq:adjacent-derivative}
 v(\xi)\in(\Gr^W_{-1}\fg_\C)^{-1,0},\qquad
 i[v(\xi),\overline{v(\xi)}]\in\Gr^W_{-2}\fg_\R .
\end{equation}
The local construction in \eqref{eq:flag-coordinates} identifies
\(v(\xi)\) with the weight \(-1\) symbol of the derivative of the
limiting flag.
\end{definition}

The bracket in \eqref{eq:adjacent-derivative} and the symbols of
the monodromy logarithms lie in the same real vector space.
We shall evaluate both by a linear form on that space.

\Needspace{16\baselineskip}
\begin{definition}[Heights and supporting forms]\label{def:height}
A \emph{height} on a combinatorial monodromy complex is a
nonnegative function \(h\), homogeneous of degree one and linear
with rational coefficients on each cell. The functions on the
cells must agree under face identifications and changes of marking.

A family of \emph{supporting forms} for \(h\) consists of a real
linear form \(m_\kappa:\,\Gr^{W_\kappa}_{-2}\fg_\R\to\R\) for
each nonzero cell \(\kappa\). The forms must be parallel in tubular
markings on the neat cover \eqref{eq:finite}, of type \((1,1)\)
in the dual along the graded period fibers, and satisfy
\begin{equation}\label{eq:hyp}
 \begin{aligned}
 m_\kappa([x])&=h(x) &&(x\in\kappa),\\
 m_\kappa([x])&>h(x) &&(x\in\tau\setminus\kappa,\
               \kappa\preceq\tau,\ W_\tau=W_\kappa),\\
 m_\kappa(i[v,\bar v])&>0 &&(v\ne0).
 \end{aligned}
\end{equation}
In the last line \(v\) ranges over the adjacent derivatives
\eqref{eq:adjacent-derivative} of Definition~\ref{def:adjacent}
on strata assigned to \(\kappa\).
\end{definition}

The first line of \eqref{eq:hyp} prescribes the boundary
coefficients. The next two give strict inequalities for changes
of cone and for variation of adjacent extensions, respectively.

\Needspace{10\baselineskip}
\begin{theorem}[Relative ampleness]\label{thm:projectivity}
Let \(X\xrightarrow{\pi}T\xrightarrow{\beta}S\) be the factorization
in \eqref{eq:comparison}. Suppose that the monodromy complex carries
a height \(h\) with supporting forms \(m_\kappa\) as in
Definition~\ref{def:height}.
Let \(D_j\) be the components of \(X\setminus B\), with logarithms
\(N_j\) as in \eqref{eq:log-meridian}. Then the following hold.
\begin{enumerate}
\item There is a rational Cartier divisor \(H\) on \(T\), supported
on \(T\setminus Y'\), such that
\begin{equation}\label{eq:intro}
 \pi^*H=-\sum_j h(N_j)D_j .
\end{equation}
\item The divisor \(H\) is \(\beta\)-ample. In particular, \(T\)
is projective.
\end{enumerate}
\end{theorem}

We prove the criterion in Section~\ref{sec:divisor} by deriving
the intersection formula \eqref{intro-class}. The remaining
question is how to choose rational boundary coefficients whose
supporting forms satisfy both inequalities in \eqref{eq:hyp}.

\section{Heights on a complex of nilpotent cones}\label{h-section}

We begin with the linear algebra of a single nilpotent orbit.
Let \(\sigma\) be a sharp rational nilpotent cone admitting a
polarized nilpotent orbit of weight \(w\) on \(H_\Z\). Write
\(E_\sigma=\operatorname{span}_\R\sigma\) and
\(W_\sigma=W(A)\) for \(A\in\sigma^\circ\).

Subdividing \(\sigma\) preserves the existence of a polarized
orbit. Indeed, let \(N_j\) generate \(\sigma\) and
\(F_{\mathrm{lim}}\) be the limiting flag of the ambient orbit.
For any rational polyhedral subcone the translated flag
\(\exp(iR\sum_j N_j)F_{\mathrm{lim}}\) works for \(R\) sufficiently
large, since adding nonnegative combinations of the new generators
keeps every ambient imaginary coefficient at least \(R\).
The subcone inherits the weight filtration of the smallest
ambient face containing its relative interior
\cite[\S1.2.2 and Lemma~1.2.3]{KNU}.

\Needspace{6\baselineskip}
\begin{definition}[Finite marked complex]\label{def:marked-complex}
A \emph{finite marked complex} consists of sharp rational polyhedral
nilpotent cones admitting polarized nilpotent orbits of weight \(w\),
with face identifications induced by integral isometries. There are
finitely many cones and incidences up to transport. Each occurrence
of a face has its own incidence map. The lattice on \(E_\sigma\)
is \(E_\sigma\cap\End(H_\Z)\). A subdivision is \emph{compatible}
if the subdivisions agree under all face identifications and changes
of marking.
\end{definition}

On \(\Gr^{W_\sigma}H_\R\) let \(Y\) denote the centered grading
operator. For \(A\in\sigma^\circ\), write \(e_A\) for the raising
operator in the \(\mathfrak{sl}_2\)-triple with lowering operator
induced by \(A\). Our normalization is
\begin{equation}\label{h-raising}
 [e_A,A]=Y,\qquad Y|_{\Gr_{w+j}^{W_\sigma}H_\R}=j\,\id.
\end{equation}
For a face inclusion \(P\preceq M\) with \(W_P=W_M\), each
\(x\in M\) acts in degree \(-2\) on \(\Gr^{W_P}H_\R\). Thus
for \(A\in P^\circ\) the trace \(\tr(e_A x)\) makes sense on
all of \(M\). The point of the following theorem is that the
same combination of traces works for every such \(M\).

\Needspace{19\baselineskip}
\begin{theorem}[Heights and simultaneous support]\label{thm:height}
Let \(\mathcal C\) be a finite marked complex as in
Definition~\ref{def:marked-complex}. Then \(\mathcal C\) admits a
compatible rational subdivision and a homogeneous rational piecewise
linear function \(h\) with the following properties.
\begin{enumerate}
\item The function \(h\) is positive away from zero, linear on each
subdivided cone and concave on each original cone.
\item Let \(\kappa\ne0\) be a subdivided cone and \(P\) the smallest
original face containing \(\kappa\). There is a positive real linear
combination \(M_\kappa\) of the operators \(e_A\) in
\eqref{h-raising}, with \(A\in P^\circ\), such that for every
marked incidence \(P\preceq M\) with \(W_M=W_P\),
\begin{equation}\label{h-support}
 \tr(M_\kappa x)\ge h(x)\quad(x\in M),\qquad
 \{x\in M:\tr(M_\kappa x)=h(x)\}=\kappa .
\end{equation}
\item The function \(h\) is invariant under changes of marking, and
the operators \(M_\kappa\) transform by conjugation.
\end{enumerate}
\end{theorem}

We prescribe rational heights on finitely many rays and recover
the slopes of their concave envelope as logarithmic derivatives
of Lefschetz determinants. The trace formula then extends those
slopes to horizontal brackets outside the span of the cone.

The choice of rays must ensure strict inequality on
\(M\setminus P\) for every incidence in (ii). To make the
choice in Lemma~\ref{h-selection}, we need to know how the
logarithmic derivatives behave near the faces of \(M\).

\subsection{Lefschetz determinants and concavity}
For the mixed Lefschetz theorems and the Hodge--Riemann bilinear
relations, see \cite[\S1]{Cattani} and the references therein.

\Needspace{12\baselineskip}
\begin{definition}[Lefschetz locus and determinant]\label{def:lefschetz}
For a nonzero cone \(\sigma\) in Definition~\ref{def:marked-complex},
put \(W=W_\sigma\) and \(H_j=\Gr^W_{w+j}H_\R\), with the lattice induced by
\(H_\Z\cap W_{w+j}\). The Lefschetz locus in \(E_\sigma\) consists
of the \(A\) for which every \(A^j:\,H_j\to H_{-j}\), \(j>0\),
is an isomorphism. We denote by \(\Omega_\sigma\) the component
containing \(\sigma^\circ\). In integral bases, each determinant
has constant sign on \(\Omega_\sigma\). With the signs chosen for
positivity, we put
\begin{equation}\label{h-det}
 \begin{aligned}
 p_\sigma(A)&=\prod_{j>0}
     \bigl|\det(A^j:\,H_j\longrightarrow H_{-j})\bigr|^j,\\
 D_\sigma&=\sum_{j>0}j^2\dim H_j=\tfrac12\tr(Y^2),\qquad
 V_\sigma=p_\sigma^{1/D_\sigma}.
 \end{aligned}
\end{equation}
With the signs fixed, the product in \eqref{h-det} extends to a polynomial
\(p_\sigma\) of degree \(D_\sigma>0\) on \(E_\sigma\). On the closure of
\(\Omega_\sigma\) we take its nonnegative \(D_\sigma\)-th root.
For any \(A\in\Omega_\sigma\), the Lefschetz isomorphisms determine
a raising operator \(e_A\) by the same convention as in
\eqref{h-raising}.
\end{definition}

If \(F\preceq\sigma\) and \(W_F=W_\sigma\), the graded lattices for
the two cones coincide, so \(p_\sigma|_{E_F}=p_F\).

Already for a direct sum of two rank-one elliptic degenerations,
strictness in \eqref{h-support} restricts the choice of heights.
Let \(N_1,N_2\) be the primitive integral generators of the two
monodromy rays. In suitable integral bases, \(xN_1+yN_2\) acts
from \(H_1\) to \(H_{-1}\) by \(\operatorname{diag}(x,y)\).
On \(M=\{x\ge y\ge0\}\) we have \(p_M=xy\). The diagonal face
\(P\) has the same weight filtration as \(M\), and every raising
operator from \(P^\circ\) pairs with \((x,y)\) by a positive
multiple of \(x+y\). For the height \(x+y\), equality on \(P\)
forces equality on all of \(M\). Choosing \(h(x,y)=x+2y\) gives
\begin{equation}\label{h-diagonal-example}
 m_P(x,y)=\tfrac32(x+y),\qquad m_P(x,y)-h(x,y)=\tfrac12(x-y).
\end{equation}
The other face \(y=0\) has smaller degree and imposes no such
condition. We now compute the first two derivatives of
\(\log p_\sigma\). The first gives the trace formula, the
second the strict concavity needed for uniqueness of the
maximizer.

\Needspace{16\baselineskip}
\begin{lemma}[Logarithmic concavity and the normalized determinant]\label{h-curvature}
Let \(\sigma\ne0\) be a cone with Lefschetz component
\(\Omega_\sigma\) as in Definition~\ref{def:lefschetz}.
Let \(p_\sigma,V_\sigma\) be the functions in \eqref{h-det}.
Then the following hold.
\begin{enumerate}
\item For \(A\in\Omega_\sigma\), the Hessian of \(\log p_\sigma\)
is negative definite on \(E_\sigma\), and
\begin{equation}\label{h-grad}
 (d\log p_\sigma)_A(X)=\tr(e_A X)\qquad(X\in E_\sigma).
\end{equation}
\item The cone \(\Omega_\sigma\) is convex and \(V_\sigma\) is
concave on \(\Omega_\sigma\). At every \(A\in\Omega_\sigma\),
\(\ker(d^2V_\sigma)_A=\R A\).
\item For \(A\in\Omega_\sigma\) and
\(X\in\overline{\Omega_\sigma}\setminus\{0\}\),
\((dV_\sigma)_A(X)>0\).
\end{enumerate}
\end{lemma}

\begin{proof}
We compute the Hessian of \(\log p_\sigma\) as a primitive
pairing in the adjoint representation. Passing to the homogeneous
function \(V_\sigma\) leaves a single null direction, the radial
one.

\proofstep{1}{The primitive pairing on the adjoint representation}
Fix the limiting flag \(F_{\mathrm{lim}}\) of a polarized orbit.
Every \(A\in\sigma^\circ\) polarizes the same limiting mixed Hodge
structure and acts with type \((-1,-1)\)
\cite[Theorem~(2.3)(ii)--(iii)]{CK}.
Deligne's real splitting commutes with all these operators
\cite[Proposition~(2.20)]{CKS}. Since they span \(E_\sigma\), every
\(X\in E_\sigma\) has pure degree \(-2\) in the splitting and
is determined by its action on the associated graded space.

The polarization pairs \(H_j\) perfectly with \(H_{-j}\), and
\(Y\) and all \(A\in E_\sigma\) are infinitesimal isometries.
For \(A\in\Omega_\sigma\) the involution \(U\mapsto-U^\dagger\),
where \(\dagger\) denotes the adjoint for the bilinear
polarization, fixes \(Y\) and \(A\). By uniqueness the involution
also fixes \(e_A\). The primitive decomposition respects the Hodge
bigrading, so \(e_A\) has type \((1,1)\)
\cite[Definition~2.3(4) and Theorem~3.1]{Cattani}.

We use the convention \(i^{p-q}Q(v,\bar v)>0\) of
\cite[(1.3)]{CK} on nonzero pure vectors of type \((p,q)\).
On endomorphisms we use the form
\begin{equation}\label{h-trace-form}
 Q_{\fg}(U,V)=\tr(U^\dagger V),\qquad
 Q_{\fg}(U,V)=-\tr(UV)\quad(U,V\in\fg).
\end{equation}
The two eigenspaces of \(\dagger\) are orthogonal for the perfect trace
pairing, so the restriction to \(\fg\) is nondegenerate.
The grading induced by \(Y\) gives the monodromy filtration centered at
zero on \(\fg\), by the Lefschetz isomorphisms in the adjoint
representation.
At a pure Hodge structure, an endomorphism \(U\) of type
\((a,-a)\) has Hodge adjoint \((-1)^a\overline U^\dagger\). For an
orthonormal Hodge basis \((v_j)\) we obtain
\(i^{2a}Q_{\fg}(U,\overline U)=\sum_j\|Uv_j\|^2\).
The endomorphism filtration along the nilpotent orbit transforms by
conjugation, so the induced nilpotent orbit on \(\fg\) has
logarithms \(\ad N\) and polarization \(Q_{\fg}\).
For \(A\in\sigma^\circ\), the primitive summand of degree \(r\ge0\)
is thus polarized by \(Q_{\fg}(U,(\ad A)^rV)\)
\cite[Definition~(1.16) and Theorem~(2.3)]{CK}.
A simultaneous shift of both Hodge indices, when needed to make them
nonnegative, leaves the sign \(i^{p-q}\) unchanged.

\proofstep{2}{The sign throughout the Lefschetz component}
To extend the sign from \(\sigma^\circ\) to \(\Omega_\sigma\)
we show that the primitive form stays nondegenerate. For
\(A\in\Omega_\sigma\) and \(r\ge0\), write \(L=\ad A\) and
\(\fg_r=\Gr_r^W\fg\). The adjoint \(\mathfrak{sl}_2\)-representation
gives
\begin{equation}\label{h-primitive-splitting}
 \fg_r=P_r(A)\oplus L\fg_{r+2},\qquad
 P_r(A)=\ker\bigl(L^{r+1}:\,\fg_r\to\fg_{-r-2}\bigr).
\end{equation}
Since \(L^r\) identifies \(\fg_r\) with \(\fg_{-r}\), the form
\(Q_{\fg}(U,L^rV)\) is nondegenerate on \(\fg_r\).
Skew-adjointness of \(L\) for \(Q_{\fg}\) makes the two summands
orthogonal. On \(P_2(A)\) only complementary types \((p,q)\)
and \((2-p,2-q)\) pair. The restriction to the real subspace of
type \((1,1)\) is therefore nondegenerate. Its dimension is
\(\dim_\C\fg^{1,1}-\dim_\C\fg^{2,2}\) by injectivity of \(L\)
in degree four, so the signature is constant on \(\Omega_\sigma\).
The primitive polarization at any point of \(\sigma^\circ\) now
gives \(\tr\bigl(u\,L^2(u)\bigr)<0\) for every nonzero real
\(u\in P_2(A)^{1,1}\) throughout \(\Omega_\sigma\).

\proofstep{3}{Differentiating by conjugation}
A commuting direction \(X\) of degree \(-2\) is tangent to a
change of graded basis. We make the calculation for an arbitrary
Lefschetz operator \(A\) of degree \(-2\), since rescaling at a
face may take us outside \(E_\sigma\). Put \(Z=-[e_A,X]/2\).
Then \(Z\) has degree zero and \([Z,A]=-[Y,X]/2=X\).
Along \(A_t=\Ad(e^{tZ})A\), the map \(A_t^j\) is obtained from
\(A^j\) by left multiplication by \(e^{tZ}|_{H_{-j}}\) and right
multiplication by \(e^{-tZ}|_{H_j}\). Differentiation of the
weighted product and of the raising operator gives
\begin{equation}\label{h-derivative}
 \begin{aligned}
 d(\log |p_\sigma|)_A(X)
 &=\sum_{j>0}j\bigl(\tr(Z|_{H_{-j}})-\tr(Z|_{H_j})\bigr)
   =-\tr(YZ)=\tr(e_A X),\\
 (de)_A(X)&=[Z,e_A]=\tfrac12[e_A,[e_A,X]] .
 \end{aligned}
\end{equation}
For the last equality in the first line, cyclicity gives
\(-\tr([e_A,A]Z)=\tr(e_A[Z,A])=\tr(e_A X)\).
For the second line we differentiate \(e_{A_t}=\Ad(e^{tZ})e_A\).
The raising operator is the unique degree-two solution of
\([e_A,A]=Y\). The linear system has full column rank by the
adjoint Lefschetz decomposition, so the solution varies analytically
and conjugates with \(A\) under every grading-preserving change of basis.

\proofstep{4}{The Hessian and its radial kernel}
For \(A\in\Omega_\sigma\) and \(X\in E_\sigma\), every point of
the line \(A+tX\) commutes with \(X\). We can therefore
differentiate the first identity of \eqref{h-derivative} along
the line using the second. A nonzero \(X\) is a lowest weight
vector of weight \(-2\) in a string of length three. The highest
weight vector \(u=(\ad e_A)^2X/4\) satisfies \((\ad A)^2u=X\).
Since \(e_A\) and \(X\) have types \((1,1)\) and \((-1,-1)\),
respectively, \(u\) is real of type \((1,1)\). Step~2 gives
\begin{equation}\label{h-hessian}
 (d^2\log p_\sigma)_A(X,X)=2\tr\bigl(u(\ad A)^2u\bigr)<0
 \qquad(X\ne0).
\end{equation}
To pass from \(\log p_\sigma\) to \(V_\sigma\), put
\(g=-(d^2\log p_\sigma)_A\). Euler's identity gives
\(\tr(e_AA)=D_\sigma\), \(g(A,X)=(d\log p_\sigma)_A(X)\)
and \(g(A,A)=D_\sigma\). Consequently
\begin{equation}\label{h-radial}
 \frac{D_\sigma}{V_\sigma(A)}(d^2V_\sigma)_A(X,X)
 =-g(X,X)+\frac{g(A,X)^2}{D_\sigma}.
\end{equation}
By Cauchy--Schwarz the right side is nonpositive, with equality
precisely for \(X\in\R A\).

\proofstep{5}{Convexity of the domain}
To deduce global concavity we prove that \(\Omega_\sigma\) is
convex. The set \(K=\{A\in\Omega_\sigma:p_\sigma(A)\ge1\}\)
is closed in \(E_\sigma\) since \(p_\sigma\) vanishes on the
boundary of \(\Omega_\sigma\). Radial expansion retracts
\(\Omega_\sigma\) onto \(K\), so \(K\) is connected. By
\eqref{h-hessian} the set is locally convex.

Any two points of \(K\) can therefore be joined by a polygonal
path in \(K\). A sequence of paths of lengths tending to the
infimum, parametrized at constant speed on the unit interval,
is equicontinuous and stays in a compact ball. A subsequence
converges uniformly to a path in \(K\) of minimal length by lower
semicontinuity of length. Local convexity makes every sufficiently
short subarc a segment, so the entire path is a segment. Thus
\(K\) is convex. Its nested positive dilates cover
\(\Omega_\sigma\), and \eqref{h-radial} gives concavity of
\(V_\sigma\) on the whole cone.

\proofstep{6}{Strict positivity of the differential}
An open convex cone satisfies
\(\Omega_\sigma+\overline{\Omega_\sigma}\subset\Omega_\sigma\)
because a small ball in the cone translates into the closure, whose
interior is the cone. For \(0\ne X\in\overline{\Omega_\sigma}\)
the function \(t\mapsto V_\sigma(A+tX)\) stays positive for \(t\ge0\).
If \(X\) is independent of \(A\), the function has strictly
negative second derivative, so positivity on the whole half-line forces
its derivative at zero to be positive. If \(X\) is proportional to \(A\),
the multiple must be positive, since otherwise the ray \(A+tX\) would
pass through zero inside the open cone. Homogeneity then gives
\((dV_\sigma)_A(X)>0\).
\end{proof}

\subsection{The determinant and its logarithmic differential at a face}

Green, Griffiths and Robles \cite[Lemma~B.10 and Corollary~B.11]{GGRS}
give criteria for equality of the weight filtrations of nested
monodromy cones and identify the maximal set of branches with a
given filtration. We compare the degrees in \eqref{h-det},
forming the determinant of each face on its own weight-graded
space. For every nonzero face \(F\preceq\sigma\),
\begin{equation}\label{h-d-jump}
 D_F\le D_\sigma,\qquad D_F=D_\sigma\ \Longleftrightarrow\
 W_F=W_\sigma .
\end{equation}
On a Jordan string of length \(m+1\), the positive centered weights
\(m,m-2,\ldots\) contribute \(m(m+1)(m+2)/6\) to \(D_F\).
The ranks contribute the same number since
\(\sum_{j=1}^m j(m+1-j)=m(m+1)(m+2)/6\). Thus
\(D_F=\sum_{j\ge1}j\,\rk(B^j)\) for \(B\in F^\circ\).
For \(A\in\sigma^\circ\) and \(t>0\), the same rank formula
applied to \(B+tA\) gives \(D_\sigma\). As \(t\downarrow0\),
ranks can only drop, so equality of the weighted sums forces
every rank to stay constant. In the splitting of
Lemma~\ref{h-curvature}, the rank of \((B+tA)^j\) is the sum
of the ranks of its degree \(-2j\)
blocks. Each block rank can only drop, so all block ranks stay
constant as well. In particular \(B^j:\,H_j\to H_{-j}\) is an
isomorphism for each \(j>0\), which characterizes
\(W_\sigma=W(B)\). The converse follows from the definition of
\(D_\sigma\). When the filtrations differ, \(p_\sigma\) vanishes
on \(F^\circ\), whereas \(p_F\) is positive there.

We next identify the directions along which the filtration of
\(F\) persists. For \(s\in\sigma\) let \(F\vee s\) denote the
least face containing \(F\) and \(s\), and \(M(s,W_F)\) the
relative monodromy filtration of \(s\) with respect to \(W_F\).
For \(B\in F^\circ\) and \(s\ne0\), translating the limiting flag
by \(\exp(iR\sum_j N_j)\) for \(R\) sufficiently large gives
a two-variable nilpotent orbit with generators \(B,s\), both
nonnegative combinations of the original \(N_j\). Since
\(B+s\in(F\vee s)^\circ\), the relative weight filtration theorem
\cite[Proposition~(4.72)]{CKS} gives
\begin{equation}\label{h-relative}
 W_{F\vee s}=W(B+s)=M(s,W_F).
\end{equation}
For \(s=0\) the same identity follows from the definition.

For \(0\ne F\preceq\sigma\), define
\begin{equation}\label{h-largest-face}
 \begin{aligned}
 Q_\sigma(F)&=\{s\in\sigma:W_{F\vee s}=W_F\}\\
            &=\{s\in\sigma:s(W_F)_k\subseteq(W_F)_{k-2}
                                \text{ for all }k\}.
 \end{aligned}
\end{equation}
The set \(Q_\sigma(F)\) is the largest face containing \(F\) with
filtration \(W_F\). Indeed, \(W_{F\vee s}=W_F\) implies that \(s\)
lowers \(W_F\) by two. Conversely, if \(s\) lowers
\(W_F\) by two, \(W_F\) itself satisfies the defining conditions for
\(M(s,W_F)\), since \(s\) acts trivially on each \(\Gr^{W_F}_j\).
The set of such \(s\) is closed under addition and nonnegative
scaling. If \(s_1+s_2\) belongs to the set, the inclusions
\(F\preceq F\vee s_i\preceq F\vee(s_1+s_2)\) and
\eqref{h-d-jump} show that both summands belong to the set.
Thus \(Q_\sigma(F)\) is a face, necessarily the largest one with
the stated property. For \(F\preceq J\) and \(s\in Q_\sigma(F)\),
choose \(a\in J^\circ\). By \eqref{h-relative},
\(W_J=M(a,W_F)\) and \(W_{J\vee s}=M(a,W_{F\vee s})\).
Since \(W_{F\vee s}=W_F\), uniqueness of the relative monodromy
filtration gives \(W_{J\vee s}=W_J\). Hence
\begin{equation}\label{h-nesting}
             Q_\sigma(F)\subseteq Q_\sigma(J).
\end{equation}

The degree drop in \eqref{h-d-jump} also gives the order of
vanishing along \(F\) in a direction entering \(\sigma^\circ\).
More importantly, the leading coefficient factors into a
polynomial on the face and a polynomial in the direction of
approach.

\Needspace{10\baselineskip}
\begin{lemma}[Leading term along a face]\label{h-initial}
Let \(F\ne0\) be a face of \(\sigma\). With the notation of
\eqref{h-det}, set \(d=D_\sigma-D_F\).
Then there is a homogeneous polynomial \(K_{\sigma,F}\) on
\(E_\sigma\) of degree \(d\) with the following properties.
\begin{enumerate}
\item For every \((B,C)\in E_F\times E_\sigma\),
\begin{equation}\label{h-initial-eq}
 p_\sigma(B+tC)=t^d p_F(B)K_{\sigma,F}(C)\pmod{t^{d+1}} .
\end{equation}
\item If \(C\in\sigma\) and \(F\vee C=\sigma\), then
\(K_{\sigma,F}(C)>0\).
\item If \(W_F=W_\sigma\), then \(K_{\sigma,F}=1\).
\end{enumerate}
\end{lemma}

\begin{proof}
We rescale \(B+tC\) to separate two commuting Lefschetz
actions. Computing the limiting logarithmic derivative along
\(F\) then determines both the vanishing order and the factor
\(p_F(B)\).

\proofstep{1}{Two commuting Lefschetz actions}
Fix \(B\in F^\circ\) and \(C\in\sigma\) with \(F\vee C=\sigma\).
Put \(W'=W_F\) and \(W=W_\sigma\). In the real splitting of
Lemma~\ref{h-curvature} the centered grading \(Y\) of \(W\)
makes every element of \(E_\sigma\) homogeneous of degree \(-2\).
Since \(\Ad(a^Y)B=a^{-2}B\) for \(a>0\),
uniqueness of the monodromy filtration makes \(W'=W(B)\) invariant
under \(a^Y\). A splitting of \(W'\) on each \(Y\)-eigenspace gives a
grading \(Y_1\) commuting with \(Y\). For \(Y_2=Y-Y_1\) the
\(Y_1\)-degrees of \(B\) are at most \(-2\), and those of \(C\) are at most
zero because \(C\) commutes with \(B\) and hence preserves \(W'\).
We denote the components
of bidegrees \((-2,0)\) and \((0,-2)\) in \(B\) and \(C\) by
\(B_0\) and \(C_0\), respectively. The component of \(Y_1\)-degree
\(-2\) in \([B,C]=0\) gives \([B_0,C_0]=0\).

We write \(H_{r,s}\) for the joint eigenspace of \((Y_1,Y_2)\).
The Lefschetz isomorphisms on \(\Gr^{W'}\) give
\(B_0^r:\,H_{r,s}\simeq H_{-r,s}\) for \(r\ge0\), since \(B_0\)
has \(Y_2\)-degree zero. On each \(\Gr^{W'}_{w+r}\), the relative
filtration \(W=M(C,W')\) is centered at \(w+r\), so
\(C_0^s:\,H_{r,s}\simeq H_{r,-s}\) for \(s\ge0\).
Write \(e_1,e_2\) for the raising operators of \((B_0,Y_1)\)
and \((C_0,Y_2)\), respectively. Both \(C_0\) and \(Y_2\)
commute with \(B_0\) and \(Y_1\), so they preserve the primitive
spaces of \(B_0\). For a primitive vector \(u\) of degree \(r\),
the formula \(e_1B_0^j u=j(r-j+1)B_0^{j-1}u\) shows that both
operators commute with \(e_1\). Applying the same argument to
the second triple gives commutation with \(e_2\). Hence
\(B_0+C_0\) is Lefschetz for \(Y\), with raising operator
\(e_1+e_2\).

\proofstep{2}{The differential along the face}
Rescale \(B+tC\) and the tangent vector \(X\in E_F\) by the
same linear map. As \(t\downarrow0\),
\begin{equation}\label{h-rescaling}
 \begin{aligned}
 R_t(X)&=t^{-1}\Ad(t^{-Y_1/2})X,\\
 R_t(B+tC)&\longrightarrow B_0+C_0,\qquad
 R_t(X)\longrightarrow X_0\quad(X\in E_F).
 \end{aligned}
\end{equation}
Here \(X_0\) is the component of bidegree \((-2,0)\). Indeed,
\(B\) and \(X\) lower \(W'\) by two, while \(C\) preserves
\(W'\). On a component of \(Y_1\)-degree \(k\) the scaling
factor is \(t^{-1-k/2}\) for \(B\) and \(X\), and \(t^{-k/2}\)
for \(C\) in \(tC\). Only the indicated components survive.

Since \(t^{-Y_1/2}\) preserves the \(Y\)-eigenspaces, \(R_t\)
multiplies the signed determinant polynomial on endomorphisms of
\(Y\)-degree \(-2\) by a scalar independent of the argument.
The simultaneous rescaling therefore leaves the logarithmic
differential unchanged. The differential is continuous at
\(B_0+C_0\), and the limiting pair commutes since \([B+tC,X]=0\).
Although \(B_0+C_0\) may lie outside \(E_\sigma\), the calculation
in \eqref{h-derivative} applies and gives
\begin{equation}\label{h-first-derivative}
 \lim_{t\downarrow0}(d\log p_\sigma)_{B+tC}(X)
 =\tr((e_1+e_2)X_0)=\tr(e_1X_0)=(d\log p_F)_B(X).
\end{equation}
The term \(e_2X_0\) has trace zero because the product has \(Y_1\)-degree
\(-2\). On \(\Gr^{W'}\), \(e_1\) is the raising operator for \(B\),
and \(X_0\) is the endomorphism induced by \(X\).

\proofstep{3}{The vanishing order}
Taking \(X=B\) in \eqref{h-first-derivative} and applying
Euler's identity to \(f(t)=p_\sigma(B+tC)\), we obtain
\begin{equation}\label{h-order}
 \frac{tf'(t)}{f(t)}
   =D_\sigma-(d\log p_\sigma)_{B+tC}(B)
   \longrightarrow D_\sigma-D_F=d .
\end{equation}
The limit is the order of vanishing of \(f\) at zero. Since
\(f(t)>0\) for \(t>0\), the coefficient \(a_d(B,C)\) of \(t^d\)
is positive.

\proofstep{4}{Separation of the leading coefficient}
For fixed \(C\), all coefficients below degree \(d\) vanish for
\(B\in F^\circ\), hence identically on \(E_F\). We may therefore
differentiate the expansion in \(B\) without introducing lower
powers of \(t\). Dividing numerator and denominator by \(t^d\)
in the logarithmic derivative gives, for \(X\in E_F\),
\begin{equation}\label{h-leading-derivative}
 d_B\log a_d(B,C)(X)
 =\lim_{t\downarrow0}(d\log p_\sigma)_{B+tC}(X)
 =(d\log p_F)_B(X).
\end{equation}
Thus \(a_d(B,C)/p_F(B)\) is constant on the connected set
\(F^\circ\). Evaluating at any fixed \(B\in F^\circ\) gives a
homogeneous polynomial \(K_{\sigma,F}\) of degree \(d\) in \(C\).
The coefficient identities extend from \(F^\circ\times\sigma^\circ\)
to \(E_F\times E_\sigma\) by polynomial continuation.
Step~3 gives \(K_{\sigma,F}(C)>0\) even for boundary directions
with \(F\vee C=\sigma\). If \(W_F=W_\sigma\), then \(d=0\)
and \(p_\sigma(B)=p_F(B)\), so \(K_{\sigma,F}=1\).
\end{proof}

Along a straight line entering \(\sigma^\circ\), the tangential
limit follows from \eqref{h-first-derivative}. For the choice of
rays we need the limit along arbitrary paths, including paths
tangent to a succession of faces. The largest face
\(Q_\sigma(F)\) in \eqref{h-largest-face} describes exactly
which directions have a finite limit.

\Needspace{11\baselineskip}
\begin{proposition}[Limits of logarithmic differentials]\label{h-boundary}
Let \(0\ne F\preceq\sigma\), \(B\in F^\circ\) and
\(Q=Q_\sigma(F)\) as in \eqref{h-largest-face}.
Suppose that \(x_n\in\sigma^\circ\) and \(x_n\to B\).
Then the determinants in \eqref{h-det} satisfy
\begin{equation}\label{h-path}
 \lim_{n\to\infty}(d\log p_\sigma)_{x_n}(s)=
 \begin{cases}
  (d\log p_Q)_B(s),&s\in E_Q,\\
  +\infty,&s\in\sigma\setminus Q .
 \end{cases}
\end{equation}
\end{proposition}

\begin{proof}
To compare \(p_\sigma(x_n+zs)\) with \(p_\sigma(x_n)\) for fixed
\(z>0\), we group the ray coefficients in \(x_n\) by their rates
of decay. An analogous separation of growth rates occurs in the
study of degenerating periods by Cattani, Deligne and Kaplan
\cite[(3.3.1)--(3.3.2) and (4.1.3)]{CDK}. Here the groups give
a chain of faces along which we apply \eqref{h-initial-eq}
successively.

\proofstep{1}{A chain of faces from the rates of convergence}
Let \(r_j\) be the primitive generators of the extremal rays of
\(\sigma\). Write \(x_n=\sum_j t_{jn}r_j\) with all
\(t_{jn}>0\), since subtracting a sufficiently small positive multiple
of \(\sum_jr_j\) from \(x_n\) leaves a point of \(\sigma\). A linear
form positive on \(\sigma\setminus\{0\}\) bounds every coefficient
along the sequence. From any subsequence we can extract a further
one on which the coefficients converge, their nonincreasing order
is fixed and every ratio of consecutive coefficients (smaller to
larger) converges. The largest coefficient has positive limit
since \(B\ne0\). Group consecutive coefficients whenever their
ratio has positive limit. Give the first group scale \(1\) and
each subsequent group scale equal to its largest coefficient.
Writing \(\epsilon_{in}\) for the scale of group \(i+1\) divided
by that of group \(i\), we obtain
\begin{equation}\label{h-scales}
 x_n=B_{1n}+\epsilon_{1n}B_{2n}+\cdots+
       (\epsilon_{1n}\cdots\epsilon_{m-1,n})B_{mn},\qquad
 \epsilon_{in}\to0,\quad B_{in}\to B_i,\quad B_1=B .
\end{equation}
Here each \(B_i\) is a strictly positive combination of the generators
in its group. For the least face \(F_i\) containing the first \(i\)
groups we have \(F_1=F,\ F_m=\sigma,\ F_i=F_{i-1}\vee B_i\).
Repeated faces are allowed.

\proofstep{2}{The leading coefficient along the chain}
We claim that
\begin{equation}\label{h-leading-chain}
 \lim_n\frac{p_\sigma(x_n)}
              {\prod_{i<m}\epsilon_{in}^{D_\sigma-D_{F_i}}}
     =p_F(B)\prod_{i=2}^{m} K_{F_i,F_{i-1}}(B_i)>0 .
\end{equation}
To compute the limit, we treat the \(\epsilon_i\) as independent
variables and allow each \(B_i\) to vary in the span of its group of
generators. For each \(i<m\), the expression in \eqref{h-scales} has
the form \(X+\epsilon_iY\) with \(X\in E_{F_i}\). By
\eqref{h-initial-eq}, the resulting determinant polynomial is
divisible by each \(\epsilon_i^{D_\sigma-D_{F_i}}\), hence by their
product. We set the \(\epsilon_i\) to zero in the quotient in reverse
order. The leading coefficient in \(\epsilon_{m-1}\) contributes
\(K_{\sigma,F_{m-1}}(B_m)\) and the factor
\((\epsilon_1\cdots\epsilon_{m-2})^{D_\sigma-D_{F_{m-1}}}\).
For each \(i<m-1\) the remaining exponent is
\((D_\sigma-D_{F_i})-(D_\sigma-D_{F_{m-1}})=D_{F_{m-1}}-D_{F_i}\)
in the denominator. We can therefore apply the same calculation to
\(p_{F_{m-1}}\) and the first \(m-1\) groups. The quotient is also a
polynomial in the group variables. Evaluating at their limits now
gives \eqref{h-leading-chain} along the chosen subsequence.

\proofstep{3}{Translation by a fixed direction}
The preceding calculation used only \(B_{in}\in E_{F_i}\),
\(B_1\in F_1^\circ\) and \(F_i=F_{i-1}\vee B_i\) for \(i>1\).
Thus to expand \(p_\sigma(x_n+zs)\) for \(s\in\sigma\) and fixed
\(z>0\), we can replace \(B_{1n}\) by \(B_{1n}+zs\) and \(F_i\)
by \(F'_i=F_i\vee s\), keeping the same scales. Indeed,
\(B+zs\in(F'_1)^\circ\) and \(F'_{i-1}\vee B_i=F'_i\).

For \(s\in Q\) the inclusions \eqref{h-nesting} give
\(W_{F_i}=W_{F'_i}\) at every stage. For \(X\in F_{i-1}^\circ\)
the polynomial identity
\(p_{F'_i}(X+tB_i)=p_{F_i}(X+tB_i)\), together with
\(p_{F'_{i-1}}(X)=p_{F_{i-1}}(X)>0\), shows that the two
\(K\)-factors at \(B_i\) coincide by equating the coefficients of
\(t^{D_{F_i}-D_{F_{i-1}}}\). Thus the powers of \(\epsilon_{in}\)
and all factors \(K\) cancel in the quotient. Only the first
determinants remain. They are the restrictions of \(p_Q\) to
\(E_{F'_1}\) and \(E_F\), respectively.

For \(s\notin Q\) we have \(D_{F'_i}\ge D_{F_i}\) at every
stage, with strict inequality at \(i=1\). The ratio of the two
expansions is now the product of
\(\prod_{i<m}\epsilon_{in}^{D_{F_i}-D_{F'_i}}\) and a quotient
with positive finite limit. The first factor in the product
tends to infinity, and every other factor is at least one for
large \(n\). In either case we obtain
\begin{equation}\label{h-ratio}
 \lim_n\frac{p_\sigma(x_n+zs)}{p_\sigma(x_n)}
   =\begin{cases}
      p_Q(B+zs)/p_Q(B),&s\in Q,\\
      +\infty,&s\in\sigma\setminus Q .
    \end{cases}
\end{equation}
Every subsequence admits a further subsequence with these same
limits, so the limits hold along the original sequence.

\proofstep{4}{Recovery of the differential}
For \(s\in Q\), the quotients in \eqref{h-ratio} and their limit are
polynomials in \(z\) of degree at most \(D_\sigma\). Convergence at
\(D_\sigma+1\) distinct positive values of \(z\) gives coefficientwise
convergence. In particular, the linear coefficients
\((d\log p_\sigma)_{x_n}(s)\) converge to \((d\log p_Q)_B(s)\).
Linearity extends the limit to \(E_Q\).

For \(s\in\sigma\setminus Q\) and \(z>0\), the segment from
\(x_n\) to \(x_n+zs\) lies in \(\sigma^\circ\). The tangent
line bound for the concave function \(\log p_\sigma\) gives
\begin{equation}\label{h-outside-derivative}
 (d\log p_\sigma)_{x_n}(s)\ \ge\
 \frac1z\log\frac{p_\sigma(x_n+zs)}{p_\sigma(x_n)}
 \longrightarrow+\infty
\end{equation}
by \eqref{h-ratio}.
\end{proof}

\subsection{Reduced limits on nested faces}\label{sec:face-orbits}

The directions of divergence in Proposition~\ref{h-boundary}
admit a description in terms of reduced limits. Fix a polarized
nilpotent orbit of weight \(w\) with limiting flag
\(F_{\mathrm{lim}}\) and cone \(\sigma=\sum_{j=1}^r\R_{\ge0}N_j\).
The flag \(F_{\mathrm{lim}}\) need not define a nilpotent orbit
on a proper face. To treat all faces at once, choose \(R\) so
large that \(\exp(i\sum_j y_jN_j)F_{\mathrm{lim}}\in D\)
whenever \(y_j\ge R\) for all \(j\), and set
\begin{equation}\label{eq:face-translate}
 F_R=\exp\!\left(iR\sum_{j=1}^rN_j\right)F_{\mathrm{lim}} .
\end{equation}
Write \(N\in\sigma\setminus\{0\}\) as \(\sum_j c_jN_j\) with
\(c_j\ge0\). For \(y\ge0\), replacing \(R\) by \(R+yc_j\) in
the \(j\)-th coordinate gives \(\exp(iyN)F_R\in D\).
Since \(N\) commutes with every \(N_j\), horizontality gives
\(NF_R^a\subseteq F_R^{a-1}\). Hence \(\exp(zN)F_R\) is a
one-variable nilpotent orbit.

Let \(\check D\) be the compact dual of \(D\) and
\(G_\R=\operatorname{Aut}(H_\R,Q)^\circ\). For a nonzero face
\(\tau\preceq\sigma\), choose \(N\in\tau^\circ\). The
\emph{reduced limit flag} and its real orbit are
\begin{equation}\label{eq:face-limit}
 \widehat F_\tau=\lim_{y\to+\infty}\exp(iyN)F_R\in\check D,
 \qquad \mathcal O_\tau=G_\R\cdot\widehat F_\tau .
\end{equation}
Let \(I_\tau^{p,q}\) be the bigrading of Deligne's real splitting
of \((W_\tau,F_R)\). The reduced limit formula
\cite[(II.33)--(II.35)]{GGRE} reads
\begin{equation}\label{eq:face-split}
 \widehat F_\tau^{\,a}
    =\bigoplus_{q\le w-a}\ \bigoplus_p I_\tau^{p,q}.
\end{equation}
For fixed \(F_R\) the right side depends only on \(W_\tau\),
so the limit is independent of \(N\in\tau^\circ\). The elements
of \(\tau^\circ\) have type \((-1,-1)\) and span \(\tau_\C\)
over \(\C\). Thus \(\exp(\tau_\C)\) fixes \(\widehat F_\tau\)
and commutes with
\(N\), so all representatives in \(\exp(\tau_\C)F_R\) give
the same flag \cite[Remark~5.6]{KP}. For all large \(R\) the
real splittings lie in one connected component by continuity,
so \(\mathcal O_\tau\) is independent of \(R\)
\cite[\S3.1, Theorem~3.5]{KPR}.

\Needspace{11\baselineskip}
\begin{corollary}[Reduced limits and Lefschetz determinants]\label{cor:face-orbits}
Fix a polarized nilpotent orbit and \(F_R\) as in
\eqref{eq:face-translate}. Let \(0\ne\tau\preceq\rho\preceq\sigma\).
Then the following hold.
\begin{enumerate}
\item For the degrees in \eqref{h-det} and the reduced limits in
\eqref{eq:face-limit},
\begin{equation}\label{eq:orbit-degree}
 \mathcal O_\tau=\mathcal O_\rho
 \ \Longleftrightarrow\ D_\tau=D_\rho
 \ \Longleftrightarrow\ W_\tau=W_\rho
 \ \Longleftrightarrow\ \widehat F_\tau=\widehat F_\rho .
\end{equation}
\item The largest face containing \(\tau\) with real orbit
\(\mathcal O_\tau\) is \(Q_\sigma(\tau)\) of \eqref{h-largest-face}.
For every \(B\in\tau^\circ\) and \(s\in\sigma\),
\begin{equation}\label{eq:orbit-direction}
 \mathcal O_{\tau\vee s}=\mathcal O_\tau
 \quad\Longleftrightarrow\quad
 \lim_{\substack{x\to B\\x\in\sigma^\circ}}
       (d\log p_\sigma)_x(s)\ \text{is finite}.
\end{equation}
\end{enumerate}
\end{corollary}

\begin{proof}
We recover the weight filtration from the reduced limit flag
and its conjugate, as in the adjoint case \cite[p.~2687]{KP}.
With the weight centered at \(w\), the formula is
\begin{equation}\label{eq:weight-from-flag}
 (W_\tau)_{k,\C}=
 \sum_{a+b=2w-k}\bigl(\widehat F_\tau^{\,a}
                    \cap\overline{\widehat F_\tau^{\,b}}\bigr).
\end{equation}
Indeed, \(\overline{I_\tau^{p,q}}=I_\tau^{q,p}\), so by
\eqref{eq:face-split} a summand \(I_\tau^{p,q}\) occurs on
the right precisely when \(q\le w-a\) and \(p\le w-b\) for
some \(a+b=2w-k\), or equivalently \(p+q\le k\).
In particular \(\widehat F_\tau\) lies in \(\partial D\).
A pure flag would give \((W_\tau)_{w-1}=0\) in
\eqref{eq:weight-from-flag}, impossible for a nonzero
monodromy logarithm.

Suppose \(g\in G_\R\) carries \(\widehat F_\tau\) to
\(\widehat F_\rho\). Since \(g\) commutes with conjugation,
\eqref{eq:weight-from-flag} gives \(gW_\tau=W_\rho\).
The graded dimensions agree, so \(D_\tau=D_\rho\).
Since \(\tau\preceq\rho\), \eqref{h-d-jump} strengthens
equality of degrees to equality of filtrations. With \(F_R\)
fixed, the two mixed Hodge structures now coincide. By
\eqref{eq:face-split} their reduced limit flags agree, and
hence so do their real orbits.

Applying \textup{(i)} to \(\tau\preceq\tau\vee s\) identifies
the directions preserving the real orbit with \(Q_\sigma(\tau)\).
Maximality follows from \eqref{h-largest-face}. By \eqref{h-path}
the differential has a finite limit on these directions and
tends to \(+\infty\) on all other directions in \(\sigma\),
proving \eqref{eq:orbit-direction}.
\end{proof}

Green, Griffiths and Kerr \cite[p.~264]{GGK} consider deformations
in commuting directions. For \(B\in\tau^\circ\) and \(s\in\sigma\),
we have \([B,s]=0\) and \(B+ts\in(\tau\vee s)^\circ\) for \(t>0\).
Thus \(B+ts\) has the same reduced limit as \(B\) precisely when
\(s\in Q_\sigma(\tau)\), the finiteness condition in
\eqref{eq:orbit-direction}. In that case \(B+s\) and \(B\) have
type \((-1,-1)\) for the same splitting by \eqref{eq:orbit-degree},
and so does \(s\). Conversely, any \(s\in\sigma\) of type
\((-1,-1)\) for \(I_\tau^{p,q}\) lowers \(W_\tau\) by two and
therefore belongs to \(Q_\sigma(\tau)\) by \eqref{h-largest-face}.

Nesting is essential in \eqref{eq:orbit-degree}. On
\((\Delta^*)^2\) take the direct sum of the two pullbacks of
the weight-one variation of a nodal elliptic degeneration.
Both rays have degree one. The involution exchanging the summands
in the connected group \(\operatorname{Sp}_4(\R)\) interchanges
the reduced limit flags. The weight-zero lines, however, lie
in different summands. On the first ray the second elliptic
line varies with \(R\), so the flag can depend on the translate
in \eqref{eq:face-translate}.

\subsection{The choice of ray heights}

For each ray we compare its prescribed height with the value of
a tangent linear form on its generator. To keep the contact set
inside a face \(F\), we arrange that the largest ratio is
attained only in \(F\) when the point of tangency lies in
\(F^\circ\).

If \(F\preceq M\) and \(W_F=W_M\), then \(F^\circ\subset\Omega_M\).
Indeed, the whole segment from any \(B\in F^\circ\) to any point
of \(M^\circ\), including \(B\), lies in the Lefschetz locus.
For \(B\in F^\circ\) and a rational ray in \(M\) with primitive
generator \(s\) and assigned height \(b_s>0\), we define
\begin{equation}\label{h-values}
 L_{M,B}(s)=\frac{b_s}{(d\log p_M)_B(s)},\qquad
 A_{M,B}(s)=\frac{b_s}{(dV_M)_B(s)}
           =\frac{D_F}{V_F(B)}L_{M,B}(s).
\end{equation}
The denominators are positive by Lemma~\ref{h-curvature}(iii).
For \(s\in F\), restriction of \(p_M\) to \(E_F\) gives
\(A_{M,B}(s)=A_{F,B}(s)\) and likewise for \(L\).
Rescaling \(s\) and \(b_s\) by the same positive factor preserves
both ratios. Since \((dV_M)_B\) is homogeneous of degree zero
in \(B\), we can study \(A_{M,B}\) on a compact affine
cross-section of \(F\).

\Needspace{16\baselineskip}
\begin{lemma}[Choice of rays and rational heights]\label{h-selection}
Let \(\mathcal C\) be a finite marked complex as in
Definition~\ref{def:marked-complex}. Then for each cone \(M\)
one can choose a finite set \(\mathcal R_M\) of primitive lattice
generators of rational rays in \(M\) and heights
\(b_s\in\Q_{>0}\) for \(s\in\mathcal R_M\) with the following properties.
\begin{enumerate}
\item The set \(\mathcal R_M\) contains the primitive generator of
every extremal ray of \(M\).
\item The choices are invariant under changes of marking.
For every \(F\preceq M\), \(\mathcal R_F=\mathcal R_M\cap F\),
with the same heights on the common rays.
\item For \(0\ne F\preceq M\) with \(W_F=W_M\) and every \(B\in F^\circ\),
the ratios in \eqref{h-values} satisfy
\begin{equation}\label{h-gap}
       \max_{r\in\mathcal R_F}A_{M,B}(r)>
       \max_{s\in\mathcal R_M\setminus F}A_{M,B}(s).
\end{equation}
The maximum on the right is taken to be zero for the empty set.
\end{enumerate}
\end{lemma}

\begin{proof}
We assign degree \(D_H\) to a ray in \(H^\circ\) and choose the
rays in order of increasing degree. Within a given degree \(D\),
we proceed by increasing dimension of the smallest face containing
the ray. At each stage a new ray must improve the maximum on
its own face without spoiling the strict inequalities elsewhere.

The two ratios in \eqref{h-values} order the rays in the same
way. We use \(L_{M,B}\) to pass to a face of lower degree by
Proposition~\ref{h-boundary}, and \(A_{M,B}\) to choose rational
heights uniformly in the direction of \(B\).

\proofstep{1}{Rays of smaller degree}
Assume \eqref{h-gap} in all degrees below \(D\). Fix an incidence
\(F\preceq M\) with \(W_F=W_M\) and \(D_F=D_M=D\). We need an
upper bound on the ratios of smaller-degree rays outside \(F\)
only where some such ray matches or exceeds the maximum for
smaller-degree rays in \(F\). For the least degree there are no
such rays.

Consider normalized points \(B_n\in F^\circ\) tending to
\(B_0\in J^\circ\) for a nonzero face \(J\preceq F\) of degree
\(D_J<D\). The denominator of \(L_{M,B_n}(s)\) is the directional
derivative in \eqref{h-path}. If \(F\ne M\), continuity on
\(\Omega_M\) allows us to move \(B_n\) into \(M^\circ\) by less
than \(1/n\), changing each of the finitely many derivatives by
less than \(1/n\). Thus as \(B\to B_0\) in \(F^\circ\),
\(L_{M,B}(s)\) tends to \(L_{Q_M(J),B_0}(s)\) for
\(s\in Q_M(J)\) and to zero for \(s\in M\setminus Q_M(J)\).

The face \(Q_M(J)\) has filtration \(W_J\) and degree \(D_J<D\).
By induction for \(J\preceq Q_M(J)\), the limiting \(L\)-ratios
attain a positive maximum in \(J\), strictly larger than every
value outside \(J\). Indeed, on \(Q_M(J)\) the two ratios differ
by a common positive factor by \eqref{h-values}. Since \(J\subset F\)
and there are only finitely many rays, the maximum for rays of
smaller degree in \(F\) strictly exceeds the corresponding maximum
outside \(F\) near \(B_0\). The same comparison holds for the
\(A\)-ratios. Their maximum in \(F\) tends to infinity because
the maximum \(L\)-ratio there has a positive limit and
\(V_F(B)\to0\).

The directions in the slice of \(F^\circ\) where the strict
comparison fails therefore have closure disjoint from every face
of smaller degree. On that compact subset of \(\Omega_M\), the
denominators \((dV_M)_B(s)\) are continuous and positive.
Finiteness of the marked incidences gives a common strict upper
bound \(L>0\) for the \(A\)-ratios of all smaller-degree rays
outside \(F\) wherever the comparison fails. As in the statement,
we take a maximum over the empty set to be zero.

\proofstep{2}{Separation of directions in degree \(D\)}
To control the influence of a new ray on other faces of degree
\(D\), consider \(H,F\preceq M\) with the same filtration as
\(M\) and \(H\not\subset F\). For every compact set \(K\) in a
cross-section of \(H^\circ\), we claim that
\begin{equation}\label{h-uniform}
        \sup_{s\in K,\ B\in F^\circ}
          \frac{V_M(s)}{(dV_M)_B(s)}<1 .
\end{equation}
Concavity and homogeneity bound the supremum by one. If equality held,
compactness would give a sequence along which the ratio tends to one,
with \(s_n\to s\in K\) and normalized \(B_n\to B_0\in F\setminus\{0\}\). Since
\(s\in\Omega_M\), balls of some radius \(\rho>0\) about \(s_n\) lie
in \(\Omega_M\) for large \(n\). Positivity of \(l_n=(dV_M)_{B_n}\)
on these balls gives \(\rho\|l_n\|\le l_n(s_n)\to V_M(s)\).
A subsequential limit \(l\) satisfies \(l\ge V_M\) on \(\Omega_M\)
and \(l(s)=V_M(s)\), so differentiability gives \(l=(dV_M)_s\).
The limit of \(l_n(B_n)=V_M(B_n)\) gives
\(l(B_0)=V_M(B_0)\). If \(B_0\in\Omega_M\), strict transverse
concavity forces \(B_0\in\R_{>0}s\), contrary to \(H\not\subset F\).
If \(B_0\) lies on the boundary of \(\Omega_M\), then
\(l(B_0)>0=V_M(B_0)\) by Lemma~\ref{h-curvature}(iii), again
a contradiction.

\proofstep{3}{Induction on the dimension}
Choose decreasing thresholds \(a_d>L\), starting with any
\(a_1>L\). At the start of dimension \(d\), we maintain the
following bounds on the ratios \(A_{M,B}\).

\begin{itemize}[leftmargin=2em,topsep=2pt,itemsep=2pt,parsep=0pt]
\item On the relative interior of each degree-\(D\) face already
treated, the maximum over its chosen generators, including those
of smaller degree, exceeds \(a_d\).
\item Every degree-\(D\) generator \(s\in H^\circ\) chosen so far
satisfies \(b_s\le a_{\dim H}V_H(s)\). The supremum of
\(A_{M,B}(s)\) is strictly less than \(a_d\) over all marked
incidences \(H,F\preceq M\) with \(D_M=D_F=D\),
\(H\not\subset F\) and \(B\in F^\circ\).
\end{itemize}

Both conditions are vacuous at \(d=1\).

For a \(d\)-dimensional face \(F\) of degree \(D\), let \(K_F\)
be the subset of the slice of \(F^\circ\) where the maximum
ratio among the generators already chosen in \(F\) is at most
\(a_d\). Only directions in \(K_F\) require new rays. The set
is closed in the slice and stays away from its boundary. Near a
proper face of the same degree, the first inductive bound and
continuity of \(dV_F\) keep the maximum above \(a_d\). Near a
face of smaller degree the maximum tends to infinity by Step~1.
Thus \(K_F\) is compact in \(F^\circ\).
For each nonempty \(K_F\) we choose a compact neighborhood in the
cross-section of \(F^\circ\) and include all marked copies, normalizing
their directions on the corresponding slices. A stabilizer permutes
the primitive extremal generators and thus acts through a finite
group on the span. Only finitely many such neighborhoods occur up to
transport.

By \eqref{h-uniform}, a single constant \(0<\theta<1\) bounds
\(V_M(s)/(dV_M)_B(s)\) for directions \(s\) in these neighborhoods
and \(B\in J^\circ\), whenever \(s\in F^\circ\), \(J,F\preceq M\),
\(D_J=D_M=D\), and \(F\not\subset J\). We denote by \(b\) the supremum
of the outside ratios for all degree-\(D\) generators already chosen,
over all marked incidences in the induction hypothesis, and put \(b=0\)
if the comparison set is empty. Finiteness and the induction hypothesis give
\(b<a_d\), so we may choose \(a_{d+1}\) with
\begin{equation}\label{h-threshold}
                 \max\{L,\theta a_d,b\}<a_{d+1}<a_d .
\end{equation}
The lower bound protects the strict inequalities on other faces.
The upper bound leaves an open interval in which to choose the
new heights.

\proofstep{4}{Rational choices on the compact sets}
At \(B\in K_F\), assigning the height \(a_dV_F(B)\) to the direction
\(B\) would give the ratio \(a_d\) by Euler's identity. By continuity
and \(a_{d+1}<a_d\), a rational direction sufficiently close to \(B\)
in the chosen neighborhood has primitive generator \(s\) satisfying
\begin{equation}\label{h-rational-interval}
   a_{d+1}(dV_F)_B(s)<a_dV_F(s).
\end{equation}
Choose \(b_s\) rational strictly between the two bounds. Then
\(A_{F,B}(s)>a_{d+1}\), and the inequality persists in an open
neighborhood of \(B\). Finitely many such neighborhoods cover
\(K_F\). Outside \(K_F\) the earlier generators suffice.
In dimension one the chosen generator is the primitive generator
of the face.

Include every marked copy of each new ray. Integral transport
takes the primitive generator in \(\R s\cap\End(H_{\Z})\) to
the primitive generator of the image ray and preserves \(V_F\)
by \eqref{h-det}. Assign to each orbit the largest of the
finitely many proposed heights. The common upper bound
\(a_dV_F(s)\) and all strict lower bounds are then preserved.

\proofstep{5}{Preservation of the strict gap}
For \(B\in F^\circ\) on any degree-\(D\) face under consideration,
the ratios of the previously chosen degree-\(D\) generators outside
\(F\) are at most \(b\). Those of the newly chosen generators outside
\(F\) are at most \(\theta a_d\) by \eqref{h-uniform}. Both bounds
are strictly less than \(a_{d+1}\) by \eqref{h-threshold}. A
degree-\(D\) generator chosen in a later dimension will satisfy
\(b_s\le a_{d+1}V_M(s)\le a_{d+1}(dV_M)_B(s)\).
On each \(d\)-dimensional face \(F\), the maximum in \(F\)
exceeds \(a_{d+1}\) throughout \(F^\circ\). By Step~1, rays of
smaller degree outside \(F\) either have ratio less than \(L\)
or are strictly dominated by rays of smaller degree in \(F\).
Thus \eqref{h-gap} holds on all faces just treated, and both
inductive bounds hold for dimension \(d+1\). By \eqref{h-d-jump},
no ray of larger degree can belong to a cone already treated,
which completes the induction on \(D\).

Take \(\mathcal R_M\) to be the set of all selected generators
in \(M\). The choices in dimension one include every extremal
ray, and the use of all marked copies ensures compatibility.
\end{proof}

\Needspace{6\baselineskip}
\subsection{The concave envelope and its supporting linear forms}

\begin{proof}[Proof of Theorem~\ref{thm:height}]
Let \(h\) be the concave envelope of the rational heights just
chosen. We recover each of its slopes on a face \(P\) by
maximizing \(V_P\) on a slice. The strict inequality
\eqref{h-gap} first puts the maximizer in \(P^\circ\) and then
prevents the contact set from growing beyond \(P\).

\proofstep{1}{The concave envelope}
The generators and heights of Lemma~\ref{h-selection} define a
function on each original cone \(M\) by
\begin{equation}\label{h-envelope}
 h(x)=\max\left\{\sum_{s\in\mathcal R_M}t_sb_s:
       t_s\ge0,\quad\sum_{s\in\mathcal R_M}t_ss=x\right\}.
\end{equation}
Every \(x\in M\) has such a decomposition since \(\mathcal R_M\)
contains the extremal generators. A linear form strictly positive
on \(M\setminus\{0\}\) bounds the coefficients for fixed \(x\),
so the maximum is attained. A one-term decomposition gives
\(h(s)\ge b_s\). Equality need not be assumed.

The hypograph of \(h\) is generated by the rational vectors
\((s,b_s)\) and \((0,-1)\). Hence \(h\) is homogeneous,
concave and rational piecewise linear, with \(h(0)=0\) and
\(h(x)>0\) for \(x\ne0\). For \(x\) in a face \(P\preceq M\),
every decomposition uses only generators in \(P\). A supporting
form for \(P\) thus cuts out the hypograph over \(P\) as a face
of the hypograph over \(M\). The subdivision by upper faces
restricts to the corresponding subdivision of \(P\).
Lemma~\ref{h-selection}(ii) gives compatibility of \(h\) and
the subdivision with changes of marking.

\proofstep{2}{Recovery of a slope by maximization}
For a nonzero original cone \(P\), write \(\ell\) for the slope on a
full-dimensional cone of linearity \(C_\ell\) of \(h|_P\).
Then \(\ell\ge h\) on \(P\), and \(C_\ell\) is generated by those
\(s\in\mathcal R_P\) for which \(\ell(s)=b_s\). Indeed, in an optimal
decomposition of \(x\) in \eqref{h-envelope}, the equality
\(\ell(x)=h(x)\) holds precisely when \(\ell(s)=b_s\) for every
generator with positive coefficient.

Since \(\ell\ge h>0\) away from the origin, the slice
\(P\cap\{\ell=1\}\) is compact. Let \(B\) maximize \(V_P\) on
the slice. The maximum is positive since the slice meets
\(P^\circ\). For the smallest face \(G\preceq P\) containing
\(B\), we have \(W_G=W_P\) by \eqref{h-d-jump} and the vanishing
of \(V_P\) on faces of smaller degree.

For \(s\in P\), the right derivative at \(t=0\) of
\(V_P((B+ts)/(1+t\ell(s)))\) is nonpositive. Along \(E_G\)
the normalized point stays in the slice for both signs of small
\(t\), so the derivative vanishes. Hence
\begin{equation}\label{h-max}
 \begin{gathered}
 l_B=\frac{(dV_P)_B}{V_P(B)}=\frac{1}{D_P}(d\log p_P)_B,\\
 l_B(s)\le\ell(s)\quad(s\in P),\qquad l_B|_{E_G}=\ell|_{E_G}.
 \end{gathered}
\end{equation}
If \(G\) were a proper face, all generators in \(G\) would satisfy
\(b_r/l_B(r)\le1\). Since the generators satisfying \(\ell(s)=b_s\)
span \(E_P\), one of them, say \(s\), lies outside \(G\) and satisfies
\(b_s/l_B(s)\ge1\) by \eqref{h-max}. For every generator \(r\),
\(b_r/l_B(r)=V_P(B)A_{P,B}(r)\). A ratio of at least one
outside \(G\) and a maximum of at most one in \(G\) contradict
\eqref{h-gap} for \(G\preceq P\). Thus \(B\in P^\circ\) and
\(l_B=\ell\) on \(E_P\). Strict transverse concavity makes \(B\)
the unique maximizer on the slice.

\proofstep{3}{The contact set in each larger cone}
For any incidence \(P\preceq M\) with \(W_P=W_M\), the linear form
\begin{equation}\label{h-extension}
     m_B(x)=\frac{1}{D_P}\tr(e_B x),\qquad x\in E_M ,
\end{equation}
extends \(\ell\) by \eqref{h-grad} and \eqref{h-max}. Since
\(W_P=W_M\), the same graded Lefschetz triple gives
\((dV_M)_B=V_M(B)m_B\) on \(E_M\). Thus each ratio \(b_s/m_B(s)\)
is \(V_M(B)A_{M,B}(s)\), with a common positive factor for all rays
of \(M\). Among the generators in \(P\), the ratio \(b_r/m_B(r)\) has maximum \(1\),
attained precisely at the generators \(r\) satisfying \(\ell(r)=b_r\). By \eqref{h-gap} for
\(P\preceq M\), every \(s\in\mathcal R_M\setminus P\) satisfies
\(m_B(s)>b_s\). For \(x\in M\setminus P\) every optimal
decomposition in \eqref{h-envelope} uses at least one such \(s\).
Consequently
\begin{equation}\label{h-full-contact}
     m_B(x)\ge h(x)\ (x\in M),\qquad
     \{x\in M:m_B(x)=h(x)\}=C_\ell .
\end{equation}
The maximizer \(B\) depends only on \(P\) and \(\ell\), so
\eqref{h-full-contact} holds for every such \(M\) at once.

\proofstep{4}{One supporting form for a subdivided cone}
For a nonzero subdivided cone \(\kappa\), take \(P\) to be its
smallest original face. By Step~3 we have a support for each
full-dimensional cone of linearity of \(h|_P\) containing \(\kappa\).
We claim that their contact sets intersect precisely in \(\kappa\).
For \(y\in\kappa^\circ\subset P^\circ\), all full-dimensional
linearity cones meeting a sufficiently small neighborhood of \(y\)
contain \(\kappa\). If \(x\) lies in their intersection, then
\(y-\epsilon x\) belongs to one of them, say \(C\), for sufficiently
small \(\epsilon>0\). Since \(y=(y-\epsilon x)+\epsilon x\) belongs to
the face \(\kappa\) of \(C\) and both summands lie in \(C\), we have
\(x\in\kappa\). The intersection is therefore exactly \(\kappa\).
For the set \(\mathcal C_\kappa\) of these linearity cones
and their maximizing points \(B_\ell\), we put
\begin{equation}\label{h-average}
 M_\kappa=\frac{1}{|\mathcal C_\kappa|}
         \sum_{C_\ell\in\mathcal C_\kappa}\frac{e_{B_\ell}}{D_P}.
\end{equation}
By \eqref{h-full-contact} the trace functional of each summand
majorizes \(h\). Equality for the average requires equality
for every summand, hence membership in \(\kappa\). Conversely
all the summands give equality on \(\kappa\), proving
\eqref{h-support} on every incident cone of the same weight
filtration.

Changes of marking preserve the determinants on the graded
integral lattices and permute the unique maximizers accordingly.
Equivariance of the Lefschetz triple gives the conjugation law
for \(M_\kappa\).
\end{proof}

\subsection{The sign on horizontal brackets}
The primitive polarization in degree two gave the Hessian
inequality \eqref{h-hessian}. In degree one the same polarization
gives the curvature sign in \eqref{eq:hyp}.

Put \(W=W_P\) and write \(\fg_\C^{p,q}\) for the Hodge summands
of \(\Gr^W\fg_\C\). If a horizontal class \(v\in\fg_\C^{-1,0}\)
commutes with a polarizing \(B\in P^\circ\), then \(u=[e_B,v]\)
belongs to \(P_1(B)^{0,1}\). The relation \([B,e_B]=-Y\) gives
\([B,u]=v\). For \(v\ne0\) the primitive polarization in degree
one and \eqref{h-trace-form} yield
\begin{equation}\label{h-horizontal}
 i\tr(e_B[v,\bar v])=i\tr(u[B,\bar u])
     =-iQ_{\fg}(u,[B,\bar u])>0 .
\end{equation}
The first equality uses invariance of trace and the reality of \(B\).
The sign agrees with \cite[(4.30)]{GGR}.
If the points \(B_\ell\) in \eqref{h-average} all polarize the
limiting mixed Hodge structure and commute with \(v\) on the
graded space, then \(i\tr(M_\kappa[v,\bar v])>0\) for \(v\ne0\).

\section{The boundary divisor and projectivity of the completion}\label{sec:divisor}

\subsection{The supporting forms in monodromy charts}
A local cone of the period map can span a smaller space than
the cone assigned to the stratum. To apply \eqref{h-horizontal}
we must therefore check polarization and commutation for the
operators used in \eqref{h-average}, including those outside
the span of the local logarithms.

Start with the finite complex on \(\widehat B\) of
\cite[Theorem~2.7, Definition~4.4 and \S9]{DT}. Its cells and
their faces are the original cones of Theorem~\ref{thm:height}.
At an incidence of strata each cell is identified with a cell
in the larger chart. Parallel transport identifies the common
labeled logarithms \cite[\S4.1 and Lemma~9.1]{DT}.
Integral transport preserves the saturated lattices in
\(\End(H_\Z)\). We include among the markings the integral
isometries stabilizing each original cell and their restrictions
to faces. Since such isometries permute the primitive extremal
generators, only finitely many maps on the spans occur between
two given cells. The action on the ambient Lie algebra may still
have infinite image.

The subdivisions and heights of Theorem~\ref{thm:height} agree
on common cells and define a new combinatorial monodromy complex.
Choose a compatible smooth projective model by
\cite[Theorems~2.8 and~4.12]{DT}. The monomial calculation below
also shows that \eqref{eq:assigned} persists under further
toroidal refinement of the source.

For an incidence \(\kappa\preceq\tau\) of subdivided cones,
\(P_0\) and \(M\) denote the smallest original cells containing
\(\kappa^\circ\) and \(\tau^\circ\), respectively. Then
\(P_0\preceq M\), \(W_\kappa=W_{P_0}\) and \(W_\tau=W_M\).
An identification of subdivided cells identifies their smallest
original cells. A return to \(P_0\) permutes the full-dimensional
cones in \eqref{h-average} together with their unique maximizing
points. By uniqueness of the raising operator, a change of
marking \(\gamma\) carries \(e_A\) to \(e_{\Ad(\gamma)A}\).
Writing \(\gamma\kappa=\Ad(\gamma)\kappa\), we obtain
\begin{equation}\label{eq:trace-marking}
 m_\kappa(u)=\tr(M_\kappa u),\qquad
 m_{\gamma\kappa}(\Ad(\gamma)u)=m_\kappa(u),\qquad
 u\in\Gr^{W_\kappa}_{-2}\fg_\R .
\end{equation}
For \(W_\kappa=W_\tau\), \eqref{h-support} on \(P_0\preceq M\) gives
the first two conditions of \eqref{eq:hyp}.

We locate the maximizing points in the monodromy cone of the
original stratum. Let \(x\) lie on the chosen model or on its
cover \(X_1\). In boundary coordinates \(s_j\) at \(x\) and
\(q_i\) at its image on \(\widehat B\), we have
\begin{equation}\label{eq:units}
 q_i=u_i\prod_j s_j^{a_{ij}},\qquad
 N_j=\sum_i a_{ij}M_i,\qquad u_i\in\OO^\times .
\end{equation}
Here \(M_i,N_j\) are the rational logarithms
\eqref{eq:log-meridian} for the branches \(q_i=0\) and \(s_j=0\)
through the two points. On the stratum of \(x\), the set of
vanishing \(q_i\) is locally
constant by \eqref{eq:units}. If \(\sigma_I=\sum_i\R_{\ge0} M_i\)
and \(\kappa\ne0\) is assigned at \(x\), then
\begin{equation}\label{eq:carrier}
 \sum_jN_j=\sum_i\Big(\sum_j a_{ij}\Big)M_i
       \in\sigma_I^\circ\cap\kappa^\circ,\qquad
       \kappa^\circ\subset P_0^\circ\subset\sigma_I^\circ .
\end{equation}
Indeed, all row sums are positive and \eqref{eq:assigned} puts
\(\sum_jN_j\) in \(\kappa^\circ\). A supporting form of
\(\sigma_I\) vanishing at a point of \(P_0^\circ\) would vanish
on \(P_0\), hence at \(\sum_jN_j\in\sigma_I^\circ\).
Consequently \(P_0^\circ\subset\sigma_I^\circ\), so every
maximizer in \eqref{h-average} lies in \(\sigma_I^\circ\).

In a common root chart killing the semisimple parts we choose
local logarithms of the units. If \(F_0\) denotes the limiting
flag in the \(q_i\) and \(F_x\) the limiting flag in the \(s_j\),
substitution in the untwisted period map cancels the logarithms
of the \(s_j\) and gives
\begin{equation}\label{eq:untwisted-flag}
 F_x=\exp\!\left(\sum_i\frac{\log u_i(x)}{2\pi i}\,M_i\right)F_0 .
\end{equation}
For compatible choices of roots, \eqref{eq:untwisted-flag} uses
the original coordinates and rational logarithms. A different
choice changes the marking as in \eqref{eq:root}.
Thus \(F_x\) lies in the original \(\sigma_I\)-orbit.
Every \(A\in P_0^\circ\) polarizes \((W,F_x)\), \(W=W_\kappa\),
by \cite[Theorem~(2.3)(iii)]{CK}. The raising operator has type
\((1,1)\) on \(\Gr^W\), so its trace functional has type \((1,1)\)
in the dual. The exponential acts trivially on \(W_k/W_{k-2}\)
since each \(M_i\) lowers \(W\) by two.

To check parallelism of \(m_\kappa\), observe that the model
is also compatible with the original complex. The sum of the
primitive extremal generators of \(P_0\) lies in \(\sigma_I^\circ\),
so we can write the sum as a strictly positive combination of
all \(M_i\). Increasing the common lower bound on the imaginary
coefficients of the extremal generators therefore makes every
coefficient of the \(M_i\) arbitrarily large. By
\eqref{eq:untwisted-flag}, \((P_0,F_x)\) is a nilpotent orbit.

An incidence identifying refined cells also identifies their
smallest original cells. Hence each nilpotent cone closure for
the subdivision lies in one for the original complex. Taking
the corresponding tubes nested and applying \cite[Lemma~5.6]{DT}
to both complexes, we see that the monodromy of the smaller tube
stabilizes \(\kappa\) and \(P_0\). Parallelism follows from
\eqref{eq:trace-marking}.

For the curvature sign we need to show that adjacent derivatives
commute with all the original \(M_i\). In the adjoint representation,
Green, Griffiths and Kerr \cite[pp.~257--258]{GGK} represent
infinitesimal deformations of a limiting flag with fixed logarithm
\(N\) by elements of the centralizer of \(N\). We apply their
bidegree argument to the change of flag itself, simultaneously
for all the \(M_i\).

Work in a flat marking on the stratum and let \(F_*\) be the
limiting flag at \(z=0\). As in \cite[\S2.7]{CDK}, the Deligne
bigrading of \((W,F_*)\) gives a complement \(\mathfrak p\) to
\(F_*^0\fg_\C\) and exponential coordinates for nearby flags,
\begin{equation}\label{eq:flag-coordinates}
 F(z)=\exp U(z)F_*,\qquad U(0)=0,\qquad
 U(z)\in\mathfrak p=\bigoplus_{a<0,\,b}\fg^{a,b}_{W,F_*}.
\end{equation}
Each \(M_i\) has type \((-1,-1)\) for every limiting flag, by
the original nilpotent orbit. In particular
\begin{equation}\label{eq:commuting-flag}
 \Ad(\exp(-U(z)))M_i-M_i\ \in\
 F_*^{-1}\fg_\C\cap\bigoplus_{a\le-2,\,b}\fg^{a,b}_{W,F_*}=0 .
\end{equation}
The second inclusion follows by expanding the exponential, since
each bracket with \(U\) decreases the first index
\cite[(2.4)--(2.7)]{CK}. Hence \(\exp U\) centralizes every
\(M_i\) and preserves \(W=W(\sum_iM_i)\).

For any tangent vector \(\xi\) in the kernel of the differential of
the graded period map, the weight-zero part of \(dU_0(\xi)\)
preserves the graded flags. All its first indices are negative,
so the weight-zero part vanishes. Griffiths transversality holds
in directions tangent to the stratum by passage to the limit with
the normal coordinates fixed during differentiation. Hence the
weight \(-1\) symbol of \(dU_0(\xi)\) has type \((-1,0)\) and
represents the adjacent derivative \(v\).
Differentiation of \eqref{eq:commuting-flag} on the associated
graded space gives \([M_i,v]=0\) for all \(i\), and therefore
\([A,v]=0\) for every \(A\in P_0^\circ\).
By \eqref{h-horizontal} and the positive coefficients in
\eqref{h-average}, \(m_\kappa(i[v,\bar v])>0\) whenever \(v\ne0\).

\subsection{Local equations for the boundary divisor}
The supporting forms will enter the intersection calculation.
To descend the boundary divisor from \(X\) to \(T\) we need
only the height \(h\). The issue is to find a local equation
valid near an entire connected limiting fiber.

\Needspace{6\baselineskip}
\begin{proposition}[Descent of the boundary divisor]\label{prop:cartier}
Let \(\pi:\,X\to T\) be the quotient in \eqref{eq:stein}, and let
\(h\) be a height in the sense of Definition~\ref{def:height}.
Then the following hold.
\begin{enumerate}
\item There is a unique rational Cartier divisor \(H\) on \(T\)
with pullback \eqref{eq:intro}.
\item The divisor \(-H\) is effective and supported on \(T\setminus Y'\).
\end{enumerate}
\end{proposition}

\begin{proof}
The local equations at neat level will come from toric
characters. Their vanishing orders define an invertible ideal on
\(T_1\), and taking norms gives descent to \(T\).

\proofstep{1}{A character near a connected fiber}
Fix \(t\in T_1\). By Lemma~\ref{lem:covered-fibers}, the fiber
\(A_t=\pi_1^{-1}(t)\) has a single orbit value in a neat chart
with cone \(\tau\). The cocharacter lattice of the torus and
the monoid of regular characters of the chart are
\begin{equation}\label{eq:lattice}
 \Lambda_\tau=\log\bigl((\Delta_1\cap\exp(\tau))^{\mathrm{gp}}\bigr),
 \qquad \mathcal M_\tau=\Lambda_\tau^\vee\cap\tau^\vee .
\end{equation}
Strong compatibility implies that \(\Lambda_\tau\) spans
\(\operatorname{span}_\R\tau\). Near the orbit value, the local
isomorphism and the additive \(\tau_\C\)-torsor in
\cite[Theorems~2.5.3--2.5.4]{KNU} give a lift to
\(\mathcal E_\tau\subset\operatorname{toric}_\tau\times\check D\).
We write \(\mathcal E_\tau\) for the log manifold denoted by
\(E_\tau\) in \cite[\S\S2.3--2.4]{KNU}, reserving \(E_\tau\)
for the real span as in Section~\ref{h-section}.
Pullback along a morphism of log local ringed spaces gives
holomorphic functions on the ordinary analytic source
\(X_1^{\an}\). In particular, for \(m\in\mathcal M_\tau\),
the toric character pulled back by the lift and the logarithmic
period map defines a holomorphic function \(f_m\) near all of
\(A_t\). In coordinates \(s_j\) with branch logarithms \(N'_j\)
near any point of the fiber, we claim that
\begin{equation}\label{eq:character}
     f_m=u\prod_j s_j^{m(N'_j)},\qquad u\in\OO_{X_1}^\times.
\end{equation}
All exponents are nonnegative integers since
\(\exp(N'_j)\in\Delta_1\cap\exp(\tau)\).

\proofstep{2}{Orders along the branches}
To prove \eqref{eq:character}, compare the chosen lift with the
one given by boundary coordinates. At a point \(s\) write
\(J=\{j:s_j=0\}\) and denote the
assigned face by \(\delta\). In a local unipotent marking we use
\(\Psi(s)\) for the untwisted flag and \(\mathbf e_\tau\) for the torus
exponential characterized by
\(\chi^m(\mathbf e_\tau(a))=\exp(2\pi i\,m(a))\).
With \(0_\delta\) the distinguished point of the orbit of
\(\delta\), the toric coordinate satisfies
\begin{equation}\label{eq:marked-chart}
  q(s)(m)=\prod_j s_j^{m(N'_j)},\qquad
  q(s)=\mathbf e_\tau\!\left(
      \sum_{j\notin J}\frac{\log s_j}{2\pi i}N'_j\right)0_\delta .
\end{equation}
Indeed a character has nonzero value precisely when its exponent
annihilates \(\delta\), since \(\sum_{j\in J}N'_j\in\delta^\circ\).
Thus \((q(s),\Psi(s))\) lies in \(\mathcal E_\tau\) by
\cite[\S\S2.3.1, 2.3.3--2.3.4]{KNU}. The monomial map and the
holomorphic flag define a log morphism into the ambient product,
hence into the strong subspace \(\mathcal E_\tau\)
by \cite[\S\S1.1.2 and 2.4.1]{KNU}.

A change of tubular marking fixes every \(N'_j\) since the
chart group centralizes \(\tau\). At the chosen point of \(A_t\),
adjust the marking of the coordinate lift by a chart-group
element so that the two images in
\((\Delta_1\cap\exp(\tau))^{\mathrm{gp}}\backslash D_\tau\)
agree. The local isomorphism extends the agreement to a
neighborhood. The two sections of the torsor differ by a
holomorphic function \(a\) with values in \(\tau_\C\). The action
sends \((q,F)\) to \((\mathbf e_\tau(a)q,\exp(-a)F)\)
\cite[\S5.2.1]{KNU}. For a ray with primitive lattice generator
\(N\), taking \(a=zN\) gives
\((q,F)\mapsto(e^{2\pi i z}q,\exp(-zN)F)\), as in
\cite[p.~285]{GGK}. In general the two values of \(\chi^m\)
differ by the unit \(\exp(2\pi i\,m(a))\).
Formula~\eqref{eq:marked-chart} now
gives \eqref{eq:character} at every point of \(A_t\).
Compactness allows us to shrink the neighborhood of the whole
fiber at once.

The characters also detect changes of cone. For a face
\(\delta\preceq\tau\), choose an exponent nonnegative on
\(\tau\) and vanishing there precisely along \(\delta\).
By \eqref{eq:character}, the corresponding regular character
is nonzero at a point exactly when the sum of the logarithms
of the branches through the point lies in \(\delta\).
By \eqref{eq:assigned} the condition is equivalent to containment
of the assigned face in \(\delta\). For the zero cone take the
constant function one.

\proofstep{3}{An invertible ideal on \(T_1\)}
Rationality, linearity and nonnegativity on \(\tau\) allow us to
choose \(d_t\in\Z_{>0}\) with \(m=d_t h|_\tau\in\mathcal M_\tau\).
By properness of \(\pi_1\), the domain of \(f_m\) contains
a saturated neighborhood of the fiber. The equality
\((\pi_1^{\an})_*\OO_{X_1^{\an}}=\OO_{T_1^{\an}}\) gives
\(f_m=\pi_1^*F_t\) for a holomorphic function \(F_t\) near
\(t\). Since \(\tau\) has finitely many faces, we can descend
one character detecting each face on a common neighborhood of
\(t\). Their vanishing pattern determines the assigned face
and is constant on each fiber of \(\pi_1\).

By properness we can cover \(T_1^{\an}\) by finitely many of
these neighborhoods. Choose \(d\) divisible by the corresponding
\(d_t\). Writing \(D'_j\) for the boundary primes of \(X_1\), put
\begin{equation}\label{eq:cartier-ideal}
 E_1=\sum_j d h(N'_j)D'_j,\qquad
 \mathcal J=(\pi_1)_*\OO_{X_1}(-E_1)\subset\OO_{T_1}.
\end{equation}
On an affine \'etale chart of \(T_1\), the base change of \(X_1\)
is a scheme by separatedness of \(T_1\). Flat base change and
proper direct image comparison on the chart
\cite[Exp.~XII, Theorem~4.2]{SGA} identify \(\mathcal J^{\an}\)
with the analytic direct image. By \eqref{eq:character} and the
projection formula, the latter is generated near \(t\) by
\(F_t^{d/d_t}\). Faithful flatness of analytic local rings now
shows that \(\mathcal J\) is invertible and its extended ideal
on \(X_1\) equals \(\OO_{X_1}(-E_1)\). Thus the effective Cartier
divisor defined by \(\mathcal J\) is \(-dH_1\) for a rational
Cartier divisor \(H_1\) satisfying \(\pi_1^*H_1=-E_1/d\).

\proofstep{4}{Invariance of the divisor at neat level}
On \(X\) we write \(D_X=-\sum_j h(N_j)D_j\). By
\eqref{eq:covered-units}, the logarithm at the generic point of
each boundary prime \(E\) upstairs is the sum of the old logarithms
weighted by \(\ord_E(p^*D_j)\). All terms with positive
coefficient belong to one assigned cone. Linearity on that cone gives
\begin{equation}\label{eq:height-level}
 h(N_E)=\sum_j\ord_E(p^*D_j)h(N_j),\qquad
 \pi_1^*H_1=p^*D_X.
\end{equation}
The formula includes the exceptional primes. For the Stein morphism
\(\widetilde\pi:\,\widetilde X\to T_1\),
we deduce \(\widetilde\pi^*H_1=\rho^*D_X\) by injectivity of
pullback along \(r\). Equivariance of \(\widetilde\pi\) and a
second application of injectivity show that \(H_1\) is \(G\)-invariant
as a divisor. In both applications, after clearing denominators,
a rational local equation pulling back to a unit is itself a unit,
since both the function and its inverse descend by the equality
of direct images of structure sheaves.

\proofstep{5}{The norm and uniqueness at the original level}
Over an affine \'etale chart of \(T\), the inverse image under
\(b\) is an affine scheme. Near the finite fiber over a given
point the effective Cartier divisor \(-dH_1\) has a single
equation \(u\), since an invertible module over a semilocal ring
is free. The locus where the equation fails to generate the ideal
has closed image under the finite map, so we may shrink the chart
and use \(u\) over its whole inverse image. The product
\begin{equation}\label{eq:norm-equation}
 F=\prod_{\gamma\in G}\gamma^*u,\qquad
 \operatorname{div}(F)=-d|G|H_1
\end{equation}
is invariant and descends by \eqref{eq:quotient}. The same applies
to ratios of the products on overlaps and their inverses. The
resulting effective Cartier divisor on \(T\) defines \(H\) by
division by \(-d|G|\), with \(b^*H=H_1\). Hence
\(p^*\pi^*H=p^*D_X\). Pullback along the finite surjection \(\rho\)
is injective on rational Cartier divisors since every prime
divisor on the normal base has a prime above with positive
ramification index. Together with injectivity for \(r\), we obtain
\(\pi^*H=D_X\). The equation is a unit over \(Y'\), where the
assigned cone is zero. Injectivity for \(\pi\) by \eqref{eq:stein}
also gives uniqueness.
\end{proof}

\subsection{Intersection numbers on the fibers}
We now use the supporting forms to prove positivity of the
descended divisor. Work on the neat cover \eqref{eq:finite}
with the maps
\begin{equation}\label{eq:neat-convention}
 X_1\xrightarrow{\ \pi_1\ }T_1\xrightarrow{\ \beta_1=\beta b\ } S,
 \qquad H_1=b^*H,\qquad \beta_1\pi_1=gp .
\end{equation}
The morphism \(\beta_1\) can have degree greater than one.
The identity \eqref{eq:covered-line} still gives degree zero
for the extended Griffiths line on every curve in a fiber of
\(\beta_1\pi_1\). We exploit the resulting constancy of the
graded periods to compute the intersection numbers of \(H_1\).

\Needspace{12\baselineskip}
\begin{proposition}[Positivity on the fibers at neat level]\label{prop:vertical}
Let \(h\) be a height with supporting forms \(m_\kappa\) as in
Definition~\ref{def:height}. Let \(H\) be the
divisor of Proposition~\ref{prop:cartier}, and define \(H_1,\beta_1\)
by \eqref{eq:neat-convention}. Then the following hold.
\begin{enumerate}
\item For every \(s_0\in S(\C)\) and every integral closed subspace
\(V\subseteq\beta_1^{-1}(s_0)\) of dimension \(s>0\),
\begin{equation}\label{v-conclusion}
       (H_1^s\cdot V)>0 .
\end{equation}
\item The divisor \(H_1\) is \(\beta_1\)-ample.
\end{enumerate}
\end{proposition}

\begin{proof}
We suppress the subscripts \(1\) in \eqref{eq:neat-convention}.
On a smooth projective multisection \(P\) over \(V\), let \(L\)
denote the pullback of \(H\). The monodromy relation on a
punctured surface gives
\(c_1(L)=[\Omega]+\operatorname{cl}(R)\), where \(\Omega\)
measures the variation of adjacent extensions and \(R\) records
the growth of the assigned cone (Steps~1--8).

On curves the formula gives nefness. If \(R\ne0\), a component
of \(R\) maps onto a divisor in \(V\), allowing induction on
\(\dim V\) (Steps~9--10). If \(R=0\), the cone stays fixed.
Rigidity of the full orbit on curves then forces \(\Omega\) to
have full rank at a general point (Steps~11--14).

\proofstep{1}{Reduction to a smooth multisection}
Choose a component of \(\pi^{-1}(V)\) dominating \(V\).
Successive general hyperplane sections for a projective embedding
of \(X\) cut the generic fiber in a nonempty finite scheme.
Resolving a dominating component of the intersection gives a
smooth projective variety \(P\) and a map \(u:\,P\to X\) such
that \(\pi u\) induces a generically finite surjection
\(\rho:\,P\to V\). For \(L=\rho^*(H|_V)\), the projection
formula and \eqref{eq:intro} give
\begin{equation}\label{v-multisection}
 L^s=\deg(\rho)(H^s\cdot V),\qquad
 L=-\sum_j h(N_j)\,u^*\OO_X(D_j).
\end{equation}
The first equality reduces (i) to \(L^s>0\). In the second,
an equality in \(\Pic(P)\otimes\Q\), the summands are of two
kinds. If \(i\in I=\{i:u(P)\subset D_i\}\), the pullback
uses the normal bundle of \(D_i\) in \(X\). We call these
branches old. The other branches meeting \(u(P)\) cut out
divisors on \(P\) and will be called new.

Let \(D_I^\circ\) be the connected stratum through the general
point of \(u(P)\) and put \(P^\circ=u^{-1}(D_I^\circ)\).
In a flat marking, write \(\kappa\) for the cone assigned to
\(D_I^\circ\) and \(W=W_\kappa\) for its monodromy filtration.

\proofstep{2}{Constancy of the graded periods}
Let \(\VV_k\) be the variations on \(D_I^\circ\) given by the
weight-graded pieces of the nearby cycles. The normal meridians
act trivially on the graded pieces. For \(\kappa\ne0\) a
rational interior point of the local monodromy cone gives flat
primitive polarizations by the Lefschetz decomposition. For
\(\kappa=0\) we have the original pure polarization.

Let \(f:\,C\to P\) be a map from a smooth connected projective
curve whose image meets \(P^\circ\), and put
\(f^\circ=(uf)|_{f^{-1}(P^\circ)}\). Since \(V\) lies in a
fiber over \(S\), \eqref{eq:covered-line} gives the first
equality in
\begin{equation}\label{v-graded-degrees}
 0=\deg_C (uf)^*\overline{L(\VV)}
  =\sum_k\deg_C\overline{L\big((f^\circ)^*\VV_k\big)} .
\end{equation}
The bars denote Schmid extensions as in \eqref{eq:line}.
The second equality comes from the decomposition of \(\det F^p\)
into determinants on the graded pieces by strictness.
More precisely, for \(r_{pk}=\dim F^p\VV_k\), the highest Hodge
line in the graded tensor of nearby cycles of \(\GG(\VV)\) lies in
\begin{equation}\label{v-graded-tensor}
             \bigotimes_{p=a+1}^{b}\bigotimes_k
                         \bigwedge^{r_{pk}}\VV_k .
\end{equation}
Indeed, a wedge of maximal Hodge index uses every vector of an
adapted basis lying in \(F^p\). By \cite[\S2.5.3, Lemmas~2.16(3),
5.6 and the proof of Lemma~2.21]{BFMT}, restriction to the stratum
and unipotent pullback to \(C\) identify the extended highest line
with the Schmid extension of the line so obtained. Replacing \(a,b\)
by the extreme Hodge indices of each \(\VV_k\) changes the
product only by powers of full determinants. Their monodromy lies
in \(\{\pm1\}\), so their extensions have degree zero.

Each graded variation on \(f^{-1}(P^\circ)\) has unipotent monodromy
at the punctures. Its period map factors algebraically through the
closed pure period image, and a positive power of the extended line
comes from an ample bundle on the compactification of that image
\cite[\S5.1 and Theorem~5.2(3)--(4)]{BFMT}. Every summand in
\eqref{v-graded-degrees} is nonnegative, with strict inequality
for a nonconstant graded period map. If a graded period map had
nonzero differential at some point of \(P^\circ\), a smooth
complete intersection curve through the point with tangent line
outside the kernel would give a positive summand. Thus the
graded flags are locally constant in flat markings on \(P^\circ\).

In particular, \(\kappa\ne0\). Otherwise the graded flag would
determine the full period, and every small connected open set
in \(P^\circ\) would map into a single connected limiting fiber,
contrary to generic finiteness of \(\rho\) and \(s>0\).

A lift of a loop in \(P^\circ\) to the normal circles of the \(D_i\)
preserves the labeled meridians, the graded flags and the primitive
polarizations. The stabilizer of a polarized pure Hodge
structure is compact, and the integral automorphism group is
discrete. The graded monodromy is therefore finite. Since each
eigenvalue on the graded pieces occurs in the original
monodromy, neatness makes the graded action trivial.

\proofstep{3}{The weight filtration at a specialization}
The cone can grow on \(P\setminus P^\circ\). To use a single
functional \(m_\kappa\) on \(P\), we show that the filtration
\(W\) survives every such specialization.

Choose a disk through \(x\in P\setminus P^\circ\) with punctured
disk in \(P^\circ\). In a chart at \(u(x)\), the logarithm
around the puncture is, modulo the old meridians, the sum \(N'\)
of the new logarithms weighted by their positive contact orders.
The old meridians and the puncture loop act trivially on the
graded pieces by Step~2. Hence \(\exp(\Gr^W N')=1\), and
nilpotence gives \(\Gr^W N'=0\). Substitution of the corresponding
multiples of one variable for the new parameters gives a
nilpotent orbit with the old logarithms and the additional
logarithm \(N'\). By \cite[Theorems~(2.3)(ii) and (2.9)(ii)]{CK},
the weight filtration \(W'\) of the total cone induces on
\(\Gr_k^W\) the monodromy filtration of zero centered at \(k\).
In other words,
\begin{equation}\label{v-same-weight}
 \Gr_k^W(W'_a)=
 \begin{cases}
    \Gr_k^W H_\Q & k\le a,\\
    0 & k>a .
 \end{cases}
\end{equation}
The left side is the filtration induced by \(W'_a\) on
\(\Gr_k^W H_\Q\). Vanishing for \(k>a\) yields
\(W'_a\subseteq W_a\), and summing dimensions over \(k\le a\)
gives equality.

The sum of the old logarithms and \(N'\) lies in the relative
interior of the full local cone since every new contact order
is positive. By \eqref{eq:assigned}, the sum also lies in the
relative interior of the assigned cone at \(x\). Both cones
therefore have weight filtration \(W'=W\). Every interior
element lowers \(W\) by two. By linearity and continuity each
branch logarithm does so as well.

\proofstep{4}{The form measuring adjacent extensions}
Every branch logarithm now acts trivially on the quotients
\(W_k/W_{k-2}\). Hence the variation of the adjacent extensions
can be measured across the boundary. The monodromy filtration
on \(\fg\) is centered at zero, and triviality of the graded
monodromy gives fixed real vector spaces and a bracket
\begin{equation}\label{v-spaces}
 E=\Gr^W_{-1}\fg_\R,\qquad Z=\Gr^W_{-2}\fg_\R,
 \qquad [\, ,\, ]:\,\bigwedge^2 E\longrightarrow Z .
\end{equation}
The local untwisted flag \(F\) induces the Hodge filtrations on
\(W_k/W_{k-2}\), since all logarithmic factors act trivially
there. Holomorphicity across the boundary follows from the rank
argument of Cattani, Deligne and Kaplan
\cite[proof of Proposition~3.2]{CDK}. Indeed, assume by induction
on \(k\) that \(\dim(F^p\cap W_{k-1,\C})\) is locally constant
for every \(p\). Then \(\dim F^p\Gr_k^W\) is upper semicontinuous
because \(\dim(F^p\cap W_{k,\C})\) is. By purity the dimensions
for \(p\) and \(k+1-p\) add to \(\dim\Gr_k^W\), so both are
locally constant. Thus \(F^p\cap W_{k,\C}\) and its image in
\((W_k/W_{k-2})_\C\) are holomorphic subbundles. In a local
flat marking the graded flags are constant on a dense open set,
hence everywhere.

Over a fixed graded flag the filtrations on all \(W_k/W_{k-2}\) have
translation coordinates in \(E_\C/F^0 E_\C\). Indeed, for a marked
limiting flag \(F\) the Deligne splitting
\(s_F:\,\bigoplus_k\Gr^W_k H_\C\to H_\C\) carries the graded Hodge
filtration to \(F\). Relative to a reference flag \(F_*\), the change
of splitting \(s_F s_{F_*}^{-1}\) preserves the polarization by
functoriality and acts trivially on \(\Gr^W\)
\cite[(2.22)--(2.28)]{GGR}. Only the weight \(-1\) component
acts on the two-step quotients, and the components preserving
the filtrations form \(F^0 E_\C\). Holomorphicity of the
coordinates follows from the orbit map of the unipotent group
acting trivially on \(\Gr^W\). The splitting argument gives
transitivity, so the orbit map is a submersion and admits local
holomorphic sections.

With the graded marking fixed, a change of flat lift translates the
coordinates by the weight \(-1\) component of a real monodromy element.
The translations are constant, so the local differentials glue to a
closed holomorphic one-form \(\omega\) on \(P\).
In tangential directions the normal logarithmic factors have
zero derivative. Griffiths transversality therefore passes to
the untwisted flag on \(P^\circ\), and \(\omega\) takes values
in \(F^{-1}E_\C/F^0 E_\C=E^{-1,0}\)
\cite[(2.67) and the proof of Lemma~4.31]{GGR}. The inclusion
extends to \(P\) by continuity. Since \(E\) has weight \(-1\),
projection \(E\to E_\C/F^0 E_\C\) is a real isomorphism.
The corresponding real one-form \(\alpha=\omega+\overline\omega\)
has periods equal to the weight \(-1\) components of the
monodromy translations.

Extend the parallel functional \(\lambda=-m_\kappa\) complex
linearly to \(Z_\C\). Its type \((1,1)\) implies that \(\lambda\)
annihilates brackets of two \((-1,0)\)-vectors and their
conjugates. With the wedge denoting alternation in the two
tangent vectors, we obtain a closed real \((1,1)\)-form
\begin{equation}\label{v-form}
 \begin{aligned}
 \Omega&=\tfrac12\lambda([\alpha\wedge\alpha])
          =\lambda([\omega\wedge\overline\omega]),\\
 \Omega(\xi,J\xi)&=2m_\kappa\big(i[\omega(\xi),\overline{\omega(\xi)}]\big),
          \qquad \xi\in T_\R P .
 \end{aligned}
\end{equation}
At a point of \(P^\circ\), \(\omega(\xi)\) is the adjacent derivative
of Definition~\ref{def:adjacent}. Thus \eqref{eq:hyp} gives
semipositivity with null space \(\ker\omega\) on \(P^\circ\).
By continuity \(\Omega\) remains semipositive on \(P\).

\proofstep{5}{The divisor where the cone grows}
We now compare \(h\) with \(m_\kappa\) on the new branches.
For each prime divisor \(P_a\) in their pullback put
\(J_a=\{j\notin I:P_a\subset u^*D_j\}\). For \(j\in J_a\)
let \(n_{ja}\) be the multiplicity of \(P_a\) in \(u^*D_j\)
and \(N_{ja}\) the marked logarithm of the branch at a general
point of \(P_a\).

The symbol \([N_{ja}]\in Z\) is independent of the point and
the path used for transport.
The smooth locus of \(P_a\) away from the other components is
connected. A path there lifts to nearby punctured normal disks in
\(P^\circ\) and transports the labeled meridians. Two such lifts
differ, after matching endpoints, by a loop whose monodromy acts
trivially on \(\Gr^W\), hence also on \(Z\). At a crossing every
local branch is approached from the same smooth locus, so the
symbol and the height agree on all branches.
By Step~3 the weight filtration is unchanged under specialization.
The first two conditions of \eqref{eq:hyp} therefore give an
effective real divisor
\begin{equation}\label{v-residual}
 R=\sum_a r_a P_a,\qquad
 r_a=\sum_{j\in J_a}
       n_{ja}\big(m_\kappa([N_{ja}])-h(N_{ja})\big)
\end{equation}
whose support is precisely the locus where the assigned cone
strictly contains the transported general face \(\kappa\).
Indeed, when the cone grows, some new logarithm must lie outside
\(\kappa\), since the sum of the local logarithms lies in the
relative interior of the larger cone. The corresponding boundary
equation pulls back to a function vanishing at the point and
nonzero on \(P^\circ\). Every local prime of its zero divisor has
strictly positive coefficient in \eqref{v-residual}. Conversely,
a positive coefficient requires a logarithm outside \(\kappa\).

\proofstep{6}{Testing the first Chern class on surfaces}
We claim that the form and divisor of Steps~4 and~5 satisfy
\begin{equation}\label{v-degree}
                 c_1(L)=[\Omega]+\operatorname{cl}(R)
                        \quad\text{in } H^2(P,\R),
\end{equation}
where \(\operatorname{cl}(R)=\sum_a r_a c_1(\OO_P(P_a))\)
(see \cite[\S\S2.3 and 4.4]{Huybrechts}).
We test the equality on closed oriented surfaces. After
puncturing a surface at the zeros of normal sections and at
its intersections with the new branches, the monodromy relation
will express the degree of \(L\) in terms of the periods of
\(\alpha\) and the contact orders.

Every integral two-cycle is homologous to the pushforward of
the fundamental class of a possibly disconnected closed oriented
surface. Pair and glue the cancelling edges of the singular
triangles, then separate the vertices according to the components
of their links. Smoothing the map and perturbing by transversality
to a finite smooth stratification reduces the calculation to a
smooth map \(f:\,\Sigma\to P\) from a connected closed oriented
surface transverse to the \(P_a\). We may avoid their singular
loci and mutual intersections, which have real codimension at
least four. For \(x\in f^{-1}(P_a)\) write \(\epsilon_x\) for
the local intersection sign and for \(i\in I\) put
\(d_i=\deg_\Sigma (uf)^*\OO_X(D_i)\).

For each \(i\in I\) choose a smooth transverse section of the
pulled-back normal line. Its zeros have total index \(d_i\).
Choose the zero sets disjoint from one another and from the
contacts with the \(P_a\). Off the resulting punctures, the
unit directions of the sections lift \(uf\) to the real oriented
blowup of \(X\) along the boundary, whose fibers over \(D_I^\circ\)
are products of the normal circles. An inward deformation along
the boundary faces makes the inclusion of the interior a homotopy
equivalence. The lifted loops thus have well-defined monodromy.

\proofstep{7}{The monodromy relation and the signs}
Recall our path convention \(T_{ab}=T_aT_b\) for \(a\) followed
by \(b\). In the inverse parallel transport marking, a positive
meridian \(w_j\mapsto w_j+1\) in \(z_j=\exp(2\pi i w_j)\)
acts by \(T_j=\exp N_j\).
For handle loops \(a_\ell,b_\ell\) with
\(a_\ell\cdot b_r=\delta_{\ell r}\), the periods
\(A_\ell=\int_{a_\ell}f^*\alpha\) and
\(B_\ell=\int_{b_\ell}f^*\alpha\) satisfy
\begin{equation}\label{v-polygon}
 \sum_{i\in I} d_i[N_i]
 +\sum_a\sum_{x\in f^{-1}(P_a)}\epsilon_x
        \sum_{j\in J_a} n_{ja}[N_{ja}]
 =\sum_{\ell=1}^{g(\Sigma)}[A_\ell,B_\ell]
 \quad\text{in }Z .
\end{equation}
Indeed, the positively oriented boundary of the handle polygon
traverses the commutators
\(a_\ell b_\ell a_\ell^{-1}b_\ell^{-1}\). In the punctured polygon
their product equals a product of conjugates of the counterclockwise
puncture loops. Near a zero of a normal section its direction winds
by the local index. At a contact with \(P_a\), a defining equation
of \(D_j\) pulls back on \(P\) to a unit times a local equation of
\(P_a\) raised to the power \(n_{ja}\). The winding on \(\Sigma\)
is therefore \(\epsilon_x n_{ja}\).

All lifted monodromies act trivially on \(\Gr^W\), so their
logarithms lie in \(W_{-1}\fg\). Modulo \(W_{-3}\fg\) the
puncture logarithms are central and the
Baker--Campbell--Hausdorff formula reduces to
\begin{equation}\label{v-bch}
 \begin{aligned}
 \log(\exp A\exp B)&=A+B+\tfrac12[A,B],\\
 \log(\exp A\exp B\exp(-A)\exp(-B))&=[A,B].
 \end{aligned}
\end{equation}
Only the weight \(-1\) components of the handle logarithms
contribute to the brackets. By Step~4 these components are
\(A_\ell,B_\ell\), giving \eqref{v-polygon} with the indicated
signs.

\proofstep{8}{From monodromy to degree}
Pair \eqref{v-polygon} with \(\lambda=-m_\kappa\).
On the right, write \(\alpha=\sum_a e_a\alpha_a\) in a real
basis of \(E\) and apply the bilinear relation on \(\Sigma\)
to \(f^*\alpha_a,f^*\alpha_b\). The two terms in the alternating
pairing of the periods contribute equally after summation
against \([e_a,e_b]\). Hence
\begin{equation}\label{v-periods}
 \sum_\ell\lambda([A_\ell,B_\ell])
    =\tfrac12\int_\Sigma\lambda([f^*\alpha\wedge f^*\alpha])
    =\int_\Sigma f^*\Omega .
\end{equation}
On the left of \eqref{v-polygon} the old branches contribute
their degrees in \eqref{v-multisection}, since
\(m_\kappa([N_i])=h(N_i)\). At a contact \(x\in f^{-1}(P_a)\),
the degree of \(f^*L\) uses \(-h(N_{ja})\) in place of
\(-m_\kappa([N_{ja}])\). Summing the differences with signed
contact orders \(\epsilon_x n_{ja}\) gives \(\epsilon_x r_a\)
by \eqref{v-residual}. Combining with \eqref{v-periods} gives
\begin{equation}\label{v-surface}
 \deg_\Sigma f^*L=\int_\Sigma f^*\Omega
              +\sum_a r_a\sum_{x\in f^{-1}(P_a)}\epsilon_x .
\end{equation}
The signed sum in \eqref{v-surface} is the pairing of
\(\operatorname{cl}(R)\) with \(f_*[\Sigma]\). Evaluation on all
integral two-cycles proves \eqref{v-degree}.

\proofstep{9}{Nefness and the induction inequality}
For a curve \(V\) in any fiber, effectivity of \(R\) and
semipositivity of \(\Omega\) give \(H\cdot V\ge0\) by
\eqref{v-multisection} and \eqref{v-degree}. The projection
formula on curves then gives nefness of \(L\) on every
multisection \(P\). On \(P\), intersection with \(L\) corresponds
to cup product with \(c_1(L)\) \cite[\S\S19.1--19.2]{Fulton}.
For an ample class \(a\) and rational \(t>0\), \(c_1(L)+ta\)
is ample \cite[\S1.4]{Lazarsfeld}. Pairing the \((s-1)\)-st
power of a K\"ahler representative with \(\Omega\) and letting
\(t\to0\) gives
\begin{equation}\label{v-slice}
 L^s=L^{s-1}\cdot R+\int_P c_1(L)^{s-1}\wedge\Omega
          \ \ge\ L^{s-1}\cdot R .
\end{equation}
The divisor term alone suffices whenever \(R\ne0\).

\proofstep{10}{A component mapping onto a divisor when \(R\ne0\)}
Suppose \(R\ne0\). For \(s=1\), \eqref{v-slice} gives
\(\deg L\ge\deg R>0\). For \(s>1\) assume \eqref{v-conclusion}
in smaller dimensions. A component of \(R\) whose image has
codimension at least two in \(V\) contributes zero to
\(L^{s-1}\cdot R\). We shall use the local characters of
Proposition~\ref{prop:cartier} to find a component whose image
has codimension one.

In the Stein factorization
\(P\xrightarrow{r}V'\to V\) of \(\rho\), the space \(V'\) is normal,
\(r\) is birational and the second map is finite.
Take \(x\in\Supp R\) and put \(y=r(x)\). In a common tubular
chart at \(\rho(x)\) the cone \(\tau\) assigned at \(x\) strictly
contains the general face \(\kappa\) marked near \(x\).
For each proper face \(\delta\) of \(\tau\), the character
construction in \eqref{eq:character} gives a holomorphic function
\(f_\delta\) near \(\rho(x)\) on \(T\). Its exponent is an
integral linear form nonnegative on \(\tau\) with zero set
\(\delta\) there. By Step~2 of the proof of
Proposition~\ref{prop:cartier}, the function is nonzero precisely
where the assigned face is contained in \(\delta\).
Use the same notation for the pullbacks to \(V'\). We claim
that near \(y\) the equation \(f_\kappa=0\) cuts out the locus
where the cone grows.

If \(\kappa\not\subset\delta\), then \(f_\delta\) vanishes on
the image of \(P^\circ\) near \(x\). Every neighborhood of \(x\)
meets the open subset of \(P^\circ\) where \(r\) is an
isomorphism, so the image contains open sets arbitrarily close
to \(y\). Irreducibility of the normal analytic germ \((V',y)\)
forces all such \(f_\delta\) to vanish in a neighborhood of \(y\).
Every assigned face above that neighborhood therefore contains
\(\kappa\). At points of \(P^\circ\) the dimension of the face
is \(\dim\kappa\), so the general face in the chart is always
\(\kappa\).

Now \(f_\kappa(y)=0\), but the germ is nonzero since its pullback
is nonzero on \(P^\circ\) near \(x\). Its zero locus has a
component of codimension one, above which the assigned face
strictly contains \(\kappa\). By Step~5 the inverse image lies
in \(\Supp R\). Since \(r\) is proper and surjective, the images
of the finitely many components of \(R\) cover the local divisor.
Finiteness of \(V'\to V\) gives \(\dim\rho(P_a)=s-1\) for some
\(P_a\) with \(r_a>0\). The image lies in the same fiber of
\(\beta\) as \(V\), so induction gives
\begin{equation}\label{v-component}
 L^{s-1}\cdot P_a
    =\deg(P_a\to\rho(P_a))\big(H^{s-1}\cdot\rho(P_a)\big)>0 .
\end{equation}
Nefness makes every other term in \(L^{s-1}\cdot R\)
nonnegative. Hence \(L^s\ge L^{s-1}\cdot R>0\).

\proofstep{11}{Rigidity on curves when \(R=0\)}
Suppose \(R=0\). By Step~5 the assigned cone is \(\kappa\)
everywhere in the transported markings, and \eqref{v-degree}
gives \(L^s=\int_P\Omega^s\). To prove that \(\Omega\) has
full rank at a general point, we shall show that \(\rho\)
contracts every complete curve meeting \(P^\circ\) along
which \(\omega\) vanishes.

Let \(f:\,C\to P\) be a map from a smooth connected projective
curve with \(C^\circ=f^{-1}(P^\circ)\ne\varnothing\) and
\(f^*\omega=0\). The marked flags on all \(W_k/W_{k-2}\) are
constant on \(C^\circ\). Near a point of \(C\setminus C^\circ\)
the untwisted flag represents the full orbit modulo
\(\exp(\kappa_\C)\). Indeed, the additional branch logarithms
belong to \(\kappa\), so both the missing logarithmic factors
and changes of normal equations act through \(\exp(\kappa_\C)\).
The local monodromy around the puncture acts through the same
group with real exponents. The marked orbits thus extend
holomorphically on the universal cover of \(C\), with real
monodromy modulo \(\exp(\operatorname{span}_\R\kappa)\).

To locate the curve in a single tube, temporarily restore the
level indices. By \eqref{eq:covered-units}, the image of
\(C^\circ\) under \(puf:\,C\to X\) lies in one stratum of the
original model. Each missing point maps to an incident stratum
with the same assigned cone. Hence \(puf(C)\) lies in one
nilpotent cone closure of \(X\) by
\cite[Lemma~5.2 and Definition~5.4]{DT}. The connected image
\(uf(C)\) lies in one component \(O_1\) of the inverse image
of its tube. The actual monodromy there lies in \(\Delta_1\),
which centralizes \(\kappa\) by the argument preceding
\eqref{eq:chart-completion}.

We can therefore compare the marked orbits along \(C\) in
the centralizer \(C_\kappa\) of \(\kappa\) in the polarization
group.

\proofstep{12}{The filtration on the centralizer}
The adjacent flags are fixed. To study extensions between
weights farther apart, filter \(C_\kappa\) by the rational
subgroups
\begin{equation}\label{v-centralizer}
 C_\kappa^{-j}=\{g\in C_\kappa:(g-1)W_k\subset W_{k-j}
                    \text{ for all }k\},\qquad j\ge1.
\end{equation}
Fix a reference flag \(F_*\) on \(C\). Every marked representative
\(F\) belongs to \(C_\kappa^{-2}(\C)F_*\). Indeed, the change of
splitting \(s_F s_{F_*}^{-1}\) commutes with every \(N\in\kappa\)
because \(N\) is a morphism of type \((-1,-1)\) for both flags.
The flags induce the same mixed Hodge structure on \(W_k/W_{k-2}\),
so their splittings agree there by functoriality. Thus
\(s_F s_{F_*}^{-1}\in C_\kappa^{-2}(\C)\).

Monodromy acts trivially on the graded lattice, and its weight
\(-1\) component preserves each two-step filtration. As a real
vector in \(F^0 E_\C\), that component vanishes. Monodromy
representatives therefore belong to \(C_\kappa^{-2}(\R)\).

The rational span \(\kappa_\Q\) is the Lie algebra of a central
unipotent subgroup \(A_\kappa\) of \(C_\kappa^{-2}\). To remove
the ambiguity in the orbit representatives, put
\begin{equation}\label{v-unipotent}
 U=C_\kappa^{-2}/A_\kappa,\qquad
 U^j=\im(C_\kappa^{-j}\to U),\qquad
 E_j=U^j/U^{j+1}\quad(j\ge2).
\end{equation}
Since commutators add filtration indices, each \(E_j\) is a
vector group. Its Lie algebra carries a pure Hodge structure of
weight \(-j\). Indeed, \(\operatorname{Lie}C_\kappa\) is a mixed
Hodge substructure of \(\fg\) for \((W,F_*)\), being the common
kernel of the brackets with the logarithms. The Lie algebras in
\eqref{v-centralizer} give its weight filtration in negative
degrees \cite[(2.29), (2.35)--(2.37)]{GGR}. Passing to the
quotient by \(\kappa_\Q\) removes a subspace of type \((-1,-1)\)
in degree
\(-2\). The stabilizer in \(U(\C)\) of the orbit of \(F_*\) has Lie
algebra \(F^0\operatorname{Lie}U_\C\). In fact, a representative
preserving that orbit becomes a flag stabilizer after multiplication
by an element of \(A_\kappa(\C)\), and the quotient map is strict
for the Hodge filtration.

\proofstep{13}{Rigidity by induction on the distance between weights}
We prove inductively that the moving orbit is a translate
of the reference orbit by \(U^j(\C)\) and that the monodromy
lies in \(U^j(\R)\). Step~12 gives the initial case \(j=2\).
Assume both assertions for \(j\). The obstruction to passing
to \(j+1\) is a holomorphic coordinate \(\varphi_j\), normalized
to vanish at a lift of the reference point, with
\begin{equation}\label{v-coordinate}
 \varphi_j:\,\widetilde C\longrightarrow E_{j,\C}/F^0E_{j,\C},
 \qquad
 d\varphi_j\in H^0(C,\Omega_C^1)\otimes E_j^{-1,1-j}.
\end{equation}
To define \(\varphi_j\) on the universal cover \(\widetilde C\),
project a translating element in \(U^j(\C)\) to \(E_{j,\C}\)
and take its class modulo \(F^0 E_{j,\C}\). The class is
well defined since the stabilizer has Lie algebra
\(F^0\operatorname{Lie} U^j_\C\), whose image in \(E_{j,\C}\)
is \(F^0 E_{j,\C}\) by strictness. Local flag representatives
belong to the orbit of \(C_\kappa^{-j}(\C)A_\kappa(\C)\) through
\(F_*\). The orbit is locally closed in the flag variety, and
both the orbit map and multiplication of the two commuting
factors onto their product are submersions. Thus the translating
elements admit local holomorphic choices.

Deck transformations translate \(\varphi_j\) by projections
of real vectors in \(E_{j,\R}\), so \(d\varphi_j\) descends to
\(C\). To determine its Hodge type, write a representative on
a disk in \(C^\circ\) as \(gF_*\) with
\(g\) holomorphic in \(C_\kappa^{-j}(\C)\), up to a factor
\(\exp(a)\) with \(a\) in \(\kappa_\C\). Removing that factor
preserves horizontality, since \(da\) has type \((-1,-1)\).
Thus \(g^{-1}dg\) belongs to \(F^{-1}\) for the reference flag.
Projection to degree \(-j\) gives \(d\varphi_j\) with values in
\(F^{-1}E_{j,\C}/F^0E_{j,\C}=E_j^{-1,1-j}\).
The inclusion extends across \(C\setminus C^\circ\) by holomorphicity.

The reality of the periods now forces \(\varphi_j\) to be
constant. For \(j=2\), the periods of \(d\varphi_2\) lie in
the real part
of \(E_2^{-1,-1}\), since they come from real vectors and are supported
in type \((-1,-1)\) modulo \(F^0\). In a real basis the imaginary
parts of the primitives are harmonic functions on the compact curve.
Hence they are constant, and so are the holomorphic primitives.
For \(j\ge3\) the conjugate summand \(E_j^{1-j,-1}\) is distinct from
\(E_j^{-1,1-j}\) and also survives modulo \(F^0\). A period coming
from a real vector and supported in only the latter summand must
vanish. The primitives then descend to holomorphic functions on \(C\)
and are again constant.

In either case \(\varphi_j\) vanishes at the reference point and
hence everywhere. The translating element therefore projects into
\(F^0 E_{j,\C}\).
By strictness and the unipotent exponential, some element of
the stabilizer has the same projection. Multiplication on the
right by its inverse leaves the orbit unchanged and puts the
translating element in \(U^{j+1}(\C)\). The monodromy projects
to zero since \(E_{j,\R}\cap F^0E_{j,\C}=0\). Both inductive
assertions follow for \(j+1\).

The filtration terminates, so the full marked orbit is constant
modulo \(\exp(\kappa_\C)\). Connectedness of \(C\) and
Lemma~\ref{lem:covered-fibers} give constancy of \(\rho f\),
as asserted in Step~11.

\proofstep{14}{Full rank of the form at a general point}
We apply rigidity to curves in the fibers of a map obtained by
integrating \(\omega\). Every period of \(\alpha\) on \(P^\circ\)
lies in \(E_\Q=\Gr^W_{-1}\fg_\Q\), since each is the weight
\(-1\) component of the logarithm of an integral unipotent
transformation. Every loop in \(P\) can be moved off
\(P\setminus P^\circ\), and \(H_1(P,\Z)\) is finitely generated.
Hence all periods lie in a single full lattice \(\Lambda\subset E\).
In a rational basis, a common denominator \(d\) for the periods
of a finite generating set gives \(\Lambda=d^{-1}\Z^{\dim_\R E}\).
Fixing \(x_0\in P\), we obtain a map to a compact complex torus
\begin{equation}\label{v-torus}
 \theta:\,P\longrightarrow E_\C/(F^0 E_\C+\Lambda),
 \qquad x\longmapsto \int_{x_0}^x\omega ,
 \qquad d\theta=\omega .
\end{equation}
Suppose \(\dim\theta(P)<s\). Choose a general point of
\(P^\circ\) where \(\rho\) is quasi-finite. The fiber of
\(\theta\) through that point has a positive-dimensional
component there and is algebraic by Chow's theorem. Hyperplane
sections give an integral curve in the fiber through the chosen
point. On its normalization the pullback of \(\omega\) vanishes.
By Steps~11--13, \(\rho\) contracts the curve, contradicting
quasi-finiteness. Thus \(\omega\) has rank \(s\) at a general
point, where \(\Omega\) is positive definite by \eqref{v-form}.
Since \(R=0\), formula~\eqref{v-degree} gives
\begin{equation}\label{v-volume}
                     L^s=\int_P\Omega^s>0 .
\end{equation}

\proofstep{15}{Relative ampleness}
In both cases \(L^s>0\) by Steps~10 and~14. Dividing by
\(\deg\rho\) in \eqref{v-multisection} proves \eqref{v-conclusion}.
To deduce relative ampleness on the algebraic space \(T\), take
a finite surjection \(q:\,T'\to T\) from a proper scheme as in
\cite[\S7, proof of Theorem~1.6]{FM}. Every positive-dimensional
integral subvariety of a fiber of \(\beta q\) maps finitely onto
an integral subspace of the same dimension in a fiber of \(\beta\).
The projection formula and the relative Nakai--Moishezon criterion
for schemes \cite[Theorem~1.5]{FM} give relative ampleness of
\(q^*H\). For an ample divisor \(A\) on \(S\) and \(n\) large,
\(q^*(H+n\beta^*A)\) is therefore ample on \(T'\).
Every positive-dimensional integral closed subspace of \(T\)
is dominated by a component of its inverse image of the same
dimension. The projection formula gives positive top intersection
of \(H+n\beta^*A\) on each such subspace. By
\cite[Theorem~1.6]{FM}, \(H+n\beta^*A\) is ample on \(T\), so
\(H\) is \(\beta\)-ample.
\end{proof}

\subsection{Projectivity at the original level}
The intersection inequalities of Proposition~\ref{prop:vertical}
descend along the finite surjection \(b:\,T_1\to T\).

\begin{proof}[Proof of Theorem~\ref{thm:projectivity}]
Restore the subscripts in \eqref{eq:neat-convention}. The
divisor \(H\) of Proposition~\ref{prop:cartier} satisfies (i),
and \(H_1=b^*H\). For a positive-dimensional integral closed
subspace \(V\) of a fiber of \(\beta\), choose an integral
component \(V_1\) of \(b^{-1}(V)\) dominating \(V\).
Since \(b\) is finite and surjective, \(s=\dim V=\dim V_1\).
Applying Proposition~\ref{prop:vertical} in the fiber of
\(\beta b\) containing \(V_1\), we obtain by the projection formula
\begin{equation}\label{eq:finite-degree}
 [\C(V_1):\C(V)](H^s\cdot V)=(H_1^s\cdot V_1)>0.
\end{equation}
Thus \(H^s\cdot V>0\) for every such \(V\). The argument in
Step~15 of the proof of Proposition~\ref{prop:vertical} gives
relative ampleness of \(H\). Since \(S\) is projective, so is
\(T\).
\end{proof}

The criterion applies to any height satisfying \eqref{eq:hyp}.
For the projectivity conjecture we are free to subdivide the
monodromy cones, and can therefore use the height constructed
in Section~\ref{h-section}.

\begin{proof}[Proof of Theorem~\ref{cor:dt}]
\proofstep{1}{Choice of the complex and the model}
Start with the finite combinatorial monodromy complex of
\cite[Theorem~2.7]{DT} on \(\widehat B\). Its cells and face
identifications form the marked complex described at the beginning
of Section~\ref{sec:divisor}. Theorem~\ref{thm:height} gives
compatible subdivisions and a rational height \(h\).
The subdivisions agree on the common cells, so
\cite[Theorems~2.8 and~4.12]{DT} gives a compatible smooth
projective toroidal modification \(X\to\widehat B\).

\proofstep{2}{The two strict inequalities}
For each nonzero cell \(\kappa\) take
\(m_\kappa(u)=\tr(M_\kappa u)\) as in \eqref{eq:trace-marking}.
Equivariance under the tube monodromy gives parallelism, and
\eqref{eq:carrier} and \eqref{eq:untwisted-flag} give type
\((1,1)\) for the raising operators in \eqref{h-average}.
By \eqref{h-support} the form \(m_\kappa\) agrees with \(h\) on
\(\kappa\) and strictly dominates \(h\) off \(\kappa\) in every
incident cone with the same weight filtration.

For a nonzero adjacent derivative \(v\), differentiation of
\eqref{eq:commuting-flag} gives commutation with every lowering
operator in the construction. Each summand of \eqref{h-average}
therefore gives a strictly positive pairing with \(i[v,\bar v]\)
by \eqref{h-horizontal}. Thus the same trace form satisfies
all of \eqref{eq:hyp}. Theorem~\ref{thm:projectivity} gives
the relatively ample boundary divisor and the projectivity of
\(T\).
\end{proof}

\subsection{The section ring of the completion}

Relative ampleness recovers \(T\) from vanishing orders on
\(X\). In the setting of Theorem~\ref{thm:projectivity}, take
\(d\in\Z_{>0}\) sufficiently divisible that \(dH\) is Cartier
and the coefficients \(b_j\) below are integral. Put
\begin{equation}\label{eq:boundary-orders}
 b_j=d\,h(N_j),\qquad E=\sum_j b_jD_j=-\pi^*(dH)\ge0.
\end{equation}
For \(m\ge0\) let \(\mathcal I_m\subseteq\OO_S\) be the ideal
sheaf of functions \(s\in\OO_S(U)\) satisfying
\begin{equation}\label{eq:vanishing-ideal}
  \ord_{D_j}(g^*s)\geq m b_j
  \qquad\text{whenever }D_j\cap g^{-1}(U)\ne\varnothing.
\end{equation}

\Needspace{18\baselineskip}
\begin{corollary}[Blowup and section ring]\label{cor:boundary-proj}
Let \(H\) be the divisor of Theorem~\ref{thm:projectivity}.
Fix \(d,E\) as in \eqref{eq:boundary-orders} and define
\(\mathcal I_m\) by \eqref{eq:vanishing-ideal}. Then the
following hold.
\begin{enumerate}
\item Each \(\mathcal I_m\) is coherent and integrally closed.
The algebra \(\bigoplus_{m\ge0}\mathcal I_m\) is finitely generated
over \(\OO_S\).
\item For every sufficiently divisible \(e>0\), there are isomorphisms
over \(S\)
\begin{equation}\label{eq:blowup}
    T\simeq\Proj_S\!\left(\bigoplus_{m\geq0}\mathcal I_m\right)
     \simeq\operatorname{Bl}_{\mathcal I_e}S .
\end{equation}
\item For each sufficiently divisible \(n>0\) as in \eqref{eq:bfmt-map}
and all sufficiently large \(k\),
\begin{equation}\label{eq:proj-sections}
    T\simeq\Proj\!
    \bigoplus_{m\geq0} H^0\!\left(X,
    \mathcal L_{X,n}^{\otimes km}\otimes\OO_X(-mE)\right).
\end{equation}
\end{enumerate}
\end{corollary}

\begin{proof}
\proofstep{1}{The graded algebra of vanishing ideals}
On the smooth variety \(X\), vanishing to order at least \(m b_j\)
along each \(D_j\) defines \(\OO_X(-mE)\). Since \(g_*\OO_X=\OO_S\),
we have \(\mathcal I_0=\OO_S\) and \(\mathcal I_m=g_*\OO_X(-mE)\).
Properness of \(g\) gives coherence. A local function \(s\)
integral over \(\mathcal I_m\) satisfies a monic equation of
degree \(r\) in which the coefficient of \(s^{r-i}\) belongs to
\(\mathcal I_m^i\) for \(1\leq i\leq r\).
If \(g^*s\) had order less than \(m b_j\) along \(D_j\), its \(r\)-th
power would have strictly smaller order there than every other term.
Hence \(s\in\mathcal I_m\).

For \(M=\OO_T(dH)\), the inclusion \(M\subset\OO_T\) comes
from the effective divisor \(-dH\). Since
\(\pi_*\OO_X=\OO_T\) and \(\pi^*M=\OO_X(-E)\), the projection
formula identifies \(\pi_*\OO_X(-mE)\) with \(M^{\otimes m}\).
The identifications respect multiplication. Pushing forward under
\(\beta\) gives an equality of graded subalgebras of \(\OO_S[t]\),
\begin{equation}\label{eq:graded-ideals}
 \bigoplus_{m\ge0}\mathcal I_m t^m=
 \bigoplus_{m\ge0} (\beta_* M^{\otimes m})t^m.
\end{equation}
Here \(t\) records the degree. Over an affine open of \(S\), a
high power \(M^a\) embeds \(T\) into relative projective space.
For \(0\le j<a\), the module of sections of \(M^j\) twisted by
powers of \(M^a\) is finitely generated over the homogeneous
coordinate ring by Serre's theorem. Summing over the residue
classes proves finite generation.

\proofstep{2}{From the relative \(\Proj\) to a blowup}
Since \(M\) is \(\beta\)-ample, the natural map from \(T\) to
the relative \(\Proj\) of \eqref{eq:graded-ideals} is a dense
open immersion \cite[Proposition~4.6.3]{EGAII}. Properness over
\(S\) makes the immersion an isomorphism. On each member of a
finite affine cover of \(S\), \cite[Lemma~2.1.6(v)]{EGAII}
gives an integer \(h>0\) such that
\(\mathcal I_{hm}=\mathcal I_h^m\) for every \(m\ge1\).
For any multiple \(e=kh\) on the same open,
\begin{equation}\label{eq:veronese-ideal}
 \mathcal I_{em}=\mathcal I_h^{km}=\mathcal I_e^m .
\end{equation}
A common multiple works on all of \(S\). By
\eqref{eq:veronese-ideal} the \(e\)-th Veronese is the Rees
algebra of \(\mathcal I_e\). Since passage to a Veronese preserves
relative \(\Proj\), we obtain \eqref{eq:blowup} by the definition
of the blowup \cite[Chapter~II, \S7]{Hartshorne}.

\proofstep{3}{The absolute section ring}
For \(k\gg0\), the line bundle \(M_k=\OO_T(dH)\otimes\beta^*A^{\otimes k}\)
is ample. Proposition~\ref{prop:comparison} identifies its pullback to
\(X\) with \(\mathcal L_{X,n}^{\otimes k}\otimes\OO_X(-E)\).
Since \(\pi_*\OO_X=\OO_T\), pullback identifies the section ring
of \(M_k\) with the ring in \eqref{eq:proj-sections}. Its
\(\Proj\) recovers \(T\) by ampleness of \(M_k\).
\end{proof}

\subsection{A compactification of a nonnormal open image}
The polarization just constructed restricts on \(Y'\) to a
power of the Griffiths line pulled back from \(Y\). When the
nonnormal locus of \(Y\) is proper, we can use that restriction
to replace the open normalization by \(Y\) without changing the
boundary.

\Needspace{9\baselineskip}
\begin{corollary}[A nonnormal period image]\label{cor:nonnormal}
Assume the hypotheses of Theorem~\ref{thm:projectivity}.
Suppose that \(\nu:\,Y'\to Y\) in \eqref{eq:open} is the normalization
and that the nonnormal locus \(Z\subset Y\) is proper over \(\C\).
Then there exist a projective compactification \(\overline Y\) of
\(Y\) and a finite morphism \(q:\,T\to\overline Y\) extending \(\nu\)
such that \(q\) is an isomorphism over \(\overline Y\setminus Z\).
\end{corollary}

\begin{proof}
Since \(Z\) is proper, \(Z'=\nu^{-1}(Z)\) is proper and hence
closed in \(T\). Glue \(Y\) and \(T\setminus Z'\) along
\(Y\setminus Z\simeq Y'\setminus Z'\) and denote the result by
\(\overline Y\). The map \(\nu\) on \(Y'\) and the identity on
\(T\setminus Z'\) agree on the overlap, defining
\(q:\,T\to\overline Y\) with the required restrictions.

To verify separatedness, consider the open immersion
\(\iota:\,Y'\hookrightarrow T\). The map
\((\nu,\iota):\,Y'\to Y\times T\) is proper since \(\nu\) is
finite and \(T\) is separated. Over \(Y\times(T\setminus Z')\)
the restriction is the graph of the gluing, hence a proper immersion.
The graph is closed and the glued scheme is separated.
On the two open sets the map \(q\) is finite and surjective.
Consequently \(\overline Y\) is universally closed and hence proper.

Choose \(d\) as in \eqref{eq:boundary-orders} and \(n\) as in
\eqref{eq:to-image-line}. For \(k\) sufficiently large,
\(M_k=\OO_T(dH)\otimes\beta^*A^{\otimes k}\) is ample.
Over \(Y'\) the boundary equation is a unit.
Together with \eqref{eq:finite-image} and \(\beta|_{Y'}=\id\),
the trivialization gives
\begin{equation}\label{eq:glue-line}
       M_k|_{Y'}\simeq\nu^*(A_Y^{\otimes k}|_Y).
\end{equation}
Use \eqref{eq:glue-line} on \(Y'\setminus Z'\) to glue
\(A_Y^{\otimes k}|_Y\) to \(M_k|_{T\setminus Z'}\).
The resulting line bundle \(N\) on \(\overline Y\) satisfies
\(q^*N\simeq M_k\). For any integral subvariety of \(\overline Y\),
apply the projection formula to a component of its inverse image
dominating the subvariety. Finiteness of \(q\) and ampleness of
\(M_k\) give positive top intersection with \(N\).
The Nakai--Moishezon criterion yields ampleness of \(N\), hence
projectivity of \(\overline Y\).
\end{proof}

\section{Boundary fibers in moduli spaces}\label{sec:moduli}

The fibers of \(\beta\) admit two instructive descriptions
in moduli problems. For a one-node degeneration of Jacobians,
a single extension class can determine both branches of the
node. At a triple modular cusp the filtrations on every
\(W_j/W_{j-2}\) may stay fixed while the point of a residual
torus varies. Both types of boundary data already appear in
the Siegel period matrix.

\subsection{Principally polarized abelian schemes}

For a principally polarized abelian scheme \(\mathcal A\to B\)
of relative dimension \(g\), write \(f\) for the classifying
map and \(\Gamma_B\) for the monodromy group on integral \(H^1\).
With a symplectic level-\(n\) structure we have
\begin{equation}\label{eq:siegel-family-map}
 f:\,B\longrightarrow\mathcal A_g(n)=\Gamma(n)\backslash\mathfrak H_g,
 \qquad \Gamma_B\subseteq\Gamma(n)\subseteq\operatorname{Sp}_{2g}(\Z).
\end{equation}
Here \(\mathfrak H_g\) is Siegel upper half-space and
\(\Gamma(n)\) the principal congruence subgroup of level \(n\).
The level structure determines a component of the coarse moduli
space. Take \(n=1\) when no level is prescribed. At levels
\(1\) and \(2\) the given family provides the lift to fine level,
since the coarse moduli space has no universal family.
For the toroidal and minimal compactifications of Siegel moduli,
see \cite[Chapters~IV--V]{FC}.

In a symplectic basis with the \(k\) degenerating coordinates first,
the period matrix near a cusp has the form
\begin{equation}\label{eq:siegel-matrix}
 \begin{pmatrix}P&U\\ U^{\mathsf t}&\Omega\end{pmatrix}\in\mathfrak H_g,
 \qquad P\in\Sym_k(\C),\quad
 U\in\operatorname{Mat}_{k,g-k}(\C),\quad\Omega\in\mathfrak H_{g-k}.
\end{equation}
In a boundary chart \(\Omega\) gives the abelian part, and
the rows of \(U\), taken modulo its period lattice, give the
extension classes for an ordered basis of the character group
of the torus. The cone determines which characters of the
central coordinate \(P\) survive at the boundary. We compare
the resulting toroidal map with the nilpotent-orbit quotient
for the actual monodromy group \(\Gamma_B\), which can be
smaller than \(\Gamma(n)\).

\Needspace{18\baselineskip}
\begin{theorem}[Stein factorizations in Siegel moduli]\label{thm:siegel-family}
Let \(\mathcal A\to B\) be a principally polarized abelian scheme
of relative dimension \(g\) over a smooth connected quasi-projective
variety. Let \(f,\Gamma_B\) be as in \eqref{eq:siegel-family-map}.
Then one can choose a smooth projective compactification \(X_0\)
of \(B\) with simple normal crossings boundary, a monodromy complex
with compatible model \(X\to X_0\) as in
Definition~\ref{def:monodromy-complex}, and a projective toroidal
compactification \(M'\) of \(\mathcal A_g(n)\) with the following
properties.
\begin{enumerate}
\item The map \(f\) extends to a morphism \(h:\,X\to M'\).
Write its Stein factorization as
\begin{equation}\label{eq:siegel-stein}
 X\xrightarrow{\ h_{\mathrm{St}}\ }Z\longrightarrow h(X)
    \lhook\joinrel\longrightarrow M'.
\end{equation}
\item For the quotient \(\pi:\,X\to T\) of \eqref{eq:stein} formed
with \(\Gamma_B\), there is a unique isomorphism \(\mu:\,T\to Z\)
such that \(h_{\mathrm{St}}=\mu\circ\pi\).
\item Over \(X^\circ=h^{-1}(\mathcal A_g(n))\), the Stein factor
is \(Y'\) of \eqref{eq:open}. If \(f\) is proper onto its locally
closed image, then \(Z\) also compactifies the Stein factor of \(f\)
on \(B\).
\item Let \(a:\,M'\to\mathcal A_g(n)^{\mathrm{Sat}}\) be the Satake
projection. The Stein map of \(a\circ h\) is
\(\beta\circ\pi:\,X\to S\), with \(\beta\) as in \eqref{eq:comparison}.
\end{enumerate}
\end{theorem}

\begin{proof}
We construct compatible toroidal models by recovering the
monodromy cones from orders of boundary divisors. For that
purpose, distinct rays of a single cone must remain distinguishable
at level \(n\). Once the models are constructed, we compare the
Stein maps on curves, where countability of the changes of
marking allows passage from \(\Gamma(n)\) to \(\Gamma_B\).

\proofstep{1}{An invariant projective fan at neat level}
At the neat level \(\ell=3n\), compatible smooth cone decompositions with
polarization functions give a projective toroidal compactification
\cite[Proposition~7.3.1.4 and Theorem~7.3.3.4]{Lan}.
For \(G=\Gamma(n)/\Gamma(\ell)\), intersect the finitely many
\(G\)-translates of the decompositions at each cusp. Let
\(W_{\mathrm{tor}}\) be the compactification for a common
admissible smooth refinement \cite[proof of Lemma~7.1.1.5]{Lan}.
The intersection fans agree on faces and have finitely many
orbits of cones, since each intersection cone contains a cone
of the common refinement of the same dimension. The maps from
\(W_{\mathrm{tor}}\) to the translated compactifications are
proper and respect the strata \cite[Proposition~6.4.2.3]{Lan}.
Their product maps \(W_{\mathrm{tor}}\) onto the diagonal
closure and, by normality of \(W_{\mathrm{tor}}\), lifts to a
surjection onto its normalization.

At a point of \(W_{\mathrm{tor}}\) with cone \(\eta\), the target cones
\(\sigma_i\) satisfy \(\eta^\circ\subset\sigma_i^\circ\).
All have the same minimal cusp, since a positive semidefinite
matrix in the relative interior has kernel equal to the common
kernel of the cone. We use a single marking of the cusp and a
common local trivialization of the torus torsor
\cite[(3.7.5) and Theorem~4.1.1]{LanComp}.
There is no additional identification by the linear cusp group at
the neat level \cite[after (3.7.5)]{LanComp}. Indeed, a linear
stabilizer permutes the primitive generators and therefore fixes
their positive definite sum on the minimal support. The integral
stabilizer of that sum is finite, hence trivial at neat level.
The map is diagonal on the base of the torsor and monomial on
the torus charts. The branch of the diagonal closure selected
by the point of \(W_{\mathrm{tor}}\) agrees with a branch of
the local toric diagonal closure over that base. Both contain
the image germ from \(W_{\mathrm{tor}}\), of full rank on the
dense interior, and both have dimension \(g(g+1)/2\).
Normalization separates the branches. In a torus chart with
cocharacter lattice \(L\), multiplication of characters and
saturation give the monoid
\begin{equation}\label{eq:siegel-common-fan}
 \operatorname{Sat}_{L^\vee}\!
 \left(\sum_i(\sigma_i^\vee\cap L^\vee)\right)
 =\left(\bigcap_i\sigma_i\right)^\vee\cap L^\vee .
\end{equation}
The equality follows by duality of rational polyhedral cones.
Every intersection cone occurs in these charts since the common
refinement covers its relative interior. The construction respects
face restrictions and changes of marking. Thus the intersection
fan gives the normalization of the diagonal closure, a projective
variety.

\proofstep{2}{Distinct boundary divisors after taking the quotient}
A barycentric subdivision distinguishes the rays of a cone by
the dimensions of the faces that produce them. To preserve
projectivity, we realize the successive star subdivisions as
normalized blowups.

In decreasing order of dimension, insert the ray through the sum
of the primitive generators of each face of dimension at least
two. At any stage no cone contains two distinct centers, since
all their common cofaces have already been subdivided. At the
principal level \(\ell\), the translation lattice is
\(\ell\Sym_k(\Z)\) in an adapted basis. A smaller cusp corresponds
to a saturated block sublattice, so primitive generators agree
under restriction. On a cone \(\sigma\) containing the primitive
vector \(v\) of the new ray, put
\begin{equation}\label{eq:siegel-star}
 \psi_v(x)=\max\{t\ge0:x-tv\in\sigma\},\qquad
 \mathcal J_\sigma=
 \big(\chi^m:m\in\sigma^\vee\cap L^\vee,\ m(v)\ge d_0\big).
\end{equation}
Off the stars we take the unit ideal.
For facet equations \(\ell_F\ge0\) of \(\sigma\), the function
\(\psi_v\) is the minimum of
\(\ell_F(x)/\ell_F(v)\) over the facets missing \(v\).
We extend the facet forms rationally from the span to the ambient
space. A common integer \(d_0>0\) makes the resulting linear pieces of
\(d_0\psi_v\) integral, by finiteness of the orbits. They occur among
the exponents of \(\mathcal J_\sigma\). Every exponent \(m\) of the
ideal satisfies \(m(x)\ge d_0\psi_v(x)\) by evaluation on
\(x-\psi_v(x)v\). The order function is therefore \(d_0\psi_v\).

The ideals agree on faces. To extend an exponent from a face we
may add a large multiple of an integral supporting form vanishing
precisely on that face. If the face misses \(v\), the restriction
is the unit ideal. Changes of trivialization of the torus torsor
multiply characters by units, and the centers are equivariant.
Thus the ideals glue and are algebraic on the projective variety
by \cite[Exp.~XII, Theorem~4.4]{SGA}. The normalized blowup has
the cones of linearity of \(\psi_v\), namely the star subdivision.
Repeating the construction gives a projective simplicial model
\(M_\ell\) with projective quotient \(M=M_\ell/G\). Denote the
quotient map by \(q:\,M_\ell\to M\).

The rays of a subdivided cone correspond to a chain of faces
of distinct dimensions. No two are equivalent under \(\Gamma(n)\).
For each \(G\)-orbit of boundary divisors on \(M_\ell\), let
\(E_\alpha\) be the rational divisor on \(M\) with coefficient
\(1/e_\alpha\) on the image, where \(e_\alpha\) is the ramification
index of the discrete valuations. For example,
\(X(3)\to X(1)\) has cusp index three although the stabilizer
in \(\operatorname{SL}_2(\Z/3)\) has order six, since \(-I\)
acts trivially.

Simpliciality makes the reduced sum of the divisors in each
orbit \(\Q\)-Cartier. The sum is the pullback of \(E_\alpha\).
Taking products of translates of local equations for a Cartier
multiple as in \eqref{eq:norm-equation} proves that \(E_\alpha\)
is \(\Q\)-Cartier on \(M\). The \(E_\alpha\) thus distinguish
all rays in a single cone.

\proofstep{3}{Monodromy in boundary coordinates}
We recover the branch logarithms from the pullback orders of
the \(E_\alpha\). In the coordinates of \eqref{eq:siegel-matrix},
use the full dual \(L^\vee=\Hom(L,\Z)\) of the translation
lattice. For a cone with ray index set \(I\), the primitive
generators \(A_\alpha\in L\), \(\alpha\in I\), are linearly
independent positive semidefinite symmetric matrices. Here
we identify the cocharacter lattice with the central lattice
and the torus embeddings with the cusp charts as in
\cite[Corollaries~3.6.10, 3.6.12, 3.7.2 and (3.7.5)]{LanComp}.

A log resolution of the graph closure of \(f\) in the product of a
projective compactification of \(B\) with \(M\), unchanged over \(B\),
gives \(X_0\) and \(h_0:\,X_0\to M\).
Write \(D_j\) for the boundary divisors of \(X_0\). Along a
connected stratum with local branches \(s_j=0\), \(j\in J\),
choose local equations \(q_\alpha\) for common Cartier multiples
\(dE_\alpha\), \(1\le\alpha\le r\). Then
\begin{equation}\label{eq:siegel-orders}
 \begin{aligned}
 h_0^*q_\alpha&=u_\alpha\prod_{j\in J}s_j^{d m_{\alpha j}},
 &m_{\alpha j}&=\ord_{D_j}(h_0^*E_\alpha),\\
 v_j&=(m_{\alpha j})_{\alpha=1}^r,
 &K_J&=\sum_{j\in J}\R_{\ge0}v_j\subseteq\R^r .
 \end{aligned}
\end{equation}
Each \(u_\alpha\) is a unit and \(m_{\alpha j}=0\) away from the
indices of the target cone.

To relate \(v_j\) to \(N_j\), pass back to neat level. On a
polydisk with \(s_j=z_j^{e_j}\) for sufficiently divisible
\(e_j\), the meridians act trivially on the \(\ell\)-torsion
of the given family. A compatible level-\(\ell\) marking off
the boundary gives a lift to \(M_\ell\). The chosen sheet in the
finite pullback of \(q\) extends across the boundary since its
reduced closure is finite and birational over the normal polydisk.

In the cusp chart the abelian and extension coordinates admit
local holomorphic lifts, so a meridian in \(z_j\) acts by a
central translation. For
\(\lambda\in L^\vee\) the character
\(\chi_\lambda(P)=\exp(2\pi i\langle\lambda,P\rangle)\) has order
\(\langle\lambda,A_\alpha\rangle\) along the ray \(A_\alpha\).
Its winding around \(z_j=0\) is the pairing of \(\lambda\) with
the translation of \(P\). In the convention where positive continuation
acts on the flag by \(T_j\), we obtain
\begin{equation}\label{eq:siegel-meridian}
 \begin{aligned}
 \ord_{z_j=0}\chi_\lambda(P)
     &=e_j\sum_{\alpha\in I}m_{\alpha j}\langle\lambda,A_\alpha\rangle,\\
 N_j=\frac{1}{e_j}\log T_j^{e_j}
     &\longleftrightarrow \sum_{\alpha\in I}m_{\alpha j}A_\alpha .
 \end{aligned}
\end{equation}
Linear independence of the \(A_\alpha\) identifies the relations
among the \(N_j\) with those among the \(v_j\). Thus \(K_J\)
realizes the combinatorial monodromy cone. An incidence of
strata with \(J'\subseteq J\) gives the inclusion
\(K_{J'}\subseteq K_J\) in \(\R^r\), whose image need not be
a face.

\proofstep{4}{Refinement of the target}
To make every \(K_{J'}\) a subcomplex of the subdivision of
\(K_J\), choose for each \(K_J\) rational hyperplanes cutting
out its span and extending its facet hyperplanes to \(\R^r\).
Write each integral normal in the resulting finite arrangement
as \(a=a^+-a^-\) with \(a^\pm\) nonnegative and of disjoint
supports. For \(b\in\Z_{\ge0}^r\) let
\(D(b)=d\sum_\alpha b_\alpha E_\alpha\). Define \(M'\) to be
the normalized blowup of \(M\) in the ideal
\begin{equation}\label{eq:siegel-ideal}
 \mathcal I=\prod_a\bigl(\OO_M(-D(a^+))+\OO_M(-D(a^-))\bigr).
\end{equation}
In the ray coordinates on each cone upstairs the factor indexed by
\(a\) in \eqref{eq:siegel-ideal} has monomial order
\(d\min\{\langle a^+,v\rangle,\langle a^-,v\rangle\}\) in direction \(v\).
All factors have concave orders, so a change of slope in one persists
in their sum. In a blowup chart the ratios of all generators to the
chosen monomial are regular exactly where its order is minimal.
Normalization saturates the monoid without changing the inequalities.
Thus the normalized blowup of \(\mathcal I\OO_{M_\ell}\) cuts the
old cones by the hyperplanes \(a^\perp\).
Before normalization the induced map of blowups is finite.
Indeed, the upstairs Rees algebra is generated over the
downstairs one by the finite extension in degree zero.
Consequently the normalized blowup \(M'_\ell\) upstairs is
the normalization of \(M'\) in \(\C(M_\ell)\). By normality
\(M'=M'_\ell/G\), so \(M'\) is projective and toroidal.
The hyperplanes make each \(K_J\) a union of cones and each
incident \(K_{J'}\) a subcomplex, as required by
\cite[Definition~4.4]{DT}.

\proofstep{5}{A smooth projective modification of the source}
The same ideal induces the required subdivision on the source.
For the full set \(\mathcal D\) of boundary indices of \(X_0\),
let \(V:\,\R^{\mathcal D}\to\R^r\) send the \(j\)-th basis
vector to \(v_j\). By \eqref{eq:siegel-orders}, the normalized
blowup of \(\mathcal I\OO_{X_0}\) cuts each source orthant by
the inverse images under \(V\) of the target walls. Summing
the orders of the factors in \eqref{eq:siegel-ideal} after
composition with \(V\) gives a concave support function on the
full orthant. Factors of linear order contribute no walls.

To obtain a smooth projective refinement, first take a
barycentric subdivision of the finite fan on the
whole source orthant. If a full-dimensional cone of largest
absolute determinant has determinant greater than one, the half-open
fundamental parallelepiped of its primitive generators contains a
nonzero lattice point. We subdivide at the primitive vector on
that ray. Its positive coefficients on the smallest face containing
the ray are strictly less than one. In every affected maximal cone
each new determinant is the old one multiplied by one of those
coefficients. Thus the pair consisting of the largest determinant
and the number of cones attaining the maximum decreases
lexicographically. The process terminates with a smooth fan.

At each step add to the preceding support function a sufficiently
small positive rational multiple of the relative concave function
in \eqref{eq:siegel-star}. The slopes remain distinct across
the finitely many old walls and become distinct across the new
ones. The resulting support function \(\psi\) is rational and
concave. After clearing denominators and adding a linear form,
we obtain, for a finite set of \(b\in\Z_{\ge0}^{\mathcal D}\),
\begin{equation}\label{eq:siegel-source}
 \psi(v)=\min_b\langle b,v\rangle,\qquad
 \mathcal J=\sum_b\OO_{X_0}\Bigl(-\sum_j b_jD_j\Bigr).
\end{equation}
In normal crossings coordinates, \(\mathcal J\) induces the
restriction of the fan to the relevant coordinate face. Its
normalized blowup \(X\) is therefore smooth with simple normal
crossings boundary, and \(\mathcal I\OO_X\) is invertible.

The resulting map \(X\to\operatorname{Bl}_{\mathcal I}M\) lifts to
\(h:\,X\to M'\) even for a nondominant \(f\). Indeed, in
\(X\times_{\operatorname{Bl}_{\mathcal I}M}M'\) the reduced closure of
the graph over \(B\) is finite and birational over the normal variety
\(X\). For a source cone \(\delta\) over the \(J\)-stratum,
\(V(\delta)\) lies in a cone of the new fan. The smallest such
cone \(\tau\) belongs to the subdivision of \(K_J\), and
\(V(\delta^\circ)\subseteq\tau^\circ\) even when
\(\dim V(\delta)<\dim\tau\). We have obtained \(h\) in (i)
and the first condition in \eqref{eq:assigned}.

\proofstep{6}{Identification of the target orbit}
For \(x\) in the stratum of \(\delta\), we identify the cone of
the orbit containing \(h(x)\). Use \eqref{eq:siegel-meridian}
to realize \(\tau\) in \(L_\R=L\otimes_\Z\R\) at its minimal
cusp. On a root chart of \(X\) with normal parameters \(z_j\)
the meridians act on \(P\) by translations \(A'_j\).
The finite-cover argument for \(h_0\) also lifts \(h\) to
\(M'_\ell\). The old target cone and
the minimal cone containing \(V(\delta)\) have the same minimal
cusp. In fact each old boundary equation vanishing at the image
has positive order on some branch through \(x\), by
\eqref{eq:siegel-orders} and \eqref{eq:units}. The sum of the
orders over those branches thus gives a vector in the relative
interior of the old cone, with the same kernel as an interior
vector of the new cone. The lifted target orbit also lies over
the old orbit, so we can use the same cusp marking throughout.

For the primitive generators \(w_j\) of \(\delta\),
\eqref{eq:siegel-meridian} and \eqref{eq:units} identify
\(A'_j\) with \(e_j V(w_j)\), where \(e_j\) is the root index.
An arc on the root chart with all vanishing parameters equal
to \(t\) has central valuation
\begin{equation}\label{eq:siegel-target-label}
 A'=\sum_j A'_j\in\tau^\circ,\qquad
 \ord_t\chi_\lambda(P)=\langle\lambda,A'\rangle.
\end{equation}
If the lifted target point lies on the orbit of \(\eta\), every
regular character in the \(\eta\)-chart has nonnegative order,
with order zero exactly for \(\lambda\in\eta^\perp\)
\cite[Lemma~6.1.2.6]{Lan}. Hence \(A'\in\eta^\circ\).
The relative interiors in the fan are disjoint, so \(\eta=\tau\).

\proofstep{7}{Boundary coordinates and the nilpotent orbit}
For the cone \(\tau\) just identified, the surviving characters
of \(P\) determine the central coordinate of the nilpotent
orbit. In a local marking, the untwisted coordinate and the
orbit data are
\begin{equation}\label{eq:siegel-orbit}
 P_0=P-\frac{1}{2\pi i}\sum_j(\log z_j)A'_j,
 \qquad
 \bigl(\Omega,\ U,\ P_0\bmod\operatorname{span}_\C\tau\bigr).
\end{equation}
Each torus character pulls back to a Laurent monomial times a
holomorphic unit. Taking local logarithms of the units for a
basis of characters extends \(P_0\) holomorphically. In the
genus-two example of Green, Griffiths and Kerr
\cite[pp.~286--287]{GGK}, the entries \(P_0,U,\Omega\) correspond
to \(x,y,z\). Translation along the orbit sets \(x=0\) and leaves
the elliptic period \(z\) and the extension parameter \(y\) unchanged.

In general the invertible characters on the orbit of \(\tau\)
have exponents in \(L^\vee\cap\tau^\perp\). A basis of that saturated sublattice
extends to a basis of \(L^\vee\). Thus for fixed lifts of
\(\Omega,U\), two representatives with the same character
values differ by an element of \(L+\operatorname{span}_\C\tau\).
Indeed, a translation in \(L\) removes the integral discrepancies
on the first basis vectors, leaving a difference annihilated by
\(\tau^\perp\). Changing the lifts of \(\Omega,U\) acts by the
transition law of the torus torsor.

To verify the orbit condition on all of \(\tau\), suppose first
that \(\tau\ne0\). Its primitive generators \(Q_i\) are positive
semidefinite with zero common kernel on the minimal support,
so \(\sum_i Q_i\) is positive definite there. For \(y_i\ge R\)
the Schur complement of \(\operatorname{Im}\Omega\) in the
imaginary part of the matrix translated by \(i\sum_i y_iQ_i\)
is bounded below by
\begin{equation}\label{eq:siegel-schur}
 \operatorname{Im}P_0
 -(\operatorname{Im}U)(\operatorname{Im}\Omega)^{-1}
                       (\operatorname{Im}U)^{\mathsf t}
 +R\sum_i Q_i .
\end{equation}
The middle term is absent for \(k=g\). The lower bound is
positive definite for large \(R\), and transversality in weight
one is automatic. For the zero cone the flag is an ordinary
Siegel period. Together with Step~5, the orbit condition proves
compatibility in the sense of \cite[Definition~4.10]{DT}.

At a point over the toroidal boundary some pullback boundary equation
vanishes. By \eqref{eq:siegel-meridian} at least one monodromy
logarithm is nonzero there. Over the interior all the logarithms
vanish and the commuting meridians generate a finite group. On a
root chart the period then extends into \(\mathfrak H_g\) and its
class descends to \(\Gamma_B\backslash\mathfrak H_g\). Conversely any
such extension gives an interior value of \(h\) after composition
with the projection
\(\Gamma_B\backslash\mathfrak H_g\to\mathcal A_g(n)\).
Hence \(X^\circ\) is the Griffiths extension locus.

\proofstep{8}{The Stein factor of the toroidal map}
We can now compare \(h\) and \(\pi\) on complete curves,
allowing for the different groups of changes of marking. For a
complete irreducible curve \(C\subset X\), choose a connected
disk on its normalization over the general stratum and fix local
markings. If \(h(C)\) is a boundary point, then
the marked tuples in \eqref{eq:siegel-orbit} on a lift of the
disk have countable image. Indeed, the point has only finitely
many lifts to \(M'_\ell\), and the representatives of each lift
differ by arithmetic changes of marking and lattice translations
of \(P_0\). Continuity forces the tuples to be constant. Hence
the disk lies in one connected limiting fiber of \(\pi\)
\cite[Definition~5.8]{DT}.

Conversely, if \(\pi(C)\) is a point, the marked orbits on the
disk agree up to tubular monodromy, which acts through
\(\Gamma(n)\). They give a single point of \(M'\). For the
zero cone the same argument applies to the pure Siegel flag.
In both directions the identity theorem extends constancy
from the disk to the entire curve.

Finiteness of \(Z\to h(X)\) shows that \(h_{\mathrm{St}}\) and
\(\pi\) contract the same integral curves. Lemma~\ref{lem:same-curves}
gives the required algebraic isomorphism
\begin{equation}\label{eq:siegel-identification}
 \mu:\,T\xrightarrow{\;\sim\;} Z,\qquad h_{\mathrm{St}}=\mu\pi .
\end{equation}
In particular \(T\) is projective, since \(Z\) is finite over
the projective image \(h(X)\).

\proofstep{9}{The open Stein factor}
Over \(X^\circ\) the map to \(\mathcal A_g(n)\) is proper by base
change. Its lift to \(\Gamma_B\backslash\mathfrak H_g\) is proper
as well, by the closed graph factorization over \(\mathcal A_g(n)\).
The map between the quotients has discrete fibers by proper
discontinuity. Thus the lift is constant on every connected
component of a fiber of \(h|_{X^\circ}\). The two maps have
the same connected fiber components, so restriction of
\eqref{eq:siegel-stein} recovers \(Y'\).

If \(f\) is proper onto its locally closed image, choose an
open \(O\subset\mathcal A_g(n)\) in which \(f(B)\) is closed.
Then \(B\) is proper over \(O\), so the open immersion
\(B\to h^{-1}(O)\) has closed image by separatedness.
Density gives \(B=h^{-1}(O)\), and \eqref{eq:siegel-stein}
restricts to the Stein factorization of \(f\).

\proofstep{10}{The Stein factor after Satake projection}
At a cusp, the Satake projection
\(a:\,M'\to\mathcal A_g(n)^{\mathrm{Sat}}\) retains the
abelian coordinate \(\Omega\) and the cusp label
\cite[Theorem~7.2.4.1(3)--(5) and Corollary~7.2.5.2]{Lan},
\cite[Theorem~5.1.1]{LanComp}. The projections from the translated
compactifications agree on the diagonal, hence on its closure,
and pass to the finite quotient after refinement.

We compare \(ah\) with \(\beta\pi\) on an integral curve in
\(X\). Using \eqref{eq:finite} and general hyperplane sections,
choose a complete curve on \(X_1\) dominating the given curve.
The determinant identity on the right of \eqref{v-graded-degrees}
applies on its normalization since the calculation uses only
unipotent monodromy. In weight one the graded pieces of weights
zero and two are sums of Tate structures. By
\eqref{eq:covered-line} and the degree argument following
\eqref{v-graded-degrees}, \(\beta\pi\) contracts the curve
precisely when the marked weight-one period \(\Omega\) is locally
constant on its general stratum. The same condition characterizes
contraction by \(ah\), since the cusp label is locally constant
there and the changes of marking are countable.
The Stein map of \(ah\) contracts the same curves as \(ah\),
and \((\beta\pi)_*\OO_X=\OO_S\) by \eqref{eq:to-image-line}.
Lemma~\ref{lem:same-curves} identifies \(S\) with the Stein
factor of \(ah\) and the induced map \(Z\to S\) with
\(\beta\circ\mu^{-1}\).
\end{proof}

We can now compare the full orbit \eqref{eq:siegel-orbit} with
the reduced limit \eqref{eq:face-limit} in a fixed marking.
For a nonzero cone \(\tau\) at the cusp, put \(W=W_\tau\)
and write \(q_W:\,W_{1,\C}\to\Gr^W_1 H_\C\) for the quotient
map. The only possible bidegrees of the split limit are
\((0,0),(1,0),(0,1),(1,1)\). By \eqref{eq:face-split},
\begin{equation}\label{eq:siegel-reduced}
 \widehat F_\tau^{\,1}=I_\tau^{0,0}\oplus I_\tau^{1,0}
     =q_W^{-1}\!\left(F^1\Gr^W_1 H_\C\right).
\end{equation}
Here \(I_\tau^{0,0}=W_{0,\C}\) and \(q_W\) maps \(I_\tau^{1,0}\)
isomorphically onto \(F^1\Gr^W_1 H_\C\). For fixed \(W\) the
abelian period \(\Omega\) therefore determines the reduced limit
\cite[p.~260]{GGK}. The full orbit retains \(U\) as well.
For fixed lifts of \((\Omega,U)\), the surviving characters
of \(P_0\) have rank \(k(k+1)/2-\dim\tau\).
In torus rank one, only the extension class remains over a
fixed abelian period. For Jacobians we can compute the class
on the normalization of the curve.

\subsection{The comparison on the one-node Torelli boundary}

For curves of genus \(g\ge2\) we work with the weight-one variation
on the moduli stack of smooth curves or on a fine level cover.
On coarse moduli spaces the Torelli map extends to the second
Voronoi compactification (see \cite[\S1.1]{CVTorelli} and the
references therein).
Together with the Satake projection the extension gives
\begin{equation}\label{eq:torelli-compactifications}
 \overline{\mathcal M}_g
 \xrightarrow{\ \overline j_g^{\,\mathrm{Vor}}\ }
 \overline{\mathcal A}_g^{\,\mathrm{Vor}}
 \xrightarrow{\ b_g\ }
 \overline{\mathcal A}_g^{\,\mathrm{Sat}} .
\end{equation}
For a stable curve with one node, the cone is either zero or
the unique rank-one ray at the cusp. In the irreducible case
write \(C_0=C/(p\sim q)\), where \(C\) is the normalization of
genus \(h=g-1\). Orient the node from \(q\) to \(p\).
Choose a symplectic marking of \(C\), with period matrix
\(\Omega_C\) and normalized holomorphic differentials \(\omega_j\).
Set
\begin{equation}\label{eq:node-parameter}
 z_{q,p}=\left(\int_q^p\omega_j\right)_{j=1}^h,\qquad
 \Lambda_C=\Z^h+\Omega_C\Z^h,\qquad J(C)=\C^h/\Lambda_C .
\end{equation}
The choice of path affects \(z_{q,p}\) by a period in \(\Lambda_C\).

\Needspace{11\baselineskip}
\begin{proposition}[One-node limits of Jacobians]\label{prop:torelli-one-node}
Let \(C_0\) be a stable curve of genus \(g\ge2\) with exactly one
node. Then the maps in \eqref{eq:torelli-compactifications} have
the following values.
\begin{enumerate}
\item If the node separates smooth components \(C_1,C_2\), then both
compactifications give \(J(C_1)\times J(C_2)\) with the product
principal polarization.
\item If \(C_0\) is irreducible, identify the abelian part with
\(J(C)\) and use the orientation of \eqref{eq:node-parameter}.
The limiting vector of crossing periods is \(z_{q,p}\) for the
chosen path. The generalized Jacobian has extension class
\(z_{q,p}\bmod\Lambda_C=[p-q]\).
\item In the irreducible case, forgetting the orientation gives
\(\{\pm[p-q]\}\). The coarse Voronoi point further identifies
classes under polarized automorphisms of \(J(C)\).
The Satake projection retains only \(J(C)\in\mathcal A_h\).
\end{enumerate}
\end{proposition}

\begin{proof}
For a nonseparating node we compute the extension class both
by gluing line bundles and by taking the limit of the period
matrix. The orientation from \(q\) to \(p\) fixes the sign in
both calculations.

\proofstep{1}{The separating node}
At a separating node the vanishing cycle is homologous to zero,
so the Picard--Lefschetz formula gives trivial monodromy. For fixed
degree-zero line bundles on the two components, their independent
scalar automorphisms identify all gluings at the node. The symplectic
lattice splits as the orthogonal sum of the two homology lattices.
Each normalized differential supported on one component in the
limit vanishes on the other \cite[\S5.1.1]{HuNorton}. Hence the
limiting period matrix is block diagonal with the product
principal polarization. The limit lies in the interior of
Siegel moduli, where the two compactifications agree.

\proofstep{2}{The torus extension for a nonseparating node}
For a line bundle \(M\in J(C)\), a gluing from \(q\) to \(p\)
is a nonzero element of \(M_p\otimes M_q^{-1}\). A scalar
automorphism acts on both fibers by the same scalar and leaves
the gluing unchanged. For a Poincar\'e bundle
\(\mathcal P\) on \(C\times J(C)\) we denote its restriction at
\(r\in C\) by \(\mathcal P_r\).
The generalized Jacobian \(J(C_0)=\Pic^0(C_0)\) is
therefore the complement of the zero section in
\(\mathcal P_p\otimes\mathcal P_q^{-1}\).
Under pullback by the Abel map \(a(r)=[r-r_0]\) for \(r_0\in C\),
the two restrictions of the Poincar\'e bundle have ratio
\(\OO_C(p-q)\), since the diagonal in \(C\times C\) cuts the two
fibers at \(p\) and \(q\). With the convention
of taking the terminal branch minus the initial branch
\cite[\S\S3.0 and 3.1.1]{CVTorelli}, the extension and its
classifying homomorphism are
\begin{equation}\label{eq:torelli-extension}
 \begin{gathered}
  1\longrightarrow\mathbb G_m\longrightarrow J(C_0)
        \longrightarrow J(C)\longrightarrow 1,\\
  c_{C_0}:\,X^*(\mathbb G_m)=\Z\longrightarrow\Pic^0 J(C)
    \xrightarrow{\ a^*\ }J(C),\\
  1\longmapsto[\mathcal P_p\otimes\mathcal P_q^{-1}]
    \longmapsto[p-q].
 \end{gathered}
\end{equation}
Under inversion of the torus coordinate the class changes sign
\cite[\S4]{GHSmall}.

\proofstep{3}{The same class from the crossing periods}
In a plumbing \(xy=t\) we choose the vanishing cycle as \(A_1\)
and the dual cycle \(B_1\) with path on the normalization from
\(q\) to \(p\). With the \(A\)-periods normalized to the identity,
the period matrix on a branch of \(\log t\) has the form
\begin{equation}\label{eq:torelli-period}
 \Omega(t)=
 \begin{pmatrix}
 (2\pi i)^{-1}\log t+c(t)&z(t)^{\mathsf t}\\
 z(t)&\Omega_C+O(t)
 \end{pmatrix},\qquad
 z(0)=z_{q,p}.
\end{equation}
Here \(z_{q,p}\) is the vector in \eqref{eq:node-parameter}.
Positive monodromy adds one to the first diagonal entry. After
subtraction of the logarithmic term, the remainder extends
holomorphically by the nilpotent orbit theorem. The constant
terms of the crossing periods follow from
\cite[\S\S4.2 and 5.1.2]{HuNorton} after division of the
differentials there by \(2\pi i\) to give unit \(A\)-periods.

Under \(t=s^e u(s)\) with \(e>0\) and \(u(0)\ne0\), the monodromy
logarithm becomes \(eN\) and \(c(0)\) changes by
\((2\pi i)^{-1}\log u(0)\). The quotient in \eqref{eq:siegel-orbit}
removes the entire first diagonal constant. Changing the path
from \(q\) to \(p\) shifts \(z(0)\) by a period in \(\Lambda_C\),
giving precisely the class \([p-q]\) of \eqref{eq:torelli-extension}.
The full lattice enters through the choice of path. The tube
group of a given family may be smaller. For example, on a single
plumbing disk the meridian acts only on the first diagonal entry.

\proofstep{4}{The two boundary values}
The two lowest weights already determine the extension. For the
integral filtration induced by the rational weight filtration on
the limiting cohomology \(H\), we have
\begin{equation}\label{eq:torelli-weights}
 0\longrightarrow\Z(0)\longrightarrow W_1H=\ker N
   \longrightarrow H^1(C,\Z)\longrightarrow0,\qquad
 H/W_1H\simeq\Z(-1).
\end{equation}
The vanishing cycle gives the rank-one Picard--Lefschetz
transvection. Collapsing the cycle identifies its annihilator in
cohomology with \(H^1(C_0,\Z)\). In \eqref{eq:torelli-period},
the differentials from \(C\) have zero period on \(A_1\) and
periods \(z_j(0)\) on \(B_1\). The latter are the coordinates
of their Hodge lifts in \(W_1H\) relative to the splitting of
the lattices in \eqref{eq:torelli-weights} determined by the
chosen cycles.

Changing the integral splitting adds periods of \(C\), so
\(W_1H\) with its two graded pieces marked determines the
extension. Reversing the orientation inverts the torus and
negates the class by Step~2. Forgetting the identification of
the abelian part allows its polarized automorphisms to act on
the Voronoi parameter. The Satake projection retains only the
polarized weight-one graded piece \(J(C)\).
\end{proof}

For fixed \(C\) and a fixed marking at the cusp, the reduced
limit in \eqref{eq:siegel-reduced} is independent of \(p,q\).
If \(C\) is nonhyperelliptic, the class \(\{\pm[p-q]\}\)
determines the gluing even to first order.
The identification of the abelian part with \(J(C)\) matters
here, since further automorphisms can act on the coarse
Voronoi boundary.

\Needspace{13\baselineskip}
\begin{proposition}[The difference map]\label{prop:torelli-difference}
Let \(C\) be a smooth projective nonhyperelliptic curve of genus
\(h\ge3\), and let \(\Delta=\{2p:p\in C\}\subset\Sym^2 C\).
Set \(g=h+1\) and identify the abelian part of each nodal Jacobian
with \(J(C)\) as in Proposition~\ref{prop:torelli-one-node}.
Then the following hold.
\begin{enumerate}
\item The full nilpotent orbit induces a closed immersion
\begin{equation}\label{eq:torelli-difference}
 \Sym^2 C\setminus\Delta
 \longrightarrow (J(C)\setminus\{0\})/\{\pm1\},
 \qquad \{p,q\}\longmapsto\{\pm[p-q]\}.
\end{equation}
\item After forgetting the identification, the corresponding
Voronoi boundary points all map to \(J(C)\in\mathcal A_h\) under
the Satake projection \(b_g\) in \eqref{eq:torelli-compactifications}.
\end{enumerate}
\end{proposition}

\begin{proof}
Consider the ordered difference map
\(\delta:\,C\times C\to J(C)\), \(\delta(p,q)=[p-q]\).
By Abel's theorem \cite[Chapter~2]{GH}, the equality
\(\delta(p,q)=\delta(p',q')\) implies \(p+q'\sim p'+q\).
Two distinct linearly equivalent effective
divisors of degree two would yield a pencil of degree at most
two after removal of the fixed part, impossible on \(C\).
Thus \(p+q'=p'+q\), forcing \((p,q)=(p',q')\) off the diagonal.
The same argument applied to \(2p\sim2q\) excludes nonzero
two-torsion from the image.

By translation the differential of \(\delta\) takes values in
\(T_0J(C)=H^0(C,K_C)^\vee\). For \(v\in T_pC\) and \(w\in T_qC\),
\begin{equation}\label{eq:torelli-evaluation}
 d\delta_{(p,q)}(v,w)(\omega)=\omega_p(v)-\omega_q(w),
 \qquad \omega\in H^0(C,K_C).
\end{equation}
The canonical embedding separates \(p\) and \(q\) off the diagonal,
so the two evaluation lines in \eqref{eq:torelli-evaluation} are
distinct and the differential is injective.

Over \(J(C)\setminus\{0\}\) the source of \(\delta\) is the
complement of the diagonal. The restricted map is proper by
base change and quasi-finite, hence finite. Each nonempty
closed fiber consists of one point with zero tangent space
and is reduced by Nakayama's lemma. Thus the map of finite
modules \(\OO\to\delta_*\OO\) is surjective on every closed
fiber. Nakayama's lemma applied to the cokernel gives
surjectivity, so the restriction is a closed immersion.

The involution exchanging \(p,q\) acts by negation on the target.
On the inverse image of any affine open of the finite quotient the
closed immersion gives a surjection of coordinate rings. Averaging
over the involution preserves surjectivity on invariant rings,
proving \eqref{eq:torelli-difference}. The Satake assertion follows
from Proposition~\ref{prop:torelli-one-node}.
\end{proof}

For an elliptic normalization \(E\) the same calculation gives
a useful distinction between the gluing parameter and the
isomorphism class of the nodal curve. Fix a double cover
\(E\to\PP^1\), write \(E\) as \(Y^2=P(x)\) for a squarefree
quartic \(P\), and choose a branch point as origin. The covering
involution is negation. Gluing \(p\notin E[2]\) to \(-p\)
gives an irreducible stable curve of genus two. In a coordinate
with \(a=x(p)\) finite, a smoothing is
\begin{equation}\label{eq:torelli-smoothing}
 y^2=\big((x-a)^2-s\big)P(x),\qquad
 (x-a-v)(x-a+v)=s,\quad v=y/\sqrt{P(x)}
\end{equation}
near the node, since \(P(a)\ne0\). We can always choose the
coordinate so that \(a\) and all branch values are finite.
At \(s=0\) the normalization has coordinate \(Y=y/(x-a)\).
For the gluing from \(-p\) to \(p\) in
\eqref{eq:torelli-smoothing}, the class in
\eqref{eq:torelli-extension} is \(2p\). Thus the parameter map
extends to the complete curve as
\begin{equation}\label{eq:torelli-elliptic}
 E\xrightarrow{[2]}E,\qquad
 \deg\big([2]^*\OO_E(0)\big)=4.
\end{equation}
After quotienting by the involution we obtain a degree-four
self-map of the Kummer line \(E/\{\pm1\}\). The degree in
\eqref{eq:torelli-elliptic} counts parameters on the fixed
normalization. Translation by \(r\in E[2]\) takes \((p,-p)\)
to \((p+r,-(p+r))\), so the four parameters over a general value
give isomorphic nodal curves. The Satake value is always \(J(E)\).

\subsection{Prescribed subdivisions at a triple modular cusp}

Passage to the nilpotent orbit in \eqref{eq:torelli-period}
removes the only logarithmic coordinate. For three degenerating
elliptic factors, a character of the three local parameters
survives precisely when its exponent annihilates the assigned
cone. These characters determine the completion for any
prescribed subdivision at one triple cusp.

On the connected modular curve \(M=Y(3)\) with fixed Weil pairing,
\(\HH\) denotes the integral weight-one variation of the universal
elliptic curve. The image of \(\Gamma(3)\) in
\(\mathrm{PSL}_2(\Z)\) is torsion-free of index twelve. The four cusps
are indexed by the nonzero vectors of \((\Z/3)^2\) modulo sign.
Each has width three, and the genus formula gives
\(\overline M=X(3)\simeq\PP^1\). On \(B=M^3\) we consider the ordered
tensor product
\begin{equation}\label{eq:tensor}
 \VV=\operatorname{pr}_1^*\HH\otimes
            \operatorname{pr}_2^*\HH\otimes
            \operatorname{pr}_3^*\HH,\qquad
 \widehat B=\overline M^3.
\end{equation}
The Hodge numbers are \((1,3,3,1)\) and the monodromy group is the
image of \(\Gamma(3)^3\) in the tensor representation.

Fix a triple cusp \(p\) of \(\widehat B\). In each factor
choose a coordinate taking the corresponding cusp to zero and
one other cusp to infinity. The cone at \(p\) in the complete
orthant fan of \((\PP^1)^3\) is \(\sigma=\R_{\geq 0}^3\).
Replace \(\sigma\) by a finite rational subdivision \(\Sigma\)
leaving every proper face unsubdivided. The resulting normal
toric variety comes with a proper birational morphism
\begin{equation}\label{eq:toric-map}
 f_\Sigma:\,T_\Sigma\longrightarrow\widehat B
\end{equation}
which is an isomorphism away from \(p\). We keep the original monodromy
cones at all other crossings.

\Needspace{12\baselineskip}
\begin{theorem}[A prescribed subdivision at a triple cusp]\label{thm:prescribed}
Let \(\VV\) be the tensor variation \eqref{eq:tensor} on \(B=M^3\).
Fix a triple cusp \(p\) and a finite rational fan subdivision
\(\Sigma\) of \(\sigma=\R_{\ge0}^3\) leaving every proper face
unsubdivided. Keep the monodromy cones unchanged at the other
crossings. Then the following hold.
\begin{enumerate}
\item The open Stein factor in \eqref{eq:open} is \(B\), and
\(B^{\BB}\simeq\widehat B=\overline M^3\).
\item The Deng--Tsimerman completion for \(\Sigma\) is \(T_\Sigma\).
Under these identifications, \(\beta\) in \eqref{eq:comparison}
is the toric morphism \(f_\Sigma\) in \eqref{eq:toric-map}.
\item The variety \(T_\Sigma\) is projective if and only if
\(\sigma\) admits a rational convex homogeneous piecewise linear
function whose maximal domains of linearity are the maximal cones
of \(\Sigma\).
\end{enumerate}
\end{theorem}

\begin{proof}
On a common smooth projective refinement, equality of marked
orbits up to the cusp stabilizer can be tested by the values of
toric characters. To compare connected fibers we must also
account for the possibly smaller monodromy group of a punctured
tube. Once the two quotients are identified, projectivity reduces
to the existence of a convex support function.

\proofstep{1}{The open image and its monodromy cones}
In a flat marking, the top Hodge line is the Segre image of the three
elliptic lines. Contraction against covectors in the other two factors
recovers each line. Thus the marked period map embeds the product of
three upper half-planes in the period domain. If a sequence of flags
in the image converges in the domain, compactness of \((\PP^1)^3\)
gives a subsequence on which the three lines converge. On a
decomposable generator of the top line the Hermitian pairing is, up
to sign, the product of the three elliptic pairings. A real
limiting line would make the product zero, contrary to the
Hodge--Riemann relations. All three limits lie in the upper
half-planes, proving closedness of the marked image. Since the
monodromy group preserves the ordered factors and
acts freely by the level-three condition, the embedding descends in
local covering charts to a closed embedding on the quotient. Thus
the open Stein factor is \(B\).

At a crossing of \(s\) cusp divisors, the logarithms
\(N_1,\ldots,N_s\) act in different factors. On a pure tensor with
each degenerating entry outside the corresponding invariant line,
the \(s\) images are linearly independent. Thus \(e_j\mapsto N_j\)
identifies the source orthant with the monodromy cone in the
lattice generated by the \(N_j\). The agreement on proper
faces makes the assigned fans a combinatorial monodromy complex
\cite[Definition~4.4]{DT}.

\proofstep{2}{A common smooth projective model}
Even when \(T_\Sigma\) is nonprojective, the complete fan admits
a smooth projective refinement \(u:\,U\to T_\Sigma\). Indeed,
the hyperplanes spanned by its facets cut out a finer fan. The
sum of the absolute values of primitive integral defining forms
is the support function of the Minkowski sum of the corresponding
symmetric segments in the dual lattice space. Its maximal domains
of linearity are the chambers of the arrangement. Thus the finer
fan is the normal fan of a lattice polytope and is projective
\cite{CLS}. The star subdivisions of \eqref{eq:siegel-star} and
the determinant reduction preceding \eqref{eq:siegel-source}
give a smooth projective refinement.

Over \(B\) the morphism \(u\) is an isomorphism. Two cusps in each
factor lie in the original torus. At a point of \(U\) on \(d\) toric
divisors with normal parameters \(r_1,\ldots,r_d\), each such
additional cusp through the point has equation
\(t_j=a_j\) for an original torus coordinate \(t_j\) and
\(a_j\in\C^*\). The refined cone lies in the coordinate subspace
complementary to all the corresponding axes. Projection onto those
axes splits on the lattice, so the \(t_j\) form part of a character
basis on the orbit. For the set \(J\) of additional cusps through
the point, the reduced boundary has equation
\begin{equation}\label{eq:boundary}
 r_1\cdots r_d\prod_{j\in J}(t_j-a_j)=0.
\end{equation}
In particular the boundary has simple normal crossings, and the
modification in \eqref{eq:boundary} is locally a product with the
unchanged coordinates \(t_j-a_j\).

\proofstep{3}{The orbit label in Fourier coordinates}
In the \(s\) degenerating factors we take Fourier coordinates
\(q_j=e^{2\pi i z_j}\). In a cusp basis \(\xi_j,\eta_j\), the elliptic
line is generated by \(\eta_j+3z_j\xi_j\), with \(N_j\eta_j=3\xi_j\)
and \(N_j\xi_j=0\). For the remaining elliptic periods \(y\), we
denote by \(F_0(y)\) the tensor filtration obtained using
\(\C\eta_j\) at every cusp. The lifted filtration is exactly
\begin{equation}\label{eq:orbit}
 F(z,y)=\exp N(z)F_0(y),\qquad
 N(z)=\sum_{j=1}^s z_jN_j .
\end{equation}
In each degenerating factor the line \(\C\eta_j\) is transverse
to the invariant line \(\C\xi_j\). The exponential acts by
translation on the affine chart of transverse lines, as in the
upper half-plane example in \cite[pp.~273--274]{GGK}.

For a refined cone \(\delta\), let \(\tau\) be the unique assigned
cone with \(\delta^\circ\subseteq\tau^\circ\).
Locally on \(U\), with \(r_\alpha\) now ranging over all boundary
parameters of \eqref{eq:boundary}, we have
\begin{equation}\label{eq:cusp-monomials}
 q_j=g_j\prod_\alpha r_\alpha^{a_{\alpha j}},\qquad
 a_\alpha=(a_{\alpha 1},\ldots,a_{\alpha s})\in\tau,\qquad
 v_j=\frac{\log g_j}{2\pi i},
\end{equation}
where the \(g_j\) are units. The rows \(a_\alpha\) generate the
refined cone in the original orthant. By \eqref{eq:orbit} and
\eqref{eq:cusp-monomials}, removal of the logarithms of the
\(r_\alpha\) gives the orbit label
\begin{equation}\label{eq:label}
 \bigl(\tau,\ \exp N(\tau_\C)\exp N(v)F_0(y)\bigr),
 \qquad \tau_\C=\operatorname{span}_\C\tau .
\end{equation}
Each \(q_j\) vanishes at the point, so every column of
\((a_{\alpha j})\) has a positive entry. For each \(j\) at
least one ray of \(\tau\) therefore has positive \(j\)-th
coordinate. Since all coordinates are nonnegative, taking the
imaginary parts of all ray coefficients sufficiently large
moves every elliptic period into the upper half-plane. Each
logarithm lowers the tensor filtration by at most one, so
\eqref{eq:label} is a nilpotent orbit for the whole assigned
cone as required by \cite[Definition~4.10]{DT}.

\proofstep{4}{Recovery of the toric characters}
Work on disks where the nondegenerating periods inject into their
modular curves. For fixed \(\tau\), two labels in \eqref{eq:label}
agree modulo the product cusp stabilizer exactly when
\begin{equation}\label{eq:equality}
 y=y',\qquad v-v'\in\tau_\C+\Z^s .
\end{equation}
Indeed, the top line recovers all the elliptic lines. Translations
act freely on the transverse cusp lines, and the cusp stabilizer
in \(\Gamma(3)\) translates \(z_j\) by integers. Conversely, the
two conditions in \eqref{eq:equality} identify the entire orbit
by \eqref{eq:orbit}. To see that the monodromy cannot identify
distinct cusp classes, take the partial trace of an interior
logarithm over the two complementary factors. In each degenerating
factor the result is a nonzero multiple of the elliptic logarithm
and hence determines its invariant line.

For \(m\in(\Z^s)^\vee\cap\tau^\perp\), the exponents of all
\(r_\alpha\) cancel in \eqref{eq:cusp-monomials}, so
\begin{equation}\label{eq:cusp-characters}
 q^m=g^m=\exp(2\pi i\langle m,v\rangle).
\end{equation}
If \(x_j\) is the original algebraic parameter at the cusp, then
\(q_j=x_j b_j(x_j)\) with \(b_j(0)\ne0\). Hence on the stratum
over the crossing, \eqref{eq:cusp-characters} differs from the
toric character \(x^m\) by the constant
\(\prod_j b_j(0)^{m_j}\), even for negative exponents.
As \(m\) ranges over the annihilator of \(\tau\), the characters
separate the points of the toric orbit
\(\C^s/(\tau_\C+\Z^s)\) in logarithmic coordinates. Thus
\eqref{eq:equality} also tests equality of the images under \(u\).

\proofstep{5}{Identification of the completion}
The tube monodromy in Definition~\ref{def:limiting-fiber} can
be smaller than the cusp stabilizer used in Step~4. To compare
connected fibers, fix a complete irreducible curve in \(U\) and
choose a disk on its normalization over the general stratum.
Fix a marking and local branches of the logarithms. If \(u\)
contracts the curve, then \(y\) is constant and the class of
\(v\) in \(\C^s/\tau_\C\) lies in a translate of the image of
\(\Z^s\). Continuity on the disk forces constancy even before
passing to the tube quotient. The disk therefore lies in a
connected limiting fiber \cite[Definition~5.8]{DT}.

Conversely, if \(\pi:\,U\to T\) contracts the curve, the marked
labels on the disk lie in one orbit of the countable tube group.
The recovered periods and torus characters have countable image,
hence are constant, so \(u\) contracts the disk. In the interior
the same equivalence follows from the marked embedding. In both
directions the identity theorem extends constancy to the curve.

The proper birational morphism \(u\) has normal target, so
\(u_*\OO_U=\OO_{T_\Sigma}\). By \eqref{eq:stein} and
Lemma~\ref{lem:same-curves} we obtain an isomorphism
\(T\simeq T_\Sigma\) identifying \(\pi\) with \(u\).

\proofstep{6}{Identification of the comparison morphism}
To identify the target of \(\beta\), we compute the extended
Griffiths line on \(\widehat B\). Let \(\lambda\) be the extended
elliptic Hodge line on \(\overline M\). The discriminant section
of \(\lambda^{12}\) has order three at each cusp by the
width-three Fourier coordinate and has no zero on \(M\). Thus
\(12\deg\lambda=4\cdot3\), so \(\deg\lambda=1\).

In each elliptic factor the graded lines are \(\lambda\)
and \(\lambda^{-1}\). For every choice of Hodge degrees in the
other two factors, a pair of tensor summands in consecutive
degrees contributes one copy of \(\lambda\) to the Griffiths
line \eqref{eq:line}. The four choices and compatibility of
canonical extensions under unipotent monodromy give
\begin{equation}\label{eq:cusp-polarization}
 \overline L(\VV)
   \simeq \lambda^4\boxtimes\lambda^4\boxtimes\lambda^4
   \quad\text{on }\widehat B .
\end{equation}
By \cite[Theorem~5.2(3)--(4)]{BFMT}, the extension
\(\widehat B\to B^{\BB}\) pulls an ample line bundle back to a
positive power of \eqref{eq:cusp-polarization}. Ampleness of
the pullback implies finiteness. The map is the identity on
\(B\), and the target is normal by \eqref{eq:normal-mg}, so
\(\widehat B\simeq B^{\BB}\). Under the identification in Step~5,
\(\beta=f_\Sigma\) by agreement on \(B\).

\proofstep{7}{The projectivity criterion}
Suppose \(T_\Sigma\) is projective. A trivialization of a very
ample line bundle on the dense torus represents the bundle by
an invariant Cartier divisor. Its sections decompose into torus
characters \(\chi^m\). At the fixed point of a maximal cone
\(\delta\in\Sigma\), some \(\chi^{m_\delta}\) is nonzero.
The ratio of any character section to \(\chi^{m_\delta}\)
is regular there. Hence
\begin{equation}\label{eq:toric-slopes}
 \langle m-m_\delta,x\rangle\ge0\qquad(x\in\delta).
\end{equation}
Indeed the ratio has nonnegative order on every invariant divisor
through the fixed point. Since \(\delta\) spans the ambient space,
two nonvanishing characters there must have the same exponent.
Distinct fixed points have different \(m_\delta\), since the
sections separate points. Consequently
\(\max_m\langle-m,x\rangle\) is convex with the required domains
of linearity on \(\sigma\).

Conversely, subtract from the given rational convex function
the linear form with the same values on the axes. The difference
vanishes on every proper face since the faces are unsubdivided.
Changing sign and clearing denominators gives a nonnegative
concave function on \(\sigma\), the minimum of finitely many
integral linear forms. Each form is nonnegative on \(\sigma\).
The corresponding monomials generate an ideal on the affine
chart at \(p\). On each proper face some form vanishes
identically, so the ideal is the unit ideal off \(p\) and
extends by the unit ideal to \(\widehat B\). As in
\eqref{eq:siegel-ideal}, the normalized blowup has fan \(\Sigma\)
over the chart. The blowup is projective and normalization is
finite, so \(T_\Sigma\) is projective.
\end{proof}

At the triple cusp both alternatives in
Corollary~\ref{cor:face-orbits} occur. For a coordinate face
\(\sigma_I=\sum_{j\in I}\R_{\ge0}N_j\), with
\(\varnothing\ne I\subseteq\{1,2,3\}\) and \(c_j>0\), we have
\begin{equation}\label{eq:cusp-determinant}
 p_{\sigma_I}\!\left(\sum_{j\in I}c_jN_j\right)
       =C_I\prod_{j\in I}c_j^4,\qquad
 D_{\sigma_I}=4|I|,\qquad C_I>0 .
\end{equation}
Indeed, on the \(j\)-th factor the raising operator satisfies
\(N_j^+\xi_j=\eta_j/3\) and \(N_j^+\eta_j=0\). The triples
commute, so for \(A=\sum_{j\in I}c_jN_j\) their rescalings
give \(e_A=\sum_{j\in I}c_j^{-1}N_j^+\) with grading independent
of \(c\). On the tensor product, \(N_j^+N_j\) is a projection
of rank four. For \(j\ne k\), \(N_j^+N_k\) has trace zero.
Thus \eqref{h-grad} gives
\(\partial_{c_j}\log p_{\sigma_I}=4/c_j\) for \(j\in I\).

On a maximal chain of nonzero coordinate faces the degrees
are \(4,8,12\), so the real orbit changes at each step.
For every cone \(\tau\) lying over \(p\), however,
\(\tau^\circ\subseteq\sigma^\circ\). Hence \(W_\tau=W_\sigma\)
and \(D_\tau=12\). Along a chain of such cones in a subdivision
the real orbit stays fixed for a common translate \(F_R\).

To compare two subdivisions with the same rays, adjoin to
the coordinate rays the three rays generated by
\begin{equation}\label{eq:rays}
 w=e_1+e_2+e_3,\qquad v_i=w+e_i\quad(1\leq i\leq3).
\end{equation}
Here \(e_1,e_2,e_3\) are the standard basis vectors. In the
section \(x_1+x_2+x_3=1\), the points \(\bar v_i=v_i/4\)
form an inner triangle. The region between the two triangles
consists of the quadrilaterals
\begin{equation}\label{eq:quad}
 (e_i,e_{i+1},\bar v_{i+1},\bar v_i)\qquad (i\bmod 3).
\end{equation}
One diagonal in each quadrilateral gives a triangulation.
Let \(\Sigma_-\) and \(\Sigma_+\) be the fans over the two
triangulations with the following diagonals, listed in the
order of \eqref{eq:quad}.
\begin{equation}\label{eq:cusp-fans}
 \begin{aligned}
 \Sigma_-&:\quad [e_1,\bar v_2],\quad [e_2,\bar v_3],\quad [e_3,\bar v_1],\\
 \Sigma_+&:\quad [e_1,\bar v_2],\quad [e_2,\bar v_3],\quad [e_1,\bar v_3].
 \end{aligned}
\end{equation}
Both fans contain the central cone of determinant four, so
both targets are singular.

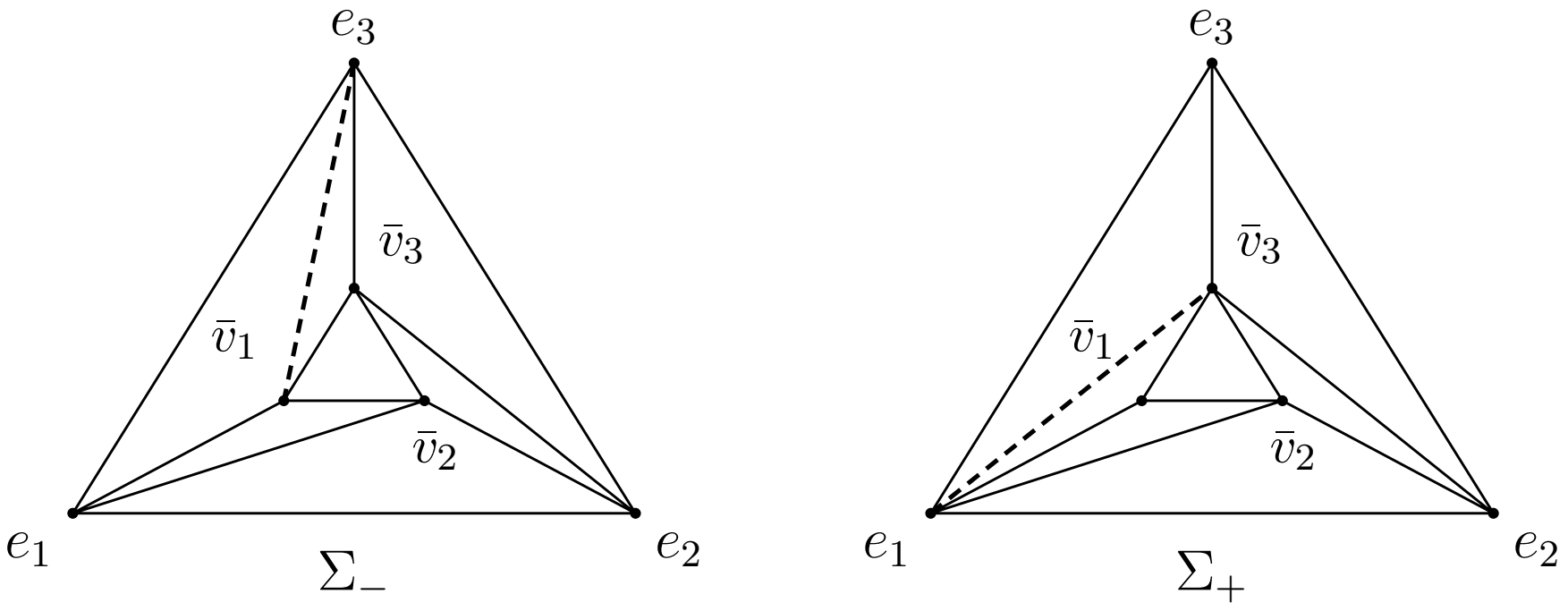
\begin{figure}[htb]
\centering
\begin{tikzpicture}[scale=1.04,line join=round]
 \foreach \shift/\kind in {0/0,6.1/1}{
  \begin{scope}[xshift=\shift cm]
   \coordinate (a) at (0,0); \coordinate (b) at (4,0);
   \coordinate (c) at (2,3.2);
   \coordinate (u) at (1.5,.8); \coordinate (v) at (2.5,.8);
   \coordinate (t) at (2,1.6);
   \draw[line width=.55pt] (a)--(b)--(c)--cycle (u)--(v)--(t)--cycle
      (a)--(u) (b)--(v) (c)--(t) (a)--(v) (b)--(t);
   \ifnum\kind=0 \draw[line width=.95pt,densely dashed] (c)--(u);
   \else \draw[line width=.95pt,densely dashed] (a)--(t); \fi
   \foreach \vertex in {a,b,c,u,v,t} \fill (\vertex) circle (1.1pt);
   \node[below left] at (a) {\(e_1\)}; \node[below right] at (b) {\(e_2\)};
   \node[above] at (c) {\(e_3\)};
   \node[font=\small,inner sep=0pt] at (1.15,1.23) {\(\bar v_1\)};
   \node[font=\small,inner sep=0pt] at (2.58,.44) {\(\bar v_2\)};
   \node[font=\small,inner sep=0pt] at (2.34,1.91) {\(\bar v_3\)};
   \ifnum\kind=0 \node at (2,-.45) {\(\Sigma_-\)};
   \else \node at (2,-.45) {\(\Sigma_+\)};\fi
  \end{scope}
 }
\end{tikzpicture}
\caption{Replacing the dashed edge \(e_3\bar v_1\) by
\(e_1\bar v_3\) gives the projective model on the right.}
\label{fig:cusp-diagonal-flip}
\end{figure}

For \(\tau\) over \(p\) the toric orbit is \((\C^*)^3/T_\tau\),
where \(T_\tau\) has cocharacter lattice
\begin{equation}\label{eq:cusp-subtorus}
 X_*(T_\tau)=\Z^3\cap\operatorname{span}_\R\tau .
\end{equation}

\Needspace{11\baselineskip}
\begin{proposition}[Changing one diagonal]\label{prop:flip}
Let \(\VV\) be as in \eqref{eq:tensor} and \(\Sigma_\pm\) as
in \eqref{eq:cusp-fans}. Fix a common cusp marking. Then the
following hold.
\begin{enumerate}
\item \(T_{\Sigma_+}\) is projective and \(T_{\Sigma_-}\) is nonprojective.
\item The weight filtration \(W\) and the Hodge filtrations on all
\(\Gr_k^W\) and \(W_k/W_{k-2}\) are constant over \(p\) and agree
for the two fans.
\item The reduced limit flag \eqref{eq:face-limit} is the same
at every point of both fibers over \(p\).
\item The full nilpotent orbit distinguishes the points of each
torus \((\C^*)^3/T_\tau\) in \eqref{eq:cusp-subtorus}.
\end{enumerate}
\end{proposition}

\begin{proof}
\proofstep{1}{The obstruction for \(\Sigma_-\)}
Suppose \(T_{\Sigma_-}\) is projective. By
Theorem~\ref{thm:prescribed}(iii), a convex homogeneous function
\(\varphi\) induces \(\Sigma_-\). The rays on each chosen
diagonal of \eqref{eq:quad} lie in a common domain of linearity,
while the opposite pair belongs to no common domain. Subadditivity
is therefore an equality on the chosen pair and strict on the
opposite pair. Applying both comparisons to
\(e_i+v_{i+1}=e_{i+1}+v_i\) from \eqref{eq:rays} gives
\begin{equation}\label{eq:cycle}
 \varphi(e_i)+\varphi(v_{i+1})<\varphi(e_{i+1})+\varphi(v_i)\qquad (i\bmod 3).
\end{equation}
Summing over \(i\) gives a strict inequality between equal
sums. Thus \(T_{\Sigma_-}\) is nonprojective.

\proofstep{2}{A convex function for \(\Sigma_+\)}
Changing the last diagonal breaks the cycle of inequalities.
On the right of Figure~\ref{fig:cusp-diagonal-flip}, every
diagonal joins \(e_i\) to \(\bar v_j\) with \(i<j\).
On the cones of \(\Sigma_+\) interpolate linearly the values
\begin{equation}\label{eq:height}
 \varphi(e_i)=0,\qquad \varphi(v_i)=-6-i\qquad (1\leq i\leq3).
\end{equation}
For \(\{i,j,k\}=\{1,2,3\}\) with \(i<j\), the linear interpolants
of \eqref{eq:height} give
\begin{equation}\label{eq:cusp-pieces}
 \varphi(x)=
 \begin{cases}
 -x_1-2x_2-3x_3 & x\in\langle v_1,v_2,v_3\rangle,\\
 -(6+j)x_k & x\in\langle e_i,e_j,v_j\rangle,\\
 (i-j)x_j+(j-2i-6)x_k & x\in\langle e_i,v_i,v_j\rangle .
 \end{cases}
\end{equation}
Each form is strictly below the prescribed values on the three
rays outside its cone. For the first form in \eqref{eq:cusp-pieces}
the differences at \(e_1,e_2,e_3\) are \(1,2,3\).
For the second form the differences at \(e_k,v_i,v_k\)
are \(6+j,j-i,6+2j-k\). For the last form,
subtraction from the values at \(e_j,e_k,v_k\) gives
\(j-i,6+2i-j,4i\), respectively. Thus \(\varphi\) is the
maximum of the seven forms, with the prescribed domains of
linearity. By Theorem~\ref{thm:prescribed}(iii),
\(T_{\Sigma_+}\) is projective.

\proofstep{3}{The weight filtration and the reduced limit}
For any cone above \(p\), an interior logarithm is
\(N=\sum_j c_jN_j\) with all \(c_j>0\). The grading used in
\eqref{eq:cusp-determinant} gives the same tensor product weight
filtration for all such \(N\). Each elliptic limit has weights
zero and two, so the tensor weights are \(0,2,4,6\).
Every representative of \eqref{eq:label} has the form
\(\exp N(u)F_0\) for some \(u\in\C^3\). Since \(N(u)\) lowers
weight by two, its exponential acts trivially on \(\Gr_k^W\)
and \(W_k/W_{k-2}\).

The cones over \(p\) need not be nested, and the representative
\(\exp N(u)F_0\) varies along a torus. We therefore compute the
reduced limit directly. The \(j\)-th elliptic line of
\(\exp(iyN)\exp N(u)F_0\) satisfies, as \(y\to+\infty\),
\begin{equation}\label{eq:cusp-reduced}
 \C\bigl(\eta_j+3(u_j+iyc_j)\xi_j\bigr)
       \longrightarrow \C\xi_j\qquad (1\le j\le3).
\end{equation}
The \(a\)-th step of the tensor product filtration is the sum
of the subspaces obtained by taking the indicated lines in
\(a\) factors and the full spaces in the other factors,
\(0\le a\le3\). These sums have constant dimension, since each
line extends to a basis of its factor. Taking the limit thus
replaces all three lines by \(\C\xi_j\), independently of
\(u\), \(N\) and the subdivision.

\proofstep{4}{The residual torus}
The full nilpotent orbit determines all the characters in
\eqref{eq:cusp-characters}. Their exponents form the character
lattice of \((\C^*)^3/T_\tau\), so their values distinguish
its points. In particular, over an interior ray the reduced
limit is constant on a two-dimensional torus of distinct
nilpotent orbits.
\end{proof}

Even with all rays fixed, the reduced limit flag over \(p\)
does not determine projectivity. The obstruction in
\eqref{eq:cycle} depends on which rays span a common cone.

The residual tori also explain the fixed-cone hypothesis in
Steps~11--13 of the proof of Proposition~\ref{prop:vertical}.
Since a torus is affine, a complete integral curve in
the cusp fiber must meet the boundary of the torus containing
its general point. There the assigned cone strictly increases.
For a height satisfying \eqref{eq:hyp}, precisely these points
contribute to the divisor term in \eqref{v-degree}.

\subsection{The elliptic Kummer family}

The two subdivisions of Proposition~\ref{prop:flip} arise for
the full middle cohomology of a single family of Calabi--Yau
threefolds. Let \(E_i\to B\) be the pullback of the universal
elliptic curve under the \(i\)-th projection \(B\to M\),
\(1\leq i\leq3\). Let \(G\) act by sign changes on the fiber
product and put
\begin{equation}\label{eq:kummer-quotient}
 \begin{aligned}
 G&=\{(\epsilon_1,\epsilon_2,\epsilon_3)\in\{\pm1\}^3:
                      \epsilon_1\epsilon_2\epsilon_3=1\},\\
 \mathcal Q&=(E_1\times_B E_2\times_B E_3)/G .
 \end{aligned}
\end{equation}
Cynk and Hulek construct a crepant resolution on each fiber and
compute its middle cohomology
\cite[Propositions~2.1--2.2, Corollary~2.3 and Lemma~2.4]{CH}.
We carry out their construction over \(B\) to identify the
variation, including its monodromy on punctured tubes.

\Needspace{17\baselineskip}
\begin{corollary}[The elliptic Kummer family]\label{cor:kummer-cusp}
Let \(B=Y(3)^3\), let \(\VV\) be the variation in \eqref{eq:tensor}
and let \(\mathcal Q\to B\) be the quotient in \eqref{eq:kummer-quotient}.
Then there exists a smooth projective family of Calabi--Yau threefolds
\(f:\,\mathcal Z\to B\) with the following properties.
\begin{enumerate}
\item There is a morphism \(\mathcal Z\to\mathcal Q\) over \(B\)
which is a crepant resolution on each fiber.
\item The rational variations \(R^3f_*\Q\) and \(\VV_\Q\) are
isomorphic, with polarizations agreeing up to a positive rational factor.
\item For every \(b\in B\), the Kodaira--Spencer map
\(T_bB\to H^1(\mathcal Z_b,T_{\mathcal Z_b})\) is an isomorphism.
\item For the actual monodromy of \(R^3f_*\Q\) and either fan in
\eqref{eq:cusp-fans}, the comparison map is \(f_\Sigma\) of
\eqref{eq:toric-map}. Its source is projective for \(\Sigma_+\)
and nonprojective for \(\Sigma_-\).
\end{enumerate}
\end{corollary}

\begin{proof}
The resolution has two stages. The center of the second blowup
is a union of rational curves on each fiber, so the blowup
contributes no new classes in degree three.

\proofstep{1}{The relative crepant resolution}
Use the generators \((-1,-1,1)\) and \((1,-1,-1)\) of \(G\)
in succession. Blow up \(E_1\times_B E_2\) along
\(E_1[2]\times_B E_2[2]\) and take the quotient by simultaneous
inversion. The result is the Kummer K3 family \(\mathcal K\to B\).
The remaining involution on \(\mathcal K\times_B E_3\) is
\((\iota,[-1])\), where \(\iota\) is induced by \((1,[-1])\).
On each K3 surface the fixed locus consists of the eight disjoint
rational curves given by the strict transforms of the images of the
four horizontal and four vertical elliptic curves through the
two-torsion points. Indeed, on each
exceptional line \(\iota\) sends \([u:v]\) to \([u:-v]\) and fixes
only the two points on those strict transforms.

Next blow up \(\mathcal K\times_B E_3\) along
\(R=\mathcal K^\iota\times_B E_3[2]\) and take the quotient by
\((\iota,[-1])\). Denote the resulting family by
\(f:\,\mathcal Z\to B\). The equivariant blowdowns induce
\(\mathcal Z\to\mathcal Q\), an isomorphism away from the images
of the fixed loci.

The two centers have fibers consisting of sixteen points and
thirty-two disjoint rational curves, respectively. Both centers
are smooth over \(B\), as can be seen after an \'etale base
change labeling the two-torsion. At either center the involution
negates the two normal coordinates \(u,v\). In the blowup chart
\(v=uw\) the quotient has coordinates \(u^2,w\) together with the
coordinates on the center, and
\begin{equation}\label{eq:kummer-jacobian}
 du\wedge dv=\tfrac12\,d(u^2)\wedge dw .
\end{equation}
The charts give relative smoothness, and \eqref{eq:kummer-jacobian}
shows that the invariant volume form of the product descends
without zeros or poles on each resolved fiber. Both stages are
projective over \(B\). Indeed, for a relatively ample bundle
\(P\) on a blowup and the lifted involution \(\rho\), the natural
linearization of \(P\otimes\rho^*P\) interchanges the two
factors. Stabilizers act trivially on its fibers, so the bundle
descends. The descended bundle is relatively ample by finite
surjectivity. Hence \(\mathcal Z\to\mathcal Q\) is a crepant
resolution on each fiber.

\proofstep{2}{Cohomology of the resolved fibers}
With rational coefficients, pullback from each finite quotient
identifies cohomology with the invariants, by averaging the direct
image of the constant sheaf. At \(b\in B\), the involution \(\iota\)
fixes the sixteen exceptional classes and both classes from the
elliptic \(H^2\) groups. Thus the negative eigenspace in
\(H^2(\mathcal K_b)\) is
\(H^1(E_{1,b})\otimes H^1(E_{2,b})\). The second blowup adds
\(H^1(R_b)(-1)=0\) to degree three, since \(R_b\) is a disjoint
union of rational curves. The K3 surface has no odd cohomology.
The invariant part of the K\"unneth decomposition therefore gives
\begin{equation}\label{eq:kummer-cohomology}
 H^3(\mathcal Z_b,\Q)
  \simeq H^2(\mathcal K_b,\Q)^-\otimes H^1(E_{3,b},\Q)
  \simeq \bigotimes_{i=1}^3 H^1(E_{i,b},\Q).
\end{equation}
In degrees one and two there are no invariant forms of type
\((1,0)\) or \((2,0)\), since inversion negates the elliptic
one-form and \(\iota\) negates the K3 two-form. Hence the fibers are
Calabi--Yau as in \cite[\S2]{CH}.

The fibers are also simply connected. For \(k\in\mathcal K_b^\iota\),
the strict transform of \(\{k\}\times E_{3,b}\) in the second
blowup surjects on fundamental groups, since the K3 surface is
simply connected and the blowup preserves fundamental groups.
The quotient map also induces a surjection. Indeed, a loop based
on the branch divisor can be moved off the divisor except at
its endpoints. A lift of the open arc closes up at the unique
point above the base point. The composite from the strict
transform to \(\mathcal Z_b\) factors through
\(E_{3,b}/\{\pm1\}\simeq\PP^1\), so the induced surjection on
fundamental groups is trivial. Thus \(\pi_1(\mathcal Z_b)=1\).

\proofstep{3}{The polarized variation and the Kodaira--Spencer map}
The blowup pullbacks, quotient pullbacks and K\"unneth projections
in \eqref{eq:kummer-cohomology} are defined over \(B\). Hence the
isomorphism respects the flat structures and the Hodge filtrations.
Each quotient pullback multiplies the intersection pairing by two,
and each blowup pullback preserves the pairing. For classes
\(\alpha,\gamma\in H^3(\mathcal Z_b,\Q)\), the product of the
elliptic cup pairings on their images is
\(-4\int_{\mathcal Z_b}\alpha\smile\gamma\). The minus sign from
the three interchanges of degree-one factors is the Hodge--Riemann
sign in weight three. The polarizations therefore differ by a
positive rational factor.

The elliptic periods are local coordinates on \(M^3\), so the
Segre description of \(F^3\) gives a differential of rank three.
Evaluating the differential on a generator \(\eta\) of \(F_b^3\)
gives the Kodaira--Spencer map followed by contraction with
\(\eta\) \mbox{\cite[\S\S10.2.3 and 10.3.2]{VoisinI}}.
Contraction identifies \(H^1(\mathcal Z_b,T_{\mathcal Z_b})\) with
\(H^{2,1}(\mathcal Z_b)\), of dimension three by
\eqref{eq:kummer-cohomology}. Thus the Kodaira--Spencer map is
an isomorphism.

\proofstep{4}{The two completions of the family}
The rational isomorphism in (ii) conjugates the actual monodromy
groups, including those of punctured tubes, and identifies the
boundary logarithms and limiting flags. By
\eqref{eq:cusp-reduced}, the reduced limit flag of \(R^3f_*\Q\)
is therefore constant over \(p\) and agrees for the two fans.
The two orbit maps on the smooth toric model \(u:\,U\to T_\Sigma\) of
Theorem~\ref{thm:prescribed} have the same connected limiting
fibers. Lemma~\ref{lem:same-curves} identifies their quotients.
The extended Griffiths lines also correspond, so
\eqref{eq:cusp-polarization} identifies the base with \(\widehat B\).
Thus \(\beta=f_\Sigma\), and Proposition~\ref{prop:flip}(i) applies.
\end{proof}

\subsection{A weight-five variation from a pencil of quintic surfaces}

For the Kummer family the lifted period image is a product of
three upper half-planes. We retain both cusp models by tensoring
\eqref{eq:tensor} with a variation on a complete curve whose
period map has finite fibers. The monodromy of the new factor
rules out even local containment in an equivariantly embedded
horizontal Hermitian symmetric domain. For the geometry of such
subdomains, see Green, Griffiths and Kerr
\cite[Lecture~10, p.~221]{GGK}.

Let \(K\) be the primitive integral variation in degree two
over the smooth locus of a general Lefschetz pencil of quintic
surfaces in \(\PP^3\). By the Picard--Lefschetz formula
\cite[\S3.2.1]{VoisinII}, the local monodromy at each singular
member is a reflection of order two.
Pass to the connected cover corresponding to the kernel of
monodromy modulo three. The local monodromies become trivial
since the principal congruence group of level three is
torsion-free. Let \(C\) be the smooth projective completion of
the cover.

The pullback of \(K\) extends to a polarized integral variation
on \(C\), again denoted by \(K\). Indeed, the nilpotent logarithm
is zero, so the limiting filtration belongs to the pure period
domain \cite[(4.9)--(4.11)]{Schmid}, and horizontality extends
by holomorphicity. With \(\VV\) as in \eqref{eq:tensor}, form
the weight-five variation
\begin{equation}\label{eq:quintic-variation}
 \mathbb W=\VV\boxtimes K\quad\text{on } M^3\times C,\qquad
 \mathbb W_{(b,c)}=\VV_b\otimes K_c .
\end{equation}

\Needspace{9\baselineskip}
\begin{definition}[Equivariant horizontal embedding]\label{def:horizontal-embedding}
Let \(j:\,\mathcal D\hookrightarrow D\) be a holomorphic embedding
of a Hermitian symmetric domain into the period domain of
\((H_\R,Q)\). We call \(j\) \emph{equivariant} if, for some connected
cover \(G\) of the connected transvection group of \(\mathcal D\)
(possibly the group itself), there exists a representation
\(\rho:\,G\to\operatorname{Aut}(H_\R,Q)\) satisfying
\begin{equation}\label{eq:horizontal-equivariance}
 j(gz)=\rho(g)j(z)\qquad(g\in G,\ z\in\mathcal D).
\end{equation}
We call \(j\) \emph{horizontal} if \(dj(T\mathcal D)\) lies in
the Griffiths horizontal distribution. At \(F\in D\) its fiber is
\(F^{-1}\fg_\C/F^0\fg_\C\subset T_FD=\fg_\C/F^0\fg_\C\)
\mbox{\cite[pp.~36 and~44]{GGK}}.
\end{definition}

\Needspace{18\baselineskip}
\begin{theorem}[The variation of weight five]\label{thm:nonclassical}
Let \(\mathbb W\) be the variation \eqref{eq:quintic-variation} for
a general Lefschetz pencil of quintic surfaces. Fix a subdivision
\(\Sigma\) as in Theorem~\ref{thm:prescribed} and use the product
marking along \(\{p\}\times C\). Then the following hold.
\begin{enumerate}
\item No nonempty open germ of the lifted period image lies in
the image of an equivariant horizontal embedding of a Hermitian
symmetric domain in the sense of Definition~\ref{def:horizontal-embedding}.
\item The open Stein factor is \(M^3\times C\). The comparison
morphism of \eqref{eq:comparison} is
\begin{equation}\label{eq:product}
 \beta=f_\Sigma\times\id_C:\,T_\Sigma\times C
                   \longrightarrow\overline M^3\times C .
\end{equation}
\item For the fans in \eqref{eq:cusp-fans}, the source of \(\beta\)
is projective for \(\Sigma_+\) and nonprojective for \(\Sigma_-\).
\end{enumerate}
\end{theorem}

\begin{proof}
We prove (ii) and (iii) first, using finiteness of the period
map of \(K\) onto its image. For (i) we use the Zariski
closure of the monodromy group to exhibit a nonhorizontal
tangent direction in the Zariski closure of the lifted image.

\proofstep{1}{Monodromy of the quintic pencil}
For a smooth quintic surface \(S\), adjunction gives
\(K_S=\OO_S(1)\) and \(h^{2,0}=4\). The Chern class formula
\(c(T_S)=(1+H)^4/(1+5H)\) for the hyperplane class \(H\)
gives \(\int_S c_2=55\). Since \(b_1=0\), we have \(b_2=53\).
After removal of the hyperplane class the Hodge numbers are
\((4,44,4)\) and the intersection form has signature
\((8,44)\). Our convention for the weight-two polarization
changes the sign of the intersection form and preserves its
isometry group. The tensor product with \eqref{eq:tensor} has
Hodge numbers \((4,56,148,148,56,4)\).

For a general pencil the inclusion of the smooth parameter locus
into the smooth hypersurface locus induces a surjection on
fundamental groups. By \cite[\S1 and the proof of Theorem~2]{Bea},
the image on primitive cohomology consists of the integral
isometries that act trivially on the discriminant group and lie
in the kernel of a sign character. Finiteness of the
discriminant group gives finite index. Passage to the level
cover preserves finite index, and filling the punctures leaves
the image unchanged. By the Borel--Harish-Chandra theorem
\cite[Theorem~5.1.11 and Example~5.1.12(3)]{Morris}, the monodromy
\(\Gamma_K\) on \(C\) meets \(\SO_0(8,44)\) in an arithmetic
lattice. Since the connected group is semisimple without compact
factors, Borel density \cite{Borel}, \cite[Corollary~4.5.6]{Morris}
gives
\begin{equation}\label{eq:quintic-density}
 \overline{\Gamma_K}^{\,\mathrm{Zar}}
       \supseteq \SO(K_{\C})
\end{equation}
in a fixed marking over \(\C\). A constant lifted filtration would
place the discrete integral monodromy in a compact stabilizer, in
contradiction with \eqref{eq:quintic-density}. The period map of
\(K\) on the compact curve \(C\) is therefore nonconstant and finite
onto its image.

\proofstep{2}{The open Stein factor}
At \((b,c)\in M^3\times C\), with elliptic lines \(\ell_i\), the
top Hodge subspace in a product marking is
\begin{equation}\label{eq:top}
 F^5(\VV_b\otimes K_c)
       =(\ell_1\otimes\ell_2\otimes\ell_3)\otimes F^2K_c .
\end{equation}
Contraction in the complementary factors recovers each \(\ell_i\)
and \(F^2K_c\), and orthogonality gives \(F^1K_c=(F^2K_c)^\perp\).
The monodromy is the tensor image of the product group, so
Step~1 implies that the period map has finite fibers.

For properness, consider a convergent sequence of periods.
Local lifts near the limit give convergent flags after changes
of product marking. Passing to a subsequence, we may assume that
all four factors in \eqref{eq:top} converge in the product of
projective lines and a Grassmannian. A real limiting elliptic
line would make the Hermitian pairing identically zero on the
limiting top subspace. Hence the elliptic parameters converge
in \(M^3\), and compactness gives a convergent subsequence
in \(C\). The period map is proper with finite fibers, so the
open Stein factor is \(M^3\times C\).

\proofstep{3}{The orbit quotient on the boundary}
Let \(u:\,U\to T_\Sigma\) be the smooth projective refinement
of Theorem~\ref{thm:prescribed}. On \(U\times C\) the boundary
logarithms are \(N_j\otimes 1\). From the top space in
\eqref{eq:top} we recover the same \(K\)-filtration for every
representative of the elliptic orbit. Since the period fibers on
\(C\) are finite, each connected limiting fiber projects to one
point \(c\in C\).

A punctured tube on \(U\) with monodromy \(\Delta\) gives, on
taking the product with \(C\), a tube with monodromy the tensor
image of \(\Delta\times\Gamma_K\). On the slice over \(c\),
contraction in the \(K\)-factor shows that equality of tensor
orbits implies equality of the elliptic orbits modulo \(\Delta\).
The converse follows by acting with \(g\otimes 1\) for \(g\in\Delta\).
Thus the connected limiting fibers are \(u^{-1}(t)\times\{c\}\).
Proper birationality of \(u\times\id_C\) and normality of the
target give \((u\times\id_C)_*\OO_{U\times C}=\OO_{T_\Sigma\times C}\).
Lemma~\ref{lem:same-curves} now identifies the quotient with
\(T_\Sigma\times C\).

\proofstep{4}{The base of the comparison and projectivity}
The exponents in the Griffiths line of a tensor product are
determined, up to determinant characters, by the ranks of the
two factors. On \(\widehat B\times C\) we obtain
\begin{equation}\label{eq:griff-product}
 \overline L(\VV\boxtimes K)^{\otimes m}
       \simeq \overline L(\VV)^{\otimes 52m}
              \boxtimes L(K)^{\otimes 8m}
\end{equation}
for every sufficiently divisible \(m>0\). Indeed, in the graded
expression for \eqref{eq:line} the exponent of
\(\det\Gr^i_F\VV\) before taking powers is
\(\sum_j(i+j)\dim\Gr^j_F K=52i+52\). The exponent of
\(\det\Gr^j_F K\) is \(8j+12\). The constant terms contribute
only powers of the two integral determinant characters, each of
order at most two. Unipotent local monodromy gives compatibility
with canonical extension.

The line \(L(K)\) has positive degree by
\cite[Theorem~5.2(3)--(4)]{BFMT} applied to \(C\). Hence
\eqref{eq:cusp-polarization} and \eqref{eq:griff-product} give
ampleness on \(\widehat B\times C\). As in
Theorem~\ref{thm:prescribed}, the morphism to
\((B\times C)^{\BB}\) is finite and birational with normal target,
hence an isomorphism. Agreement on \(B\times C\) identifies the
comparison morphism with \eqref{eq:product}.

Projectivity of \(T_\Sigma\) implies projectivity of
\(T_\Sigma\times C\), since \(C\) is projective. Restriction
to a fiber over \(C\) gives the converse. Thus (iii) follows
from Proposition~\ref{prop:flip}.

\proofstep{5}{A nonhorizontal tangent direction}
To rule out a horizontal symmetric domain we use the Zariski
closure \(Z\) of the lifted image in the compact dual. Fix a
flat marking on the connected universal cover. Monodromy
preserves \(Z\), so its algebraic stabilizer contains
\(1\otimes\SO(K_\C)\) by \eqref{eq:quintic-density}.
At any flag \(F\) in the image, the polarization identifies
\(K^{0,2}\) with
\(P^\vee\) for \(P=K^{2,0}\). Since \(\dim P=4\), a nonzero
alternating form on \(P\) gives a nonzero map
\(A:\,P\to K^{0,2}\). Its extension by zero on the other
Hodge summands lies in the orthogonal Lie algebra by alternation.
For \(p\in P\) with \(Ap\ne0\) and
\(0\ne v\in\VV^{3,0}\), we have
\begin{equation}\label{eq:quintic-direction}
 (1\otimes A)(v\otimes p)=v\otimes Ap
  \in (\VV\otimes K)^{3,2}\setminus\{0\}.
\end{equation}
The orbit of \(F\) under \(1\otimes\SO(K_\C)\) lies in \(Z\).
Thus \(1\otimes A\) gives a nonzero tangent vector of type
\((-2,2)\) in \(T_FZ\). By \eqref{eq:quintic-direction} the
vector sends part of \(F^5\) outside \(F^4\).

\proofstep{6}{Exclusion of a horizontal symmetric domain}
Suppose a lifted germ through \(F\) lies in the image of an
equivariant horizontal embedding. The group \(H=\rho(G)\) in
\eqref{eq:horizontal-equivariance} has horizontal orbit \(HF\).
The complexified Lie algebra representation integrates to an
algebraic representation of the simply connected complex
semisimple group. For its image \(H_\C\), the tangent space
to \(H_\C F\) is the complex span of the tangent space to \(HF\),
hence horizontal.

The inverse image of \(\overline{H_\C F}^{\,\mathrm{Zar}}\)
on the universal cover is a closed analytic subset containing
an open set. By connectedness and the identity theorem,
\(Z\subseteq\overline{H_\C F}^{\,\mathrm{Zar}}\). The algebraic
orbit is open in its closure, so \(T_FZ\subseteq T_F(H_\C F)\)
even if \(Z\) is singular at \(F\). The vector in
\eqref{eq:quintic-direction} sends part of \(F^5\) outside
\(F^4\), contradicting horizontality.
\end{proof}

The product formula \eqref{eq:product} thus preserves the two
cusp models even though the quintic factor rules out a local
Hermitian symmetric realization in the sense of
Definition~\ref{def:horizontal-embedding}. In weight five, as
in weight three, changing one diagonal while keeping every ray
fixed can destroy projectivity.

\section*{Acknowledgments}
The authors used generative AI tools in the development
and refinement of some of the arguments and in the
preparation of the manuscript. The authors take full
responsibility for its mathematical content.

\end{document}